\documentclass[oneside,english]{amsart}
\usepackage[T1]{fontenc}
\usepackage[latin9]{inputenc}
\usepackage{mathtools}
\usepackage{amstext}
\usepackage{amsthm}
\usepackage{amssymb}
\usepackage{stackrel}
\usepackage[all]{xy}

\makeatletter
\numberwithin{equation}{section}
\numberwithin{figure}{section}

\usepackage{amsmath}

\usepackage{amssymb}
\usepackage{stmaryrd}
\usepackage{amsthm}
\usepackage[mathscr]{eucal}
\usepackage{amscd}
\usepackage[all]{xy}
\usepackage{url}
\usepackage{enumitem}

\usepackage{mathtools}

\newtheorem{Thm}{Theorem}[section]
\usepackage{aliascnt}

\usepackage{comment}

\usepackage{hyperref}
\hypersetup{%
pdftitle={Preprint},
pdfauthor={},
pdfkeywords={},
bookmarksnumbered,
pdfstartview={FitH},
breaklinks=true,
colorlinks=true,
urlcolor=blue,
citecolor=blue,
}%
\usepackage[all]{hypcap} 

\usepackage{breakurl}

\usepackage{color}

\theoremstyle{plain}
\newtheorem{Lem}[Thm]{Lemma}
\theoremstyle{plain}
\newtheorem{Prop}[Thm]{Proposition}
\theoremstyle{plain}
\newtheorem{Cor}[Thm]{Corollary}
\theoremstyle{plain}
\newtheorem{Conj}[Thm]{Conjecture}
\theoremstyle{plain}
\newtheorem*{Thm*}{Theorem}
\theoremstyle{plain}
\newtheorem*{Conj*}{Conjecture}
\theoremstyle{plain}

\theoremstyle{plain}
\newtheorem*{Prob*}{Problem}
\theoremstyle{plain}

\theoremstyle{plain}

\theoremstyle{definition}
\newtheorem{Def}[Thm]{Definition}
\theoremstyle{definition}
\newtheorem*{Def*}{Definition}
\theoremstyle{definition}
\newtheorem{Eg}[Thm]{Example}
\theoremstyle{definition}

\theoremstyle{definition}

\theoremstyle{definition}

\theoremstyle{definition}

\theoremstyle{definition}

\theoremstyle{remark}
\newtheorem{Rem}[Thm]{Remark}

\newtheoremstyle{custom}
  {}
  {}
  {\itshape}
  {}
  {\bfseries}
  {}
  { }
  {Condition \thmnote{#3}}

\theoremstyle{custom}
\newtheorem*{Cond*}{}

\newcommand{\kk}{\Bbbk}
\newcommand{\Z}{\mathbb{Z}}
\newcommand{\N}{\mathbb{N}}
\newcommand{\Q}{\mathbb{Q}}

\newcommand{\R}{\mathbb{R}}
\newcommand{\F}{\mathbb{F}}

\renewcommand{\hat}[1]{\widehat{#1}}
\renewcommand{\tilde}[1]{\widetilde{#1}}

\newcommand{\opname}[1]{\operatorname{\mathsf{#1}}}

\newcommand{\pr}{\opname{pr}}

\newcommand{\inj}{\opname{inj}}

\newcommand{\op}{{^{\opname{op}}}}

\newcommand{\sign}{\opname{sign}}
\newcommand{\id}{\mathbf{id}}

\newcommand{\ext}{\opname{ext}}

\newcommand{\supp}{\opname{supp}}

\renewcommand{\deg}{\opname{deg}}

\newcommand{\Hf}{{\frac{1}{2}}}

\newcommand{\Rm}[1]{{\longmapsto}}
\newcommand{\Lm}[1]{{\longmapsfrom}}

\newcommand{\cA}{{\mathcal A}}

\newcommand{\cC}{{\mathcal C}}

\newcommand{\cF}{{\mathcal F}}

\newcommand{\cT}{{\mathcal T}}

\newcommand{\bL}{{\mathbf L}}

\newcommand{\bi}{{\mathbf i}}
\newcommand{\bj}{{\mathbf j}}

\newcommand{\bq}{{\mathbf q}}

\newcommand{\uc}{{\underline{c}}}

\newcommand{\uh}{{\underline{h}}}
\newcommand{\ui}{{\underline{i}}}
\newcommand{\uj}{{\underline{j}}}
\newcommand{\uk}{{\underline{k}}}

\newcommand{\uw}{{\underline{w}}}

\newcommand{\tB}{{\widetilde{B}}}

\newcommand{\tE}{{\widetilde{E}}}
\newcommand{\tF}{{\widetilde{F}}}

\newcommand{\tJ}{{\widetilde{J}}}

\newcommand{\tQ}{{\widetilde{Q}}}

\newcommand{\simp}{\mbf{Simp}}
\newcommand{\stdMod}{\mbf{M}}
\newcommand{\can}{L}

\newcommand{\cor}{{\opname{cor}}}
\newcommand{\clAlg}{{\cA}}
\newcommand{\qClAlg}{\cA_q}

\newcommand{\diag}{{\delta}}

\newcommand{\rev}{\opname{rev}}

\newcommand{\res}{{\mathrm{Res}}}

\newcommand{\row}{{\mathrm{row}}}

\newcommand{\mbf}[1]{{\mathbf{#1}}}

\usepackage{tikz}
\usetikzlibrary{positioning,shapes,shadows,arrows,snakes}
\usetikzlibrary {arrows.meta,positioning}

\pgfdeclarelayer{edgelayer}
\pgfdeclarelayer{nodelayer}
\pgfsetlayers{edgelayer,nodelayer,main}

\tikzstyle{none}=[inner sep=0pt]
\tikzstyle{black box}=[draw=black, fill=black!25]
\tikzstyle{white box}=[draw=black, fill=white]
\tikzstyle{black circle}=[circle,draw=black!50, fill=black!25]
\tikzstyle{red circle}=[circle,draw=red!50, fill=red!25]
\tikzstyle{blue circle}=[circle,draw=blue!50, fill=blue!25]
\tikzstyle{green circle}=[circle,draw=green!50, fill=green!25]
\tikzstyle{yellow circle}=[circle,draw=yellow!50, fill=yellow!25]

\tikzset{
  quiver/.style={x=1.1cm, y=1cm, >={Stealth[round]}},
  arr/.style={->, semithick, shorten >=1pt},
  unfrozen/.style={
    circle, draw=black, fill=red,
    inner sep=1pt, minimum size=16pt
  },
  frozen/.style={
    rectangle, draw=black!75, fill=cyan,
    inner sep=1pt, minimum size=16pt
  }
}

\newcommand{\thistheoremname}{}
\newtheorem*{genericthm*}{\thistheoremname}
\newenvironment{namedthm*}[1]
  {\renewcommand{\thistheoremname}{#1}%
   \begin{genericthm*}}
  {\end{genericthm*}}

\renewcommand{\inj}{{\bI}}
\renewcommand{\can}{{\bL}}

\newcommand{\var}{\opname{var}}

\newcommand{\fv}{\opname{f}}
\newcommand{\ufv}{\opname{uf}}
\newcommand{\codeg}{\opname{codeg}}
\newcommand{\suppDim}{\opname{suppDim}}

\newcommand{\Iufv}{I_{\ufv}}

\newcommand{\Ifv}{I_{\fv}}
\newcommand{\tDelta}{\widetilde{\Delta}}

\newcommand{\SBase}{\mathcal{S}}

\newcommand{\Dual}{\mathcal{D}_L}
\newcommand{\dualTw}{\mathsf{D}_L}
\newcommand{\head}{\operatorname{hd}}
\newcommand{\socle}{\operatorname{soc}}
\newcommand{\Symm}{\mathsf{d}'}
\newcommand{\LI}{\mathsf{J}}

\newcommand{\unit}{\mathbf{1}}

\newcommand{\Oq}{\mathcal{O}_q}

\newcommand{\iq}{\mathit{q}}
\newcommand{\qLAlg}[1]{\mathsf{U}_{\iq}(\mathcal{L}#1)}
\newcommand{\llb}{\llbracket}
\newcommand{\rrb}{\rrbracket}
\newcommand{\tropsim}{\overset{\trop}{\sim}}

\usepackage{geometry}

\usepackage{caption}

\ifdefined\showcaptionsetup
 \PassOptionsToPackage{caption=false}{subfig}
\fi
\usepackage{subfig}
\makeatother

\usepackage{babel}

\begin{document}

\newcommand{\Inj}{\mathsf{I}}
\newcommand{\hInj}{\hat{\Inj}}
\newcommand{\func}{\mathcal{I}}

\newcommand{\CV}{\mathcal{CV}}
\newcommand{\CM}{\mathcal{CM}}
\newcommand{\Newt}{\mathsf{Newt}}
\newcommand{\MCone}{\mathsf{M}^{\circ}}
\newcommand{\circMCone}{\MCone} 
\newcommand{\NCone}{\mathsf{N}}
\newcommand{\trop}{{\mathrm{trop}}}
\newcommand{\Mtrop}{(\circMCone)^\trop}
\newcommand{\Ntrop}{\NCone^\trop}

\newcommand{\DT}{\opname{DT}}

\newcommand{\susp}{\mathfrak{D}}
\newcommand{\hbeta}{\hat{\beta}}
\newcommand{\utB}{\underline{\tilde{B}}}

\newcommand{\tz}{\tilde{z}}
\newcommand{\W}{\mathbb{W}}
\newcommand{\V}{\mathbb{V}}
\newcommand{\txi}{\tilde{\xi}}

\newcommand{\GHL}{\mathrm{GHL}}

\newcommand{\tTheta}{\widetilde{\Theta}}

\newcommand{\Kq}{\mathfrak{K}_{q}}
\newcommand{\hAq}{\hat{\mathcal{A}}_{q}(\mathfrak{n})}

\newcommand{\ee}{\mathbf e}
\newcommand{\ff}{\mathbf f}

\newcommand{\unitObj}{\mathbf 1}
\newcommand{\wtSp}{\opname Q}
\renewcommand{\op}{{\opname{op}}}

\newcommand{\simpObj}{\opname{Simp}}

\newcommand{\Span}{\opname{Span}}

\renewcommand{\res}{\opname{res}}
\newcommand{\frR}{\mathfrak{R}}
\newcommand{\frI}{\mathfrak{I}}
\newcommand{\frz}{\mathfrak{f}}
\renewcommand{\diag}{\delta}
\newcommand{\symm}{\mathsf{d}}
\newcommand{\ubi}{\underline{\bi}}
\newcommand{\ubj}{\underline{\bj}}

\newcommand{\Br}{\mathsf{Br}}
\newcommand{\cB}{\mathcal{B}}
\newcommand{\xar}[1]{\xymatrix{\ar[r]^{#1}&}}
\newcommand{\xline}[1]{\xymatrix{\ar@{-}[r]^{#1}&}}
\newcommand{\ow}{\overrightarrow{w}}
\newcommand{\Conf}{\mathrm{Conf}}
\newcommand{\leftweave}{\overleftarrow{\mathfrak{m}}}

\newcommand{\ueta}{\underline{\eta}}
\newcommand{\uzeta}{\underline{\zeta}}
\newcommand{\uxi}{\underline{\xi}}

\newcommand{\qO}{\mathcal{O}_q}

\newcommand{\up}{\opname{up}}
\newcommand{\dCan}{\opname{B}^{*}}
\newcommand{\cdCan}{\opname{\mathring{B}}^{*}}
\newcommand{\hdCan}{\hat{\opname{B}^{*}}}

\renewcommand{\qClAlg}{{\clAlg_q}}

\newcommand{\cone}{{M^\circ}}
\newcommand{\uCone}{\underline{\cone}}
\newcommand{\yCone}{N_{\ufv}}
\newcommand{\tropSet}{{\mathcal{M}^\circ}}
\newcommand{\domTropSet}{{\overline{\mathcal{M}}^\circ}}

\newcommand{\sol}{\mathrm{TI}}
\newcommand{\intv}{{\mathrm{BI}}}

\newcommand{\Perm}{\mathrm{P}}

\newcommand{\tui}{\widetilde{\ui}}
\newcommand{\tuk}{\widetilde{\uk}}

\newcommand{\bideg}{\opname{bideg}}

\newcommand{\ubeta}{\underline{\beta}}
\newcommand{\udelta}{\underline{\delta}}
\newcommand{\ugamma}{\underline{\gamma}}
\newcommand{\ualpha}{\underline{\alpha}}

\newcommand{\LP}{{\mathcal{LP}}}
\newcommand{\hLP}{{\widehat{\mathcal{LP}}}}

\newcommand{\bLP}{{\overline{\mathcal{LP}}}}
\newcommand{\bClAlg}{{\overline{\clAlg}}}
\newcommand{\bUpClAlg}{{\overline{\upClAlg}}}
\newcommand{\base}{\mathbb{B}}
\newcommand{\alg}{\mathbf{A}}
\newcommand{\algfr}{\alg_{\mathrm{f}}}

\newcommand{\midClAlg}{{\clAlg^{\mathrm{mid}}}}
\newcommand{\upClAlg}{\mathcal{U}}

\newcommand{\bQClAlg}{{\bClAlg_q}}

\newcommand{\qUpClAlg}{{\upClAlg_q}}

\newcommand{\bQUpClAlg}{{\bUpClAlg_q}}

\newcommand{\canClAlg}{{\clAlg^{\mathrm{can}}}}

\newcommand{\AVar}{\mathscr{V}}
\newcommand{\XVar}{\mathbb{X}}

\newcommand{\Jac}{\hat{\mathop{J}}}

\newcommand{\wt}{\mathrm{wt}}
\newcommand{\cl}{\mathrm{cl}}

\newcommand{\domCone}{{\overline{M}^\circ}}

\newcommand{\tree}{{\mathbb{T}}}

\newcommand{\img}{{\mathrm{Im}}}

\newcommand{\Id}{{\mathrm{Id}}}
\newcommand{\prin}{{\mathrm{prin}}}

\newcommand{\mm}{{\mathbf{m}}}

\newcommand{\cPtSet}{{\mathcal{CPT}}}
\newcommand{\bPtSet}{{\mathcal{BPT}}}
\newcommand{\tCPtSet}{{\widetilde{\mathcal{CPT}}}}

\newcommand{\frn}{{\mathfrak{n}}}
\newcommand{\frsl}{{\mathfrak{sl}}}

\newcommand{\frg}{\mathfrak{g}}
\newcommand{\hfrg}{\hat{\mathfrak{g}}}
\newcommand{\hfrh}{\hat{\mathfrak{h}}}

\newcommand{\frh}{\mathfrak{h}}
\newcommand{\frp}{\mathfrak{p}}
\newcommand{\frd}{\mathfrak{d}}
\newcommand{\frj}{\mathfrak{j}}
\newcommand{\frD}{\mathfrak{D}}
\newcommand{\frS}{\mathfrak{S}}
\newcommand{\frC}{\mathfrak{C}}
\newcommand{\frM}{\mathfrak{M}}

\newcommand{\Int}{\mathrm{Int}}
\newcommand{\ess}{\mathrm{ess}}
\newcommand{\Mono}{\mathrm{Mono}}

\newcommand{\bfm}{{\mathbf{m}}}
\newcommand{\bfI}{{\mathbf{I}}}

\newcommand{\Pot}{\mathrm{Pot}}
\newcommand{\kGp}{\opname{K}}

\newcommand{\s}{\mathrm{s}}
\newcommand{\fd}{\mathrm{fd}}

\renewcommand{\sc}{\mathrm{sc}}
\newcommand{\Hall}{\mathrm{Hall}}
\newcommand{\income}{\mathrm{in}}

\newcommand{\tn}{\tilde{n}}

\newcommand{\sing}{\opname{sing}}

\renewcommand{\inj}{\opname{inj}}

\renewcommand{\ext}{\mathrm{ext}}

\newcommand{\cJac}{\Jac}

\newcommand{\stilt}{\mathrm{s}\tau\mathrm{-tilt}}
\newcommand{\Fac}{\mathrm{Fac}}
\newcommand{\Sub}{\mathrm{Sub}}

\newcommand{\rigid}{\mathrm{rigid}}
\newcommand{\tauRigid}{\tau\mathrm{-rigid}}
\newcommand{\spTilt}{\mathrm{s}\tau\mathrm{-tilt}}
\newcommand{\clTilt}{\mathrm{c-tilt}}
\newcommand{\maxRigid}{\mathrm{m-rigid}}

\newcommand{\Li}{\mathrm{Li}}

\newcommand{\Trop}{\opname{Trop}}

\newcommand{\seq}{\boldsymbol{\mu}}
\newcommand{\seqnu}{\boldsymbol{\nu}}

\newcommand{\bseq}{\mu_{\bullet}}

\newcommand{\val}{\mathbf{v}}
\newcommand{\hookuparrow}{\mathrel{\rotatebox[origin=c]{90}{$\hookrightarrow$}}} 
\newcommand{\hookdownarrow}{\mathrel{\rotatebox[origin=c]{-90}{$\hookrightarrow$}}}
\newcommand{\twoheaddownarrow}{\mathrel{\rotatebox[origin=c]{-90}{$\twoheadrightarrow$}}}

\newcommand{\rd}{{\opname{red}}} 
\newcommand{\bCan}{\overline{\can}}

\newcommand{\im}{\opname{Im}} 

\newcommand{\lex}{\opname{lex}} 

\newcommand{\vu}{\mathbf{u}}

\newcommand{\dsd}{\ddot{\sd}} 
\newcommand{\rsd}{\dot{\sd}}
\newcommand{\sd}{{\bf s}}
\newcommand{\ssd}{{\bf s}}
\newcommand{\tsd}{{\bf t}}
\newcommand{\ddB}{\ddot{B}}
\newcommand{\ddI}{\ddot{I}}
\newcommand{\dB}{\dot{B}}
\newcommand{\ddH}{\ddot{H}}
\newcommand{\ddLambda}{\ddot{\Lambda}}

\newcommand{\ddbi}{\ddot{\bi}}
\newcommand{\uddbi}{\underline{\ddbi}}

\newcommand{\nsd}{{\bf r}}
\newcommand{\usd}{{\bf u}}

\newcommand{\bti}{{\mathbf{\tilde{i}}}}
\newcommand{\ubti}{{\underline{\bti}}}

\newcommand{\col}{\opname{col}}

\newcommand{\frRing}{\mathcal{R}}
\newcommand{\bFrRing}{\overline{\frRing}}
\newcommand{\frGroup}{\mathcal{P}}
\newcommand{\frMonoid}{\overline{\frGroup}}

\newcommand{\uBase}{\underline{\base}}
\newcommand{\bBase}{\overline{\base}}

\newcommand{\bUBase}{\overline{\uBase}}

\newcommand{\ddBS}{\ddot{X}}
\newcommand{\dBS}{\dot{X}}

\newcommand{\udim}{\mathrm{dim}}

\newcommand{\ev}{\mathrm{ev}}
\newcommand{\coev}{\mathrm{coev}}
\newcommand{\CC}{\mathrm{CC}}

\newcommand{\envAlg}{\mathsf{U}_q}

\newcommand{\BZ}{\mathrm{BZ}}

\newcommand{\HL}{\mathrm{HL}}
\DeclarePairedDelimiter\floor{\lfloor}{\rfloor}
\newcommand{\simeqd}{\mathrel{\rotatebox[origin=c]{-90}{$\xrightarrow{\sim}$}}}
\newcommand{\simequ}{\mathrel{\rotatebox[origin=c]{90}{$\xrightarrow{\sim}$}}}

\newcommand{\simeqdlabel}[1]{%
  \mathrel{%
    \rotatebox[origin=c]{-90}{$\xrightarrow{\sim}$}%
    \rlap{\hspace{0.4em}$\displaystyle #1$}%
  }%
}

\newcommand{\doteqd}{\mathrel{\rotatebox[origin=c]{-90}{$\dashrightarrow$}}}
\newcommand{\dotsimeqd}{\mathrel{\rotatebox[origin=c]{-90}{$\overset{\sim}{\dashrightarrow}$}}}
\newcommand{\dotsimequ}{\mathrel{\rotatebox[origin=c]{90}{$\overset{\sim}{\dashrightarrow}$}}}
\newcommand\Fan[1]{{\color{teal} \sf Fan: [\% #1]}}

\newcommand{\ucN}{\underline{\mathcal{N}}}
\newcommand{\sqbinom}[2]{\genfrac{[}{]}{0pt}{}{#1}{#2}}
\title{Pointed bases for infinite rank cluster algebras and monoidal categorifications}
\author{Fan Qin}
\address{}
\email{qin.fan.math@gmail.com}
\begin{abstract}
We introduce limit-mutation equivalence for seeds of possibly infinite rank and extend injective-reachability to this setting. We give criteria for the existence of positive compatibly pointed bases or common triangular bases. The positive basis criteria provide a uniform approach to establishing categorifications of cluster algebras by non-semisimple monoidal categories under mild conditions.

As an application, we show that, for symmetrizable Cartan data, the cluster structures on quantum unipotent subgroups are categorified by categories of finite dimensional graded modules of quiver Hecke algebras (KLR algebras). Moreover, the leading term of each exchange relation corresponds to the socle of the corresponding ordered product of two simple modules.

\end{abstract}

\maketitle
\tableofcontents{}

\section{Introduction}
\subsection{Background}

Cluster algebras were introduced by Fomin and Zelevinsky \cite{fomin2002cluster} as a combinatorial framework to the dual canonical bases of quantum groups \cite{Lusztig90} \cite{Lusztig91} \cite{Kas:crystal} and the theory of total positivity \cite{Lusztig96}. These algebras have distinguished elements called cluster variables, which are recursively defined and grouped into overlapping subsets called clusters. Cluster monomials are monomials of cluster variables in the same cluster. Under mild conditions, cluster algebras could be endowed with compatible Poisson structures, which lead to natural quantizations of these algebras \cite{BerensteinZelevinsky05}. Throughout this paper, by cluster algebras, we mean both classical and quantum cluster algebras unless otherwise specified. 

Roughly speaking, we can view a cluster algebra as an algebra endowed with charts. Indeed, the cluster variables in each cluster provide a collection of local coordinates in a toric chart, such that every algebra element has a Laurent expansion in these cluster variables. From this perspective, cluster algebras are very fundamental objects in mathematics. Therefore, it is unsurprising that many interesting algebras possess cluster structures, i.e., they are isomorphic to cluster algebras.

A cluster algebra is of finite rank if each cluster contains finitely many cluster variables. Roughly speaking, this means that it is the (quantized) coordinate ring of a finite dimensional variety. Let us recall some important problems and results about cluster algebras below, which are assumed to be of finite rank unless otherwise specified.

\subsubsection*{Positivity}
When the generalized Cartan matrix is symmetric, the dual canonical basis of the quantum group has various positivity properties. This phenomenon leads to the conjectural positivity properties of cluster algebras.

\begin{Conj}[Cluster positivity conjecture]\label{conj:cluster-positive}
The Laurent expansion of any cluster monomial in any cluster has non-negative Laurent coefficients.
\end{Conj}
Cluster algebras are recursively constructed from combinatorial data called seeds. Each seed includes a cluster and an exchange matrix whose unfrozen submatrix is skew-symmetric or, more generally, skew-symmetrizable. In the classical cases, Conjecture \ref{conj:cluster-positive} is proved by \cite{LeeSchiffler13} for skew-symmetric seeds and by \cite{gross2018canonical} for skew-symmetrizable seeds. In the quantum case, Conjecture \ref{conj:cluster-positive} is proved by \cite{davison2016positivity} for skew-symmetric seeds. It remains largely open for skew-symmetrizable seeds. See Section \ref{subsec:related}.

A basis of an algebra is said to be positive if its multiplication structure constants are non-negative. We say a cluster algebra is strongly positive if it has a positive basis that includes all cluster monomials. This implies Conjecture \ref{conj:cluster-positive}, see Lemma \ref{lem:pos-basis-LP}.

\subsubsection*{Well-behaved bases}
As one of the original motivations for introducing cluster algebras, Fomin and Zelevinsky have the following ambitious expectations \cite{fomin2002cluster}.
\begin{itemize}
\item The (quantized) coordinate rings of many interesting varieties from Lie theory are cluster algebras.
\item These algebras possess bases which contain all cluster monomials and are analogous to the dual canonical bases.    
\end{itemize}
So far, there is a growing list of Lie theoretic coordinate rings that possess cluster structures, see \cite{qin2023analogs} for more details.

In \cite{qin2017triangular}, the author introduced the notion of common triangular basis for a large family of quantum cluster algebras satisfying a technical condition called \emph{injective-reachability}. These bases are Kazhdan--Lusztig type bases that generalize the dual canonical bases of quantum unipotent subgroups \cite{qin2017triangular} \cite{qin2020dual}. By \cite{qin2023analogs}, for almost all known cluster algebras from Lie theory, the common triangular bases exist, which are positive when the generalized Cartan matrix is symmetric. 

By a well-behaved basis of a cluster algebra, we mean the basis is pointed (i.e., the basis elements have distinct leading degrees, see Section \ref{sec:Preliminaries-on-cluster}) and contains all cluster monomials. See Section \ref{subsec:related} for three well-behaved bases that have been extensively studied, including the common triangular bases. However, existing work does not provide well-behaved positive bases for skew-symmetrizable quantum cluster algebras.

\subsubsection*{Categorifications}

By a monoidal categorification of a cluster algebra $\alg$, we mean a finite length monoidal abelian category $\cT$, such that its (quantum) Grothendieck ring $K(\cT)$ possesses a cluster structure, and all cluster monomials correspond to isoclasses of simple objects up to powers of the quantum parameter $q$, see Section \ref{sec:monoidal} for more details. If we can find a monoidal categorification of $\alg$, then the basis $\SBase$ consisting of the (normalized) isoclasses of (self-dual graded) simple modules immediately provides a positive basis of $\alg$, which implies the strong positivity. Moreover, the comparison between cluster structures and monoidal categories might lead to discovery of new phenomena on both sides. 

Hernandez and Leclerc \cite{HernandezLeclerc09} proposed the study of monoidal categorifications of cluster algebras. It has been one of the most fruitful themes in the interaction between cluster algebras and representation theories in recent years, see Section \ref{subsec:related}. To the best of the author's knowledge, previous general results on monoidal categorifications in the above sense have been restricted to skew-symmetric cluster algebras.

For symmetrizable Cartan matrices, the integral half quantum groups $\kk[N_-]$ are isomorphic to the Grothendieck rings of categories of finite dimensional graded modules of quiver Hecke algebras. Correspondingly, the integral quantum unipotent subgroups $\kk[N_-(w)]$ are isomorphic to the Grothendieck rings of the corresponding subcategories. And we know $\kk[N_-(w)]$ possess cluster structures. The following categorification conjecture has been open for a long time.
\begin{Conj}\label{conj:symmetrizable-cat}
For a non-symmetric generalized Cartan matrix, the cluster monomials of $\kk[N_-(w)]$ correspond to the isoclasses of self-dual simples of quiver Hecke algebras up to powers of $q$.
\end{Conj}
If Conjecture \ref{conj:symmetrizable-cat} is proved, the basis formed by these isoclasses of simples becomes a positive and new well-behaved basis for quantum cluster algebras $\kk[N_-(w)]$ in skew-symmetrizable cases.

\subsubsection*{Infinite rank cluster algebras}
In existing literature, a cluster algebra is usually assumed to have finite ranks. However, the Grothendieck rings of many monoidal categories naturally arise as infinite-rank cluster algebras, see for example, \cite{hernandez2013cluster} \cite{geiss2024representations} \cite{geiss2026representations}. Moreover, in the study of cluster structures on Bott-Samelson varieties, the associated braid group action naturally lives in the infinite-rank setting, see \cite{qin2024infinite}. Therefore, it is desirable to extend the existing framework, such as the set of mutation equivalent seeds, injective-reachability, and criteria for bases to the infinite rank setting. 

In the previous work \cite{qin2024infinite}, the author extended certain cluster theoretic structures and results from finite rank to infinite rank by taking the colimit of the finite rank constructions, assuming a colimit process exists. A more conceptual, general, and straightforward theory for infinite rank cases is desired. 

\subsection{Main results}

\subsubsection*{Limit-mutation equivalent seeds}
For any given seed $\sd$, we have operations called mutations $\mu_k$ that generate new seeds from $\sd$. The mutations depend on the exchange matrix $\tB(\sd)$ of $\sd$. Choose any initial seed $\sd$. Let $\Delta^+_\sd$ denote the collection of seeds obtained by applying finite mutation sequences starting at $\sd$. 

A block is a possibly infinite mutation sequence of the form $\cdots \mu_{k_2}\mu_{k_1}$. In Section \ref{sec:limit-seed}, we consider any possibly infinite mutation sequence $\seq$ that is a concatenation of finitely many blocks, such that it is locally finite and admissible, i.e., $\seq$ stabilizes the exchange matrix. Now, let $\tDelta^+_\sd$ denote the collection of seeds $\sd'$, such that we have $\sd'=\seq \sd$ and $\sd=\seq'\sd'$ for some sequences $\seq,\seq'$ of this kind, and the associated mutation homomorphisms $\seq^*,(\seq')^*$ are mutually inverse. We say $\sd'$ is limit-mutation equivalent to $\sd$ and they are path connected by the sequences $\seq$, $\seq'$.

We prove good properties of the set of limit-mutation equivalent seeds $\tDelta^+_\sd$. By Theorem \ref{thm:finite-cv-containment}, for any seed $\sd'\in\tDelta^+_{\sd}$ and any finite subset $J\subseteq \Iufv$, the cluster variables $x_j(\sd')$ and the columns $\col_j\tB(\sd')$, $j\in J$, could be obtained in a seed $\tsd\in\Delta^+_\sd$. We deduce that the ordinary cluster algebra and upper cluster algebra constructed from seeds in $\tDelta^+_\sd$ are the same as those from the seeds in $\Delta^+_\sd$, see Corollary \ref{cor:inf-clAlg} and Theorem \ref{thm:inf-upClAlg}. By Theorem \ref{thm:merge-block}, any seed $\sd'\in \tDelta^+_\sd$ can be constructed as a limit $\sd'=\cdots \mu_{k_2}\mu_{k_1}\sd$ obtained from a single block. By Theorem \ref{thm:connect-subgraph}, any two seeds in $\tDelta^+_\sd$ sharing a finite set of cluster variables can be connected by a mutation sequence avoiding mutating these cluster variables. In Corollary \ref{cor:cluster-determine-B}, we prove that the cluster of $\sd'$ determines $\sd'$ up to permutation. Finite rank results such as the duality between $g$-vectors and $c$-vectors also extend to the infinite rank setting (Proposition \ref{prop:GC}).

In the finite rank case, the seed $\sd$ is said to be injective-reachable, if there is a seed $\sd[1]\in\Delta^+_\sd$ such that the leading Laurent degrees of their cluster variables are inverse to those of the initial cluster variables, up to coordinates at the frozen vertices. In this paper, we extend this notion to injective-reachability in the limit, such that we allow $\sd[1]$ to appear in the larger set $\tDelta^+_\sd$. This allows us to introduce common triangular bases and twist automorphisms of Donaldson-Thomas type (DT twist automorphisms) \cite{kimura2022twist} in the infinite rank setting, see Sections \ref{sec:DT} and \ref{sec:tri-basis}. Unlike \cite{qin2024infinite}, we do not need to assume a colimit process exists for introducing the common triangular bases. Many finite rank results extend to the infinite rank setting, including Proposition \ref{prop:inj-reachable-limit-extend}, Lemma \ref{lem:cpt-pointed-cm}, Theorem \ref{thm:subseed-inj-reachable}, and Theorem \ref{thm:common-triangular-limit-seed}.

\subsubsection*{Criteria for the existence of compatibly pointed bases and categorifications}
In \cite{qin2017triangular}, the author introduced bases of cluster algebras that are compatibly pointed, i.e., the basis elements have distinct leading degrees (dominance degrees) in each seed, and their degrees change according to the tropical mutation rules when the seed changes, see Sections \ref{sec:degrees} and \ref{sec:tropical}. In subsequent works \cite{qin2019bases} \cite{qin2020dual}, the author developed verification methods and introduce good conditions that guarantee their existence.

In the same spirit of the previous works \cite{qin2017triangular} \cite{qin2019bases} \cite{qin2020analog}, in Section \ref{sec:pointed_bases}, we investigate new combinations of good conditions, including pointedness, DT twist automorphisms, positivity, common triangularity, inclusion of some cluster monomials. These allow us to give new criteria for the existence of compatibly pointed bases $\base$ for possibly infinite rank cluster algebras $\alg$, which are positive or common triangular. 

Assume $\sd$ is injective-reachable in the limit from now on. Let $\alg=\alg(\sd)$ denote the ordinary cluster algebra $\clAlg$ or the upper cluster algebra $\upClAlg$. Notice that a compatibly pointed basis includes all cluster monomials in the infinite rank setting, see Lemma \ref{lem:cpt-pointed-cm}. 
\begin{itemize}
\item Assume $\base$ is a positive basis. Then it is compatibly pointed at all seeds if one of the following conditions is satisfied.
\begin{itemize}
\item (Theorem \ref{thm:chain-positive-pointed}) $\base$ is pointed at a chain of seeds $\sd[d]$, $d\in\Z$
\item (Theorem \ref{thm:DT-positive-pointed}) $\base$ is pointed at $\sd$ and is permuted by the canonical DT twist automorphism.
\item (Theorem \ref{thm:chain-admissible}) $\alg$ is of finite rank, $\base$ is pointed and contains the localized cluster monomials of the seeds in a certain connected subgraph of $\Delta^+$ containing $\sd[d]$, $d\in\Z$.
\end{itemize}
\item Assume $\can$ is the triangular basis at the seed $\sd$. Then it is the common triangular basis if one of the following conditions is satisfied.
\begin{itemize}
  \item (Theorem \ref{thm:two-seeds-triangular}) $\can$ is the weakly triangular basis at $\sd[1]$ or $\sd[-1]$.
  \item (Theorem \ref{thm:DT-triangular}) $\can$ is permuted by the canonical DT twist automorphism.
  \item (Theorem \ref{thm:admissible-extend}) $\alg$ is of finite rank, and $\can$ contains all cluster variables of the seeds in a certain connected subgraph of $\Delta^+$ containing $\sd[-1],\sd,\sd[1]$.
\end{itemize}
\end{itemize}
Notice that compatibly pointed bases $\base$ contain all cluster monomials.

In the infinite rank case, a key difference from the finite rank case is that our criteria could no longer rely on examining cluster monomials appearing along a finite mutation sequence from $\sd$ to $\sd[1]$. Correspondingly, our criteria rely more on connecting $\sd$ and $\sd[1]$ via degree-codegree, approximation by finite length sequences, and DT twist automorphisms.

 Assume $\alg$ is isomorphic to the (quantum) Grothendieck ring of a rigid monoidal category $\cT$. The (left) duality functor on $\cT$ often induces the canonical DT twist automorphism on a cluster algebra. Then Theorem \ref{thm:DT-positive-pointed} leads to a criterion for categorification of cluster algebras.
\begin{Thm}[{Theorem \ref{thm:rigid-categorification}}]\label{thm:intro-rigid-categorification}
Assume $\cT$ categorifies the initial cluster monomials, the duality functor induces the canonical DT twist automorphism, and the basis $\SBase$ consisting of its simple objects is pointed at the initial seed. In the quantum case, we also impose a mild condition on the bar-involution. Then $\cT$ categorifies $\alg$.
\end{Thm}

Cluster structures provide additional categorical information. Recall that for any seed $\sd$, the mutation $\mu_k$ at its vertex $k$ generates a new cluster variable $x'_k$, such that $x_k*x'_k=e+f$ for some cluster monomials $e,f$ in $\sd$ up to powers of $q$. Assume the cluster algebra is categorified by a monoidal category $\cT$ under mild conditions. By Lemma \ref{lem:nonsplit-seq}, the exchange relation could be lifted to two nonsplit short exact sequences $0\rightarrow E\rightarrow X_k\otimes X'_k \rightarrow F\rightarrow 0$ and $0\rightarrow F\rightarrow X'_k\otimes X_k \rightarrow E\rightarrow 0$ up to grading shift on $E,F$, where $X_k,X'_k,E,F$ categorify $x_k,x'_k,e,f$ respectively.

Moreover, we can determine the socle and head of the short exact sequences from cluster theory. We say $\sd$ satisfies (S) (the socle property) if the leading degree of $X_k\otimes X'_k$ coincides with the leading degree of its socle $E$, for all $k$; it satisfies (H) (the head property) if it coincides with that of its head $F$, for all $k$. By Proposition \ref{prop:extend-head-property}, if $\sd$ satisfies (S) (resp. (H)), so do all seeds in $\Delta^+_\sd$.

\subsubsection*{Applications}

Due to length limit, we only demonstrate our criteria by applying them to some finite rank cluster algebras in this paper. More applications will appear elsewhere. 

Consider the category $\cC_w$ consisting of finite dimensional graded modules of quiver Hecke algebras whose Grothendieck ring is isomorphic to the $\kk[N_-(w)]$. \cite{kashiwara2019localizations} \cite{kashiwara2024laurent} established its fundamental properties, such as the rigidity of its localization $\cC'_w$ and that its basis $\SBase$ consisting of simples is pointed at some seeds. $K[\cC'_w]$ is isomorphic to the integral quantum unipotent cell $\kk[N_-^w]$. We obtain the following result by applying our criterion Theorem \ref{thm:intro-rigid-categorification} to $\cC'_w$ and taking the restriction to $\cC_w$.
\begin{Thm}[{Theorem \ref{thm:categorify-KLR}}]\label{thm:intro-categorify-KLR}
For any symmetrizable generalized Cartan matrix, the quantum cluster algebra $\kk[N_-(w)]$ is categorified by $\cC_w$. In particular, Conjecture \ref{conj:symmetrizable-cat} is true. Moreover, all seeds satisfy (S) (the socle property).
\end{Thm}

\subsection{Related works}\label{subsec:related}
For the cluster positivity conjecture (Conjecture \ref{conj:cluster-positive}), partial results in the classical case were due to \cite{musiker2013bases} \cite{HernandezLeclerc09} \cite{Nakajima09}; partial results in the quantum case  were due to \cite{Qin10} \cite{Efimov11} \cite{KimuraQin14} \cite{DavisonMaulikSchuermannSzendroi13}. Recently, \cite{huang2024positivity} proved it for orbifolds in the quantum case. 

There are some previous works closely related to the common triangular bases. By \cite{qin2019compare} \cite{qin2020analog}, the common triangular bases introduced by the author coincide with the triangular bases for acyclic seeds introduced by Berenstein-Zelevinsky \cite{BerensteinZelevinsky2012}, which were constructed very differently. Recently, the author and Shen \cite{qin2026band} proved that the band basis for an unpunctured surface is the common triangular basis. While the author was preparing this work, \cite{fei2026common} claimed the common triangular bases exist for all injective-reachable finite rank quantum upper cluster algebras. 

It has been established now that the dual canonical bases of integral quantum unipotent subgroups $\kk[N_-(w)]$ contain all cluster monomials. This result is achieved by the following works independently on two completely different approaches.
\begin{itemize}
  \item \cite{qin2017triangular} proved it for type $ADE$, and for adapted $w$ in symmetric Kac-Moody type. \cite{qin2020dual} proved it for all symmetrizable Kac-Moody type.
  \item \cite{Kang2018} proved it for all symmetric Kac-Moody type. \cite{mcnamara2021cluster} extends their result to all symmetrizable Kac-Moody type.
\end{itemize}
These dual canonical bases are also common triangular bases, see \cite{qin2017triangular} \cite{qin2020dual}.

Another two families of well-behaved bases have been extensively studied.
\begin{itemize}
  \item The generic bases for classical cluster algebras in the sense of \cite{dupont2011generic}: For the coordinate rings of unipotent subgroups associated with symmetric Cartan data, these bases coincide with Lusztig's dual semicanonical bases \cite{lusztig2000semicanonical} by \cite{GeissLeclercSchroeer10b}. Based on \cite{plamondon2013generic}, \cite{qin2019bases} proved their existence for all injective-reachable skew-symmetric upper cluster algebras. In most surface cases, they coincide with the bangle basis \cite{musiker2013bases} \cite{geiss2023bangle}. See also \cite{ding2009integral} for calculation for tame quivers. 
  \item The theta basis in the sense of \cite{gross2018canonical}: These bases exist for a large family of classical cluster algebras including those injective-reachable ones. Moreover, the classical result could be lifted to the quantum level in skew-symmetric cases \cite{davison2019strong}. They are positive bases in these cases. By \cite{MandelQin2021}, for connected surfaces other than once-punctured torus, the bracelets bases \cite{fock2006moduli} \cite{musiker2013bases} coincide with the theta bases.
\end{itemize}

Some results on monoidal categorifications of cluster algebras include:
\begin{enumerate}
  \item Monoidal categories from quantum loop algebras:
  
  \cite{HernandezLeclerc09} \cite{hernandez2013cluster} introduce several subcategories of the finite dimensional representations of quantum loop algebras whose Grothendieck rings possess cluster structures. Also, \cite{kashiwara2020categories} proposed infinite rank cluster structures on Hernandez--Leclerc's skeleton categories. Previously, the remaining problem was to verify that all cluster monomials correspond to simple objects (simples for short). Partial results were due to \cite{Nakajima09}.
  \begin{itemize}
  \item For symmetric finite types, the finite rank case was solved by \cite{qin2017triangular}. Indeed, the result could be extended to the infinite-rank case by taking the colimit as in \cite{qin2024infinite}.
  \item For all finite types in possibly infinite rank cases, \cite{kashiwara2021monoidal} solved the problem in the classical case by a different method. A quantum analogue was given in \cite{fujita2022isomorphisms} \cite{fujita2023isomorphisms}.
  \end{itemize}
  More recently, cluster structures have been found on the Grothendieck rings of categories of representations of shifted quantum affine algebras \cite{geiss2024representations}\cite{geiss2026representations}.
  \item Monoidal categories from quiver Hecke algebras:

  Take any symmetrizable Kac-Moody algebra $\frg$ and Weyl group element $w$. The cluster structure on the (quantized) coordinate ring $\kk[N_-(w)]$ of a unipotent subgroup was established by \cite{GeissLeclercSchroeer10} \cite{GeissLeclercSchroeer11} \cite{GY13} for symmetric types; the results in \cite{GY13} extend to symmetrizable types \cite{goodearl2020integral} (see also \cite{qin2020dual}). Since half quantum groups $\kk[N_-]$ are isomorphic to the Grothendieck rings of the categories of finite dimensional modules of quiver Hecke algebras (KLR algebras) \cite{KhovanovLauda08} \cite{khovanov2011diagrammatic} \cite{Rouquier08}, their subalgebras $\kk[N_-(w)]$ are isomorphic to the Grothendieck rings of the corresponding Serre subcategories. 
  \begin{itemize}
    \item By \cite{qin2017triangular}, the cluster monomials of $\kk[N_-(w)]$ correspond to simple modules for symmetric finite types and, when $w$ is adapted, for symmetric Kac-Moody types.
    \item Using a different method, \cite{Kang2018} showed that the cluster monomials correspond to simple modules for all symmetric Kac-Moody types. 
  \end{itemize}
  \item Subcategories of (1)(2):
  
  \cite{qin2023analogs} showed that almost all known Lie-theoretic cluster algebras are quasi-categorified by subcategories of those categories from quiver Hecke algebras or from quantum loop algebras. 

  In paticular, for symmetric finite Cartan types, \cite{qin2023analogs} constructed subcategories $\cC_\beta$ of (1) which are parameterized by positive braids $\beta$, and showed that they provide monoidal categorifications of half-decorated quantum double Bott Samelson cells parameterized by $\beta$. \cite{qin2024infinite} showed that these algebras are isomorphic to subalgebras of bosonic extensions \cite{kashiwara2024braid}.

  Independently, \cite{KKOP25} constructed subcategories $\cC'_\beta$ parameterized by positive braids $\beta$ with a general choice of the $Q$-datum and showed that they categorify the corresponding bosonic extensions for symmetric finite Cartan types. For the canonical chocie of $Q$-datum, $\cC'_\beta$ and $\cC_\beta$ are the same.
  
  Using methods in \cite{qin2023analogs} \cite{Kang2018} \cite{KKOP25}, \cite{bi2026monoidal}\cite{bi2026monoidalbraid} formulated (localized) subcategories that categorify the coordinate rings of open Richardson varieties and braid varieties for symmetric finite Cartan types.
  \item Monoidal categories from affine Grassmannians and Coulomb branches:
  
  Recent progress includes \cite{cautis2019cluster} \cite{cautis2023canonical} \cite{liu2026categorified}. See also \cite{schrader2019k} for a cluster Poisson algebra structure appears in this setting.
\end{enumerate}

Earlier works on infinite-rank cluster algebras include \cite{gratz2015cluster} \cite{grabowski2018graded} and \cite{qin2024infinite}, which mostly focus on the colimit construction. Infinite mutation sequences were investigated in \cite{LiuPan2025} under different requirements. 

\subsection{Contents}
In Section \ref{sec:Preliminaries-on-cluster}, we recall preliminaries on cluster algebras that are of possibly infinite rank following \cite{qin2024infinite}.

In Section \ref{sec:limit-seed}, we introduce limit-mutation equivalent seeds, study their properties, and extend injective-reachability, common triangular bases, and DT twist-automorphisms to the infinite rank setting.

In Section \ref{sec:pointed_bases}, we present some useful lemmas for cluster algebras, and then give criteria for the existence of positive compatibly pointed bases and common triangular bases in the possibly infinite-rank setting.

In Section \ref{sec:monoidal}, we recall the notion of monoidal categorifications and prove some new properties (Lemma \ref{lem:nonsplit-seq}, Proposition \ref{prop:extend-head-property}) and a general criterion (Theorem \ref{thm:rigid-categorification}).

In Section \ref{sec:applications}, we apply our criteria to cluster structures on quantum unipotent subgroups.

\subsection{Convention}\label{subsec:convention}
Denote $[a]_+=\max(a,0)$ and $[a]_-=\min(a,0)$ for $a\in\R$ and extend these definitions to $\R^n$ componentwise.

 For any $I\times J$-matrix $Z$, we denote its transpose by $Z^T$ and its $(i,j)$-entry by $Z_{ij}$ or $Z_{i,j}$. For subsets $I'\subseteq I$, $J'\subseteq J$, we use $Z_{I',J'}$ to denote its submatrix with entries in $(i,j)\in I'\times J'$. We use $\col_k Z$ to denote the $k$-th column of $Z$. We use $\col_i Z$ and $\row_i Z$ to denote the $i$-th column and the $i$-th row of $Z$, respectively.

 We use $\Z^{(I)}$ to denote the elements in $\Z^I$ with finite support. If $J$ is a subset of $I$, we use $\pr_{J}$ to denote the natural projection from $\Z^{(I)}$ to $\Z^{(J)}$.

 Any skew-symmetric $\Z$-matrix $Z=(b_{ij})_{i,j\in I}$ is the adjacency matrix of a quiver $\tQ$ such that $b_{ij}$ equals the number of arrows from $i$ to $j$ minus that from $j$ to $i$. 

 For a $\Z$-lattice $L$, we denote $L_\Q=L\otimes_\Z \Q$ and $L_\R=L\otimes_\Z \R$.

\section*{Acknowledgments}
The author thanks Myungho Kim for explaining the results of \cite{kashiwara2024laurent} to him. He thanks Ryo Fujita for helpful discussion on quantum loop algebras.

\section*{AI usage}
AI was used as an auxiliary tool to examine previous versions of the manuscript. The author takes full responsibility for the content of the paper.

\section{Basics on infinite rank cluster algebras\label{sec:Preliminaries-on-cluster}}

In this section, we recall cluster algebras which could be infinite rank following \cite{qin2024infinite}. When established results in finite principal ranks also hold at the infinite rank by the same proof, we present it without repeating the proof.

\subsection{Seeds}

Choose and fix a countable index set $I$ together with a partition $I=I_{\ufv}\sqcup I_{\fv}$ into unfrozen and frozen parts, respectively. Elements of $I$ are called vertices. By countable, we allow $I$ to be finite. Choose $\symm_i\in \N_{>0}$, $i\in I$, called (right) symmetrizers. 

Let there be given a $\Q$-matrix $(b_{ij})_{i,j\in I}$ such that $b_{ij}\symm_j=-b_{ji}\symm_i$. Define the exchange matrix \( \tB:=(b_{ik})_{i\in I,k\in I_{\ufv}} \) and the principal matrix $B:=\tB_{I_{\ufv}\times I_{\ufv}}$. We assume $\tB$ to be a $\Z$-matrix which is column finite, i.e., its $k$-th column $\col_k\tB$ has at most finitely many non-zero entries, $\forall k\in I_{\ufv}$. Such a $\tB$ is called an exchange matrix. Two vertices $i,j$ are adjacent if $b_{ij}\neq 0$. For convenience, we also assume $b_{ki}\in\Z$ for $k\in\Iufv,i\in I$ in this paper.

A vertex $i\in I$ is said to be isolated if $b_{ij}=0$ for all $j\in I$.  

Following the conventions in \cite{gross2018canonical} \cite{bridgeland2017scattering}, introduce the following lattices associated with $\sd$:
\[
  \begin{aligned}
    \MCone &= \oplus_{i\in I}\Z f_i  \\
    \MCone_{\fv}&= \oplus_{i\in I_{\fv}}\Z f_i  \\
    \NCone&=\oplus_{i\in I}\Z e_i\\
    \NCone_{\ufv}&=\oplus_{k\in I_{\ufv}}\Z e_k
  \end{aligned}
\]
Introduce the $\Z$-bilinear $\Q$-valued pairing between $\MCone$, $\NCone$ such that $\langle f_i,e_j\rangle=\delta_{ij}\frac{1}{\symm_i}$. We could extend it to a pairing between $\MCone_\Q:=\MCone\otimes_\Z \Q$ and $\NCone_\Q:=\NCone\otimes_\Z\Q$.

We have a linear map $p^*$ from $\NCone$ to $\MCone_\Q$ such that 
\[
p^*(e_i):=\sum_{j\in I} b_{ji}f_j.
\]
Throughout the paper, we always assume that the restriction $p^*|_{\NCone_{\ufv}}$ is injective unless otherwise specified. Identify $\MCone,\NCone$ with the lattice $\Z^{(I)}$ such that $f_i,e_i$ correspond to the $i$-th unit vector, where $\Z^{(I)}$ denotes the subset of finite support elements in $\Z^I$. Then we can write $p^*(e_i)=\tB e_i$.

Introduce the following cones:
\[
  \begin{aligned}
        \NCone^{\oplus}:=\oplus_{k\in I_{\ufv}}\N e_k,\\
        (\MCone)^{\oplus}:=p^*(\NCone^\oplus).
  \end{aligned}
\]
Let $<$ be the natural partial order on  $\NCone^{\oplus}\simeq \N^{(I_{\ufv})}$. Following \cite[Definition 3.1.1]{qin2017triangular}, we introduce the following partial order on $\MCone$, which also appears in \cite[Proof of Proposition 4.3]{cerulli2015caldero}. 
\begin{Def}[{Dominance order}]
For $g,h\in \MCone$, we say $g$ dominates $h$, denoted $h\preceq_\sd g$, if $h\in g+(\MCone)^{\oplus}$. Denote $h\prec_{\sd}g$ if further $h\neq g$.
\end{Def}

Let $\lambda$ be a $\Z$-valued bilinear form on $\MCone$ that is a compatible Poisson structure, i.e., it is skew-symmetric and satisfies
\[
  \lambda(f_i,p^*e_k)=-\delta_{ik}\diag_k,\ \forall i\in I,k\in\Iufv,\\
\]  
for some $\diag_k\in \N_{>0}$, called quantization scalars. One could also work with $\Q$-valued compatible Poisson structures as in \cite{MandelQin2021}.

We define the associated quantization matrix at $\sd$ to be $\Lambda=(\Lambda_{ij})_{i,j\in I}=(\lambda(f_i,f_j))$. In this case, the pair $(\tB,\Lambda)$ satisfies $(\Lambda\tB)_{ik}=-\delta_{ik}\diag_k$, $\forall i\in I,k\in \Iufv$. Correspondingly, it is called compatible following \cite{BerensteinFominZelevinsky05}.

\begin{Def}
A classical seed $\sd$ is a collection \( I,I_{\ufv},(\symm_i)_{i\in I},\tB,(x_i)_{i\in I} \), where $x_i$ are indeterminates called cluster variables or $x$-variables. A quantum seed is a classical seed $\sd$ endowed with a compatible Poisson structure $\lambda$ or, equivalently, a collection \( I,I_{\ufv},(\symm_i)_{i\in I},\tB,\Lambda,(x_i)_{i\in I} \). We define the rank and the principal rank of $\sd$ to be the cardinalities $|I|$ and $|\Iufv|$, respectively.
\end{Def}
The seed $\sd$ is said to be skew-symmetric (resp. skew-symmetrizable) if $B$ is. The matrix $\tB$ is called the $\tB$-matrix or the exchange matrix and $\Lambda$ the $\Lambda$-matrix or the quantization matrix.

We often append $(\sd)$ to a mathematical object if it is associated with $\sd$. 

For any permutation $\sigma$ of $I$, we introduce the permuted seed $\sigma \sd$ as follows: \( I(\sigma\sd):= I\), $I_{\ufv}(\sigma\sd):=\sigma I_{\ufv}$, \( x_{\sigma i}(\sigma\sd):=x_i \), \( \symm_{\sigma i}:=\symm_i \), \( b_{\sigma i,\sigma j}(\sigma \sd):=b_{ij} \) and, in the quantum case, $\Lambda_{\sigma i,\sigma j}(\sigma \sd):=\Lambda_{ij}$. For convenience, we often identify the data associated with $\sigma \sd$, $\sd$, by relabeling the vertices via $\sigma$.

Throughout the paper, we let $\kk$ denote $\Z$ in the classical case and $\Z[q^{\pm\Hf}]$ in the quantum case, where $q^\Hf$ is a formal parameter. We might also use $\Z[q^{\pm\Hf}]$ in a uniform statement for both the classical case and the quantum case, where $q^{\Hf}$ is understood as $1$ for the classical case. We define $\kk_+=\N$ in the classical case and $\kk_+=\N[q^{\pm\Hf}]$ in the quantum case, whose elements are said to be non-negative.

We associate to $\sd$ the torus algebra $\LP$ as the Laurent polynomial ring $\kk[x_i^{\pm}]_{i\in I}$, whose commutative product is denoted by $\cdot$. Identify $\LP$ with the group ring $\kk[\MCone]=\oplus_{m\in\MCone} \kk x^m$ such that $x_i$ is identified with $x^{f_i}$. 

If $\sd$ is a quantum seed, we also have the following twisted product $*$, which is the default ring multiplication for $\LP$:
\[
  x^g*x^h=q^{\Hf\lambda(g,h)}x^{g+h},\ \forall g,h\in \MCone.
\]

Introduce the bar-involution $\overline{(\ )}$ on $\LP$ as the anti-automorphism such that $\overline{q^\alpha x^g}=q^{-\alpha}x^g$.

Let $\cF$ denote the fraction field of the skew-field of fractions of $\LP$, see \cite{qin2024infinite}. Elements in $\cF$ will be called rational functions in the cluster variables of $\sd$. For any $i\in I$, we have the valuation map $\nu_i$ on $\LP$ such that $\nu_i(x_j)=\delta_{ij}$, which counts the order of vanishing of a Laurent polynomial at $x_i$, see \cite{qin2023analogs}. It extends to the  valuation $\nu_i$ on $\cF$. Define the partial compactification $\bLP$ of $\LP$ as the subring generated by $x_k^{\pm}$, $k\in I_{\ufv}$ and $x_j$, $j\in I_{\fv}$. Then $\bLP=\{z\in\LP\mid \nu_j(z)\geq 0,\ \forall j\in I_{\fv}\}$.

We call $x^m\in\LP$ a cluster monomial of $\sd$ if $m\in \N^{(I)}$, a localized cluster monomial of $\sd$ if $m\in \N^{(\Iufv)}\oplus \Z^{(I_{\fv})}$, a frozen variable if $m=f_j$ for $j\in \Ifv$, and a frozen factor if $m\in \Z^{(\Ifv)}$. We use $\CV(\sd)$ to denote the set of cluster variables, $\CM(\sd)$ to denote the set of cluster monomials.

Let $\frGroup$ denote the set of frozen factors. We say a subset $Z$ of $\LP$ factors through $\frGroup$ if for any $z\in Z$, $p\in \frGroup$, we have $p\cdot z\in Z$.

Denote $y^n:=x^{p^*(n)}$ and $y_k:=x^{p^*(e_k)}$, where $n=(n_k)_{k\in \Iufv}\in\NCone_{\ufv}$ and $k\in \Iufv$. Consider the subalgebra $\kk[\NCone^\oplus]:=\oplus_{n\in \NCone^{\oplus}} \kk y^n$ in $\LP$. It has the natural $J$-adic completion $\widehat{\kk[\NCone^\oplus]}$ with respect to the ideal $J$ generated by $y_k$, $k\in I_{\ufv}$, whose elements are formal series in the $y$-variables with finitely many monomials in each total degree. Introduce the following formal completion of $\LP$:
\[
\begin{aligned}
  \hLP&:=\LP\otimes_{\kk[\NCone^\oplus]} \widehat{\kk[\NCone^\oplus]}.
\end{aligned}
\]

Introduce indeterminates $Y_k$ for $k\in \Iufv$, called the (unfrozen) $Y$-variables of $\sd$. Introduce the torus algebra $\LP_Y:=\oplus_{n\in\NCone_{\ufv}} \kk Y^n\simeq \kk[Y_k^\pm]_{k\in \Iufv}$ with the commutative product $\cdot$, such that $Y^{e_k}$ is identified with $Y_k$. Endow it with the twisted product $*$ such that $Y_i*Y_j:=q^{\Hf{\lambda(p^*(e_i),p^*(e_j))}}Y_i\cdot Y_j$, which will be its default multiplication. Let $\cF_Y$ denote the skew-field of fractions of $\LP_Y$.

Let $\kk\llb Y_k \rrb_{k\in \Iufv}$ denote the ring of formal series which have finitely many monomials in each total degree. We have a natural $\kk$-algebra embedding $p^*$ from $\LP_Y$ to $\LP$ such that $p^*(Y_k)=y_k$. It induces an isomorphism $p^*:\kk\llb Y_k \rrb_{k\in \Iufv}\simeq \widehat{\kk[\NCone^\oplus]}$.

When we want to emphasize that the data is associated with $\sd$, we decorate it by $(\sd)$. Conversely, if the context is clear, we omit the symbol $\sd$.

\subsection{Mutations}
Choose any $k\in \Iufv$ and sign $\varepsilon\in\{\pm\}$. Introduce the $I\times I$ matrices $\tE_{\varepsilon}$ and $\tF_{\varepsilon}$ as follows:
\[
  \begin{aligned}
    (\tE_\varepsilon)_{ij} &= \begin{cases}
      -1& i=j=k\\
      [-\varepsilon b_{ik}]_+& i\neq j, j=k\\
      \delta_{ij}& j\neq k\\
    \end{cases}  \\
    (\tF_\varepsilon)_{ij}&=\begin{cases}
      -1&i=j=k\\
      [\varepsilon b_{kj}]_+& i=k,j\neq k\\
    \delta_{ij}& i\neq k
    \end{cases} 
  \end{aligned}
\]
Denote their principal submatrices $E_{\varepsilon}:=(\tE_{\varepsilon})_{I_{\ufv},I_{\ufv}}$ and $F_{\varepsilon}:=(\tF_{\varepsilon})_{I_{\ufv},I_{\ufv}}$.

For any $k\in I_{\ufv}$, we introduce an operation $\mu_k$ on $\sd$, which provides us the new seed $\sd':=\mu_k\sd=(I,I_{\ufv},(\symm_i)_{i\in I}, \tB',(x'_i)_{i\in I})$, such that \( (b'_{ij})_{i,j\in I}:=\tE_{\varepsilon} (b_{ij})_{i,j\in I} F_{\varepsilon}\), \( \tB':=(b'_{ij})_{I,\Iufv} \). In the quantum case, we also introduce $\Lambda'=(\tE_\varepsilon)^T \Lambda \tE_{\varepsilon}$ to make $\sd'$ into a quantum seed. Notice that $\tB',\Lambda'$ are well-defined, compatible, and $\tB'$ is column-finite. We denote $\tB'=\mu_k \tB$ and $\Lambda'=\mu_k \Lambda$ for convenience.

We will decorate the data associated with $\sd'$ by $'$ for convenience. It is straightforward to verify that we have
\[
  b'_{ij}=\begin{cases}
  -b_{ij}& i=k\text{ or }j=k\\
  b_{ij}+b_{ik}[\varepsilon b_{kj}]_+ + [-\varepsilon b_{ik}]_+ b_{kj}& k\neq i,j
  \end{cases}
\]

Let us introduce the linear map $\tau_{k,\varepsilon}$ from $(\MCone)'$ to $\MCone$, such that $\tau_{k,\varepsilon}(f'_j)=\sum (\tE_{\varepsilon})_{ij} f_i$. Similarly, introduce the linear map $\tau^N_{k,\varepsilon}$ from $\NCone'$ to $\NCone$ such that $\tau^N_{k,\varepsilon}(e'_j)=\sum (\tF_{\varepsilon})_{ij} e_i$. Notice that $\tau^N_{k,\varepsilon}$ restricts to a linear map from $\NCone'_{\ufv}$ to $\NCone_{\ufv}$. Then $\tau_{k\varepsilon}$ preserves the pairing $\langle\ ,\ \rangle$.

The compatible Poisson structure $\lambda$ on $\MCone$ is transported to the compatible Poisson structure $\lambda'$ on $(\MCone)'$ such that $\lambda'(g',h'):=\lambda(\tau_{k\varepsilon} g',\tau_{k\varepsilon}h')$. $\Lambda'$ is the corresponding matrix. When we identify $\MCone$ with $(\MCone)'$ via $\tau_{k\varepsilon}$, we view $\lambda$ and $\lambda'$ as the same bilinear form and simply denote it by $\lambda$.

We introduce the $\kk$-algebra isomorphism $\mu_k^*:\cF'\simeq \cF$:
\[
  \mu_k^* x'_i:=\begin{cases}
    x_i&i\neq k\\
    x_k^{-1}\cdot (x^{\sum_{j\in I}[-b_{jk}]_+f_j}+x^{\sum_{i\in I}[b_{ik}]_+ f_i})& i=k
  \end{cases}.
\]
For convenience, we will often identify $\cF'$ and $\cF$ via $\mu_k^*$ and omit the symbol $\mu_k^*$. In this convention, the $k$-th exchange relation of $\sd$ is
\[
  x_k*x'_k=q^{\Hf\lambda(f_k,[-\col_k\tB]_+)}x^{[-\col_k\tB]_+}+q^{\Hf\lambda(f_k,[\col_k\tB]_+)}x^{[\col_k\tB]_+}.
\]
It is well known that $\mu_k$ and $\mu_k^*$ do not depend on the choice of the sign $\varepsilon$. Moreover, $\mu_k$ is an involution. $\mu_k$ is called the mutation of $\sd$ at $k$ or in the direction $k$.

We also introduce an isomorphism $\mu_k^*:\cF_Y'\simeq \cF_Y$, such that $p^*_{\sd}\mu_k^*=\mu_k^*p^*_{\sd'}$. We refer the reader to \cite[(2.4)]{qin2020dual} for the quantum version. In the classical case, we have
\begin{equation}
  \label{eq:mutation-y}
  \begin{aligned}
    \mu_k^*(Y'_i)&=Y_i\cdot (Y_k)^{[\varepsilon b_{ki}]_+}\cdot (1+(Y_k)^{\varepsilon})^{-b_{ki}},\ \forall i\neq k\in\Iufv,\\    
    \mu_k^*(Y'_k)&=(Y_k)^{-1}.
  \end{aligned}
\end{equation}
Notice that both choices of the sign $\varepsilon\in\{\pm\}$ produce the same rational functions. We call \eqref{eq:mutation-y} the mutation rule of the $Y$-variables.

For $i\neq k$, the valuations $\nu^\sd_i$ on $\cF$ and $\nu^{\sd'}_i$ on $\cF'$ satisfy $\nu^{\sd'}_i(z)=\nu^{\sd}_i(\mu_k^* z)$ for $z\in \cF'$, see \cite[Lemma 2.12]{qin2023analogs}. So we simply denote it by $\nu_i$ in this case.

A mutation sequence is a finite sequence of mutations $\seq:=\seq_{\uk}:=\mu_{k_l}\cdots \mu_{k_2}\mu_{k_1}$, read from right to left, where $\uk=(k_1,k_2,\ldots)$ is a sequence of vertices in $I_{\ufv}$. Introduce the mutation isomorphism $\seq^*:=\mu_{k_1}^*\mu_{k_2}^*\cdots \mu_{k_l}^*$, read from right to left. 

Take any permutation $\sigma$ of $I$. It induces an identification $\cF(\sd)\rightarrow \cF(\sigma\sd)$ such that $x_i(\sd)$ is identified with $x_{\sigma i}(\sigma \sd)$. We call the composition of $\seq$ and $\sigma$ a permutation mutation sequence, and denote it by $\seq^\sigma$. We also introduce the mutation sequence $\sigma\seq:=\seq_{\sigma \uk}$, where $\sigma\uk=(\sigma k_1,\sigma k_2,\ldots)$.

For any given initial seed $\sd_0$, let $\Delta^+:=\Delta^+_{\sd_0}$ denote the set of seeds obtained from $\sd_0$ by any mutation sequence. We have $\Delta^+_{\sd_0}=\Delta^+_\sd$ for any $\sd\in\Delta^+_{\sd_0}$. We further endow it with a graph structure such that any two seeds $\sd,\mu_k\sd$ are connected by an unoriented edge labeled by $k$. We could use $\Delta^{+,\sigma}$ to denote the seeds obtained from $\sd_0$ by any permutation mutation sequences.

\subsection{Cluster algebras}

Choose and fix an initial seed $\sd_0$. Identify all $\cF(\sd)$, $\sd\in\Delta^+$, by mutation isomorphisms. 

The (partially compactified) ordinary cluster algebra $\bClAlg$ is defined to be the $\kk$-algebra generated by all cluster variables $x_i(\sd)$, $i\in I$, $\sd\in\Delta^+$. The (localized) ordinary cluster algebra $\clAlg$ is defined to be its localization at the frozen variables $x_j$, $j\in\Ifv$.

The (partially compactified) upper cluster algebra $\bUpClAlg$ is defined to be the $\kk$-algebra $\bUpClAlg:=\cap_{\sd\in\Delta^+}\bLP(\sd)$, where the intersection is taken in any chosen skew-field of fractions $\cF(\sd)$. The (localized) upper cluster algebra $\upClAlg$ is $\upClAlg=\cap_{\sd\in\Delta^+}\LP(\sd)$. It is the localization of $\bUpClAlg$ at $\frGroup$. By \cite{fomin2002cluster}\cite{BerensteinZelevinsky05}, we have $\bClAlg\subset \bUpClAlg$ and $\clAlg\subset \upClAlg$.

Notice that we have $\bUpClAlg=\{z\in \upClAlg\mid \nu_j(z)\geq 0,\forall j\in \Ifv\}$. Notice that the value of $\nu_j$ for $j\in \Ifv$ is independent of the choice of $\cF(\sd)$.

\begin{Thm}[{Starfish lemma \cite{BerensteinFominZelevinsky05}\cite{BerensteinZelevinsky05}}]\label{thm:starfish}
If $|I|<\infty$, then $\upClAlg=\LP(\sd_0)\cap(\cap_{k\in I_{\ufv}}\LP(\mu_k\sd_0))$.
\end{Thm}
By using valuations $\nu_j$, $j\in \Ifv$, it is straightforward to deduce from Theorem \ref{thm:starfish} that we have 
\[
\bUpClAlg=\bLP(\sd_0)\cap(\cap_{k\in I_{\ufv}}\bLP(\mu_k\sd_0))
\]
when $|I|<\infty$. Under appropriate conditions, the condition $|I|<\infty$ could be further removed, see \cite{qin2024infinite} for details.

\subsection{Degrees and pointedness}\label{sec:degrees}
Choose and fix a seed $\sd$. 
\begin{Def}[{\cite{qin2017triangular}\cite{qin2020analog}}]
Take any element $z\in\hLP$ and denote it as $z=\sum_{m\in\MCone}c_m x^m$, where $m\in \MCone$. 

We say $z$ has degree $g$, denoted $\deg^\sd z=g$, if $\{m|c_{m}\neq 0\}$ has a unique $\prec_\sd$-maximal element $g$. We say it is pointed at $g$, or $g$-pointed, if moreover, $c_g=1$. If $z$ is $g$-pointed, we define the (degree) normalization of $q^\alpha z$ to be $[q^\alpha z]^\sd:=z$, where $\alpha\in\Hf\Z$.

If $z\in\LP$, we say $z$ has codegree $h$, denoted $\codeg^\sd z=h$, if $\{m|c_{m}\neq 0\}$ has a unique $\prec_\sd$-minimal element $h$. We say it is copointed at $h$, or $h$-copointed, if moreover, $c_h=1$. If $z$ is $h$-copointed, we define the (codegree) normalization of $q^\alpha z$ to be $\{q^\alpha z\}^\sd:=z$, where $\alpha\in\Hf\Z$.

We say $z\in\LP$ is bipointed at degree $(g,h)$ if it is $g$-pointed and $h$-copointed. In this case, define its support dimension to be $\suppDim z\in \NCone$, which is determined by $h=g+p^*(\suppDim z)$. 
\end{Def}
When the context is clear, we omit the symbol $\sd$ in these definitions.

By our definition, copointed elements necessarily belong to $\LP$. When $z$ is $g$-pointed, it takes the form $z=x^g\cdot (\sum_{n\in\NCone^\oplus}b_n y^n)$ with $b_0=1$. The formal series $\sum_n b_n Y^n$ is called the $F$-function of $z$. It is called the $F$-polynomial if it is a polynomial.

\begin{Def}[Pointed set and topological basis]
A subset $Z$ of $\hLP$ is said to be $\Theta$-pointed for some subset $\Theta\subseteq \MCone$ if $Z$ takes the form $\{Z_m\mid m\in \Theta \}$ such that $Z_m$ are $m$-pointed.

If $Z$ is $\MCone$-pointed, we call it a topological basis of $\hLP$.
\end{Def}

Let $Z=\{ Z_m\mid m\in \MCone\}$ be any $\MCone$-pointed subset of $\LP$. Following \cite[Section 4]{qin2019bases}, for any $z\in\hLP$, we have a unique decomposition in $\hLP$:
\begin{align}
   z=\sum c_m Z_m,\ c_m \in \kk,    \label{eq:tri-decomp}
\end{align}
such that the $\prec_\sd$-maximal elements of $\{m\mid c_m\neq 0\}$ coincide with the $\prec_\sd$-maximal Laurent degrees of $z$. \eqref{eq:tri-decomp} is called the $\prec_\sd$-decomposition of $z$ into $Z$. It is a convergent sum under appropriate topology (\cite{davison2019strong}). In this sense, we call $Z$ a topological basis.

When $z$ is $g$-pointed for some $g\in\MCone$, \eqref{eq:tri-decomp} is also called a $\prec_\sd$-unitriangular decomposition. In this case, we must have $c_g=1$. It is further called a $(\prec_\sd,\mm)$-unitriangular decomposition if $c_m$ belongs to $\mm:=q^{-\Hf}\Z[q^{-\Hf}]$ for all $m\neq g$.

\begin{Thm}[{\cite{FominZelevinsky07}\cite{gross2018canonical}}]\label{thm:cluster-expansion}
The cluster expansion of any localized cluster monomial $z$ takes the following form in $\LP$:
\begin{align}
   z=x^{g}\cdot (\sum b_n y^n),\ b_0=1,b_n\in\kk.  \label{eq:cluster-expansion}.
\end{align}

The degree $g$ of $z$ belongs to $\Z^{(I)}$ under the identification $\MCone\simeq \Z^{(I)}$. It is called the (extended) $g$-vector of $z$. $F_z:=\sum_n b_n Y^n$ is called the $F$-polynomial of $z$. Moreover, $z$ is bipointed. Different localized cluster monomials of $\upClAlg$ have different $g$-vectors. 
\end{Thm}
We call $\pr_{\Iufv}g$ the principal $g$ vector of $z$. $\pr_{\Iufv}g$ is  independent of the frozen part $\tB_{\Ifv,\Iufv}$ if $z$ is a monomial of unfrozen cluster variables. Similar result holds for the $F$-polynomial up to a change of rescaling quantum parameter, see Section \ref{sec:similarity}.

Take any $\sd'\in\Delta^+_\sd$. $\deg^\sd x_i(\sd')$ is called the $i$-th extended $g$-vector of $\sd'$ with respect to $\sd$, and $\pr_{\Iufv}\deg^\sd x_i(\sd')$ the $i$-th principal $g$-vector of $\sd'$ with respect to $\sd$. It is known that different unfrozen cluster variables have different principal $g$-vectors.

By the mutation rule \eqref{eq:mutation-y}, for any $k\in\Iufv$, $y_k(\sd')$ is a rational function in the initial $y$-variables. It is a pointed element of $\hLP(\sd)$ whose formal Laurent expansion could be computed from \eqref{eq:cluster-expansion}. Indeed, there is a vector $c_k(\sd')\in\Z^{(\Iufv)}$, called the $k$-th $c$-vector of $\sd'$, such that $\deg^{\sd}y_k(\sd')=\deg^{\sd}y^{c_k}(\sd)$.

\subsection{Tropical mutations and tropical points}\label{sec:tropical}
Take $\sd$ and $\sd'=\mu_k \sd$ for any $k\in \Iufv$. For any sign $\varepsilon\in\{\pm\}$, we introduce the linear map $T^{\varepsilon}_{\sd',\sd}$ from $\MCone$ to $(\MCone)'$ such that any $m=(m_i)_{i\in I}=\sum m_i f_i$ is sent to $m'=(m'_i)_{i\in I}=\sum_{i\in I} m'_i f'_i$ as the following
\begin{align}
  m'_i  &= \begin{cases}
  -m_k&i=k\\
  m_i+[\varepsilon b_{ik}]_+ m_k& i\neq k
  \end{cases}.  \label{eq:trop-linear-mutation} 
\end{align}
Following \cite{FockGoncharov09}, we introduce the tropical mutation $\phi_{\sd',\sd}$ from $\MCone$ to $(\MCone)'$ such that 
\begin{align}
   \phi_{\sd',\sd}m &:=T^{\sign(m_k)}_{\sd',\sd}(m).   \label{eq:tropical-mutation}
  \end{align}

In general, for any $\sd'\in \Delta^+_\sd$, choose any mutation sequence $\seq$ with $\sd'=\seq \sd$, we define the tropical mutation $\phi_{\sd',\sd}$ as the composition of tropical mutations along the mutation sequence $\seq$. By \cite{gross2013birational}, it is independent of the choice of $\seq$.

Consider the set $\sqcup_{\sd\in\Delta^+_{\sd_0}} \MCone(\sd)$. We introduce an equivalence relation $\tropsim$ on it such that $m\tropsim  m'$ for $m\in \MCone(\sd)$, $m'\in \MCone(\sd')$, if and only if $m'=\phi_{\sd',\sd}m$. Let $[m]$ denote the equivalence class of $m$, called a tropical point. Let $\Mtrop$ denote the set of all tropical points.

\begin{Def}
We also say $z\in \upClAlg$ is compatibly pointed at a collection of seeds $\sd_j$ in $\Delta^+$, $j\in J$, if it is $g_j$-pointed in $\LP(\sd_j)$ for some $g_j\in \MCone(\sd_j)$, and $g_j\tropsim g_{j'}$ for all $j,j'\in J$. When it is compatibly pointed at all seeds, we say it is $[g]$-pointed at the tropical point $[g]$, where $[g]$ is the equivalence class of its degrees in $\LP(\sd)$, $\sd\in\Delta^+$.

A subset $Z$ of $\hLP$ is said to be $\Theta$-pointed for some subset $\Theta\subseteq \Mtrop$ if $Z$ takes the form $\{Z_{[g]}\mid [g]\in \Theta \}$ such that $Z_{[g]}$ is $[g]$-pointed. We also say $Z$ is compatibly pointed at all seeds in this case.
\end{Def}


For any element $z\in \LP(\sd)$, written as $z=\sum c_m x^m$ for $m\in \MCone(\sd)$, $c_m\in \kk$, define the associated tropical function to be $z^\trop$ on $\NCone(\sd)$, such that 
\begin{align}
  z^\trop(n) &:= \max\{\langle m,n\rangle \mid c_m\neq 0\}  \label{eq:trop-func},\ \forall n\in \NCone(\sd).
\end{align}
Define $0^\trop(n)=-\infty$.

One can define the piecewise linear map $\phi^N_{\mu_k\sd,\sd}:\NCone\simeq \NCone'$, called a tropical mutation, see \cite{gross2013birational} \cite{fei2023crystal} for details. Similar to the definition of $\Mtrop$, we could define $\Ntrop $ as the equivalence classes of $\sqcup_{\sd\in\Delta^+}\NCone(\sd) $ under tropical mutations.
\begin{Lem}[\cite{fei2023crystal}]\label{lem:trop-func-global}
  Take any unfrozen vertex $k\in I_{\ufv}$ and any $z\in\LP(\sd)\cap (\mu_k^*)^{-1}\LP(\mu_k \sd)$. Then, for any $n\in\NCone(\sd) $, we have $z^\trop(n)=(\mu_k^*z)^\trop(\phi_{\mu_k\sd,\sd}n)$.
\end{Lem}
By Lemma \ref{lem:trop-func-global}, for any $z\in\upClAlg$, the tropical function $z^{\trop}$ is well defined on the tropical set $\Ntrop $, such that for any tropical point $[n]\in\Ntrop $ and seed $\sd$, $z^\trop([n])=f^{\trop}(n)$, where $f$ is the Laurent expansion of $z$ in $\LP(\sd)$ and $n$ the representative of $[n]$ in $\NCone(\sd)$.

\subsection{Similarity and correction technique}\label{sec:similarity}
Let $\sd$ and $\sd'$ be two seeds, not necessarily connected by a mutation sequence. Let $\sigma$ be a permutation on $\Iufv$. 
\begin{Def}[{Similarity \cite{Qin12} \cite{qin2017triangular}}]
We say $\sd$ and $\sd'$ are similar (up to $\sigma$) if we have $b'_{\sigma i,\sigma j}=b_{ij}$, and $\symm'_{\sigma i}=\symm_i$, $\forall i,j\in \Iufv$. In the quantum case, we further require that there exists some $\rho\in\Q_{>0}$ such that $\diag'_{\sigma k}=\rho\diag_k$, $\forall k\in\Iufv$. Denote $\rho=\frac{\diag'_\rho}{\diag_\rho}$ for coprime $\diag'_\rho,\diag_\rho\in\N_{>0}$ and $\kk':=\Z[q^{\pm\frac{1}{2\diag_\rho}}]$.
\end{Def}

Let $\sd,\sd'$ be two seeds similar up to $\sigma$. Let $\sigma$ acts on $\N^{(\Iufv)}$ such that $(\sigma n)_{\sigma k}=n_k$ for $n=(n_k)_{k\in\Iufv}$.
\begin{Def}
Take any $m=(m_i)_{i\in I}\in\MCone$ and $m'=(m'_i)_{i\in I}\in(\MCone)'$. Let $z$ be an $m$-pointed element $\hLP$ with the $F$-function $\sum_{n}c_n Y^n$, $c_n\in\kk$, and $z'$ be an $m'$-pointed element in $\hLP'\otimes_{\kk}\kk'$ with the $F$-function $\sum_{n}c'_n Y^n$, $c'_n\in\kk'$. We say $z$ and $z'$ are similar if $\pr_{\Iufv}(m')=\sigma\pr_{\Iufv}( m)$ and $c'_{\sigma n}=c_n|_{q^\Hf\mapsto q^{\frac{1}{2 \diag_\rho}}}$. 
\end{Def}
From now on, let us assume $\rho=1$ for similar seeds unless otherwise specified, which suffices for most applications.

\begin{Def}[{Variation map \cite{Qin12} \cite{kimura2022twist}}]\label{def:variation-map}
 Following \cite{kimura2022twist}, a linear map $\var:(\MCone)'\rightarrow \MCone$ is called a variation map from $\sd'$ to $\sd$, if it satisfies, for all $k\in \Iufv$,
\[
  \begin{aligned}
    \var(f'_{\sigma k})&=f_k+ u_k,\ \text{where } u_k\in\MCone_{\fv},   \\
    \var(p^*(e'_{\sigma k}))&= p^*(e_k),\ k\in\Iufv, \\
    \var(f'_j)&\in \MCone_{\fv},\ j\in \Ifv.  
  \end{aligned}
\]
In the quantum case, $\var$ is further called a Poisson variation map if it preserves the compatible Poisson structure:
\[
  \lambda'(g',h')=\lambda(\var(g'),\var(h')),\ \forall g',h'\in(\MCone)'.
\]
\end{Def}
Notice that $\var$ induces a monomial map $\var$ from $\hLP'$ to $\hLP$ such that $(x')^{m'}$ is sent to $x^{\var(m')}$, $\forall m'\in (\MCone)'$, still called a variation map. In the classical case, the monomial map $\var$ is a homomorphism; in the quantum case it is a homomorphism when the linear map $\var$ is a Poisson variation map. 

By construction, if $z'$ is a pointed element in $\hLP'$, $\var(z')$ is a pointed element in $\hLP$ that is similar to $z'$. 

\subsection{Subseeds and freezing}
Let $\sd$ be a seed. A frozen vertex $j\in \Ifv$ is said to be non-essential in $\sd$ if $b_{jk}=0$, $\forall k\in\Iufv$. 

Let $\sd'$ denote another seed. Following \cite{qin2023analogs}, a cluster embedding is an embedding $\iota:I'\hookrightarrow I$ such that $\iota(\Iufv')\subseteq \Iufv$, $\symm_i'=\symm_{\iota i}$, $b'_{ik}=b_{\iota i,\iota k}$, for all $i\in I',k\in\Iufv'$. In the quantum case, we further require $\Lambda'_{ij}=\Lambda_{\iota i,\iota j}$, $\forall i,j\in I'$. 

\begin{Def}
We say $\sd'$ is a good sub seed of $\sd$ via the cluster embedding $\iota$ if $b_{j,\iota k}=0$, $\forall j\in I\setminus \iota (I'),k\in \Iufv'$.
\end{Def} 

The cluster embedding induces an inclusion $\iota:\cF'\hookrightarrow \cF$ such that $\iota(x'_i)=x_{\iota i}$. When $\sd'$ is a good sub seed, $\iota$ sends cluster variables of $\clAlg'$ to $\clAlg$, see \cite{qin2023analogs}.

Let $F$ denote any chosen subset of $\Iufv$. Following \cite{qin2023analogs}, we construct a new seed $\frz_F \sd$ from $\sd$ by freezing the vertices in $F$. More precisely, $\frz_F\sd$ is given as follows: we keep $I$, the symmetrizers $\symm_i$ unchanged, and define $\Iufv(\frz_F\sd):=\Iufv\setminus F$, $\tB(\frz_F\sd):=\tB_{I,\Iufv\setminus F}$. In the quantum case, we keep $\lambda$ unchanged too. 

Notice that $\frz_F\sd$ is a good sub seed of $\sd$, where the cluster embedding is the identity $\id_I:I\rightarrow I$.

\subsection{Seeds associated with signed words}
Let $\LI$ be a given finite subset of $\Z_{>0}$. Let $\ubi=(\bi_1,\bi_2,\ldots)$ denote a possibly infinite sequence of letters in $\pm \LI$, called a signed word. Denote $\bi_k=\varepsilon_k i_k$ where $i_k=|\bi_k|$. We call $\ubi$ a word if all of its letters are positive. Denote its length by $l=l(\ubi)$, which belongs to $\N\sqcup \{+\infty\}$. 

 For any integer $1\leq k\leq l$, we define
\[
  \begin{aligned}
    k[1]&:=\min(\{ k'\mid k+1\leq k'\leq l, |\bi_{k'}|=|\bi_k|\}\sqcup \{+\infty\})\\
    k[-1]&:=\max(\{ k'\mid 1\leq k'\leq k-1, |\bi_{k'}|=|\bi_k|\}\sqcup \{-\infty\})\\
    ^{\min}|\bi_k|:=k^{\min}&:=\min(\{ k'\mid 1\leq k'\leq k, |\bi_{k'}|=|\bi_k|\})\\
    ^{\max}|\bi_k|:=k^{\max}&:=\max(\{ k'\mid k\leq k'\leq l, |\bi_{k'}|=|\bi_k|\})\ \text{if $|\bi_k|$ appears finitely many times in $\ubi$}.
  \end{aligned}
\]
Notice that $^{\max}|\bi_k|=k^{\max}$ might not exist when $l=+\infty$. For $j\in \Z$, we will understand $[j,+\infty]$ as $\{k\in\Z \mid j\leq k<+\infty\}$. For $a\in \N$, $b\in \N\sqcup\{+\infty\}$, we denote $\ubi_{[a,b]}=(\ubi_a,\ubi_{a+1},\ldots)$ which consists of $\ubi_k$ for $k\in \N$, $k\in [a,b]$. We denote the opposite word $\ubi^\op=(\cdots,\ubi_2,\ubi_1)$.

Let there be given a generalized Cartan matrix $C=(C_{ab})_{a,b\in R}$, where $R$ is a finite index set, such that there exist strictly positive integers $\Symm_a$, $a\in R$, called (left) Cartan symmetrizers, satisfying $\Symm_a C_{ab}=\Symm_b C_{ba}$, $\forall a,b$.

Following \cite{BerensteinFominZelevinsky05} (see also \cite{shen2021cluster} and \cite[Section 6]{qin2023analogs}), we associate with $\ubi$ a seed $\sd:=\rsd(\ubi)$ as below. We set $I:=\{k\mid 1\leq k\leq l\}$, $\Ifv:=\{^{\max}a\mid a\in \LI\}$, $\Iufv:=I\setminus \Ifv$, and $\tB=(b_{jk})_{j\in I,k\in \Iufv}$ is given by:  
\begin{align}
   b_{jk} &= \begin{cases}
   \varepsilon_k&k=j[1]\\
   -\varepsilon_j& j=k[1]\\
   \varepsilon_k C_{|\bi_j|,|\bi_k|}&\varepsilon_k=\varepsilon_{j[1]},\ j<k<j[1]<k[1]\\
   -\varepsilon_j C_{|\bi_j|,|\bi_k|}&\varepsilon_j=\varepsilon_{k[1]},\ k<j<k[1]<j[1]\\
   \varepsilon_k C_{|\bi_j|,|\bi_k|}&\varepsilon_k=-\varepsilon_{k[1]},\ j<k<k[1]<j[1]\\
   -\varepsilon_j C_{|\bi_j|,|\bi_k|}&\varepsilon_j=-\varepsilon_{j[1]},\ k<j<j[1]<k[1]\\
   0&\text{else}
   \end{cases}  \label{eq:B-matrix-word}
  \end{align}
Introduce $\symm_i=\frac{d}{\Symm_i}$, where $d$ is the least common multiple of $\symm_j$ for $j\in R$. Then $ b_{jk}\symm_k=-b_{kj}\symm_j$. We can further extend $\tB$ to a matrix $(b_{ij})_{i,j\in I}$ with symmetrizers $\symm_i$, see $\ddot{B}$ in \cite[Section 6.1]{qin2023analogs}. By \cite[Proof of Lemma 6.4]{qin2023analogs}, $p^*$ satisfies the injectivity assumption. Therefore, when $l<\infty$, we can associate with $\sd$ a compatible Poisson structure to make it a quantum seed.

Let $\uc$ denote a Coxeter word, i.e., each letter in $\LI$ appears exactly once in it. We define the seed $\dsd(\ubi)$ to be the seed obtained from $\rsd((\uc,\ubi))$ by freezing the first $|\LI|$ vertices.

Let $\Br^+$ be the monoid generated by the symbols $\sigma_a$ for $a\in \LI$, subject to the following braid move relations for $a,b\in \LI$:
\[
  \begin{cases}
 \sigma_a \sigma_b=\sigma_b \sigma_a& \text{if }C_{ab}C_{ba}=0\\
  \sigma_a \sigma_b \sigma_a=\sigma_b \sigma_a \sigma_b& \text{if }C_{ab}C_{ba}=1\\
    (\sigma_a \sigma_b)^2=(\sigma_b \sigma_a)^2& \text{if }C_{ab}C_{ba}=2\\
      (\sigma_a \sigma_b)^3=(\sigma_b \sigma_a)^3& \text{if }C_{ab}C_{ba}=3.
  \end{cases}
\] 
The elements of $\Br^+$ are called positive braids. Let $\Br$ denote the associated generalized braid group generated by $\sigma_a^\pm$, $a\in \LI$. Let $W$ be the quotient of $\Br$ by the relation $\sigma_a^2=e$, where $e$ denotes the identity of $\Br$ and $W$. For $\beta\in\Br$, denote its image in $W$ by $[\beta]$. 

In particular, $s_a:=[\sigma_a]$ are called simple reflections. For any finite length word $\ueta=(\eta_1,\ldots,\eta_l)$, we have the braid element $\beta_{\ueta}:=\sigma_{\eta_1}\cdots \sigma_{\eta_l}$ and the Weyl group element $w_{\ueta}:=s_{\eta_1}\cdots s_{\eta_l}$.

We say $\ueta$ is a reduced word for $w\in W$ if $w=w_{\ueta}$ and $l(\ueta)\leq l(\uzeta)$ for any word $\uzeta$ such that $w=w_{\uzeta}$. If $\ueta$ is the empty word, $\beta_{\ueta}$ and $w_{\ueta}$ are the identity. Let $\supp w$ denote the set of letters appearing in the reduced word $\ueta$. It is independent of the choice of the reduced word $\ueta$ for $w$.

The following operations on $\ubi$ produce new signed words $\ubi'$ and new seeds $\sd':=\rsd(\ubi')$.
\begin{enumerate}
\item (Left reflections) Change $\ubi$ to $\ubi':=(-\ubi_1,\ubi_{[2,l]})$. In this case, $\sd'=\sd$.
\item (Flips) Assume $\ubi_{[j,j+1]}=(\varepsilon a,-\varepsilon b)$ for some $j\geq 1$, $\varepsilon\in\{\pm1\}$, $a,b\in \LI$. Change $\ubi$ to $\ubi':=(\ubi_{[1,j-1]},-\varepsilon b,\varepsilon a,\ubi_{[j+2,l]})$. In this case, $\sd'=\sigma_{j,j+1}\sd$ when $a\neq b$ and $\sd'=\mu_j\sd $ when $a=b$. Here $\sigma_{j,j+1}$ is the transposition that interchanges the vertices $j,j+1$.
\item (Braid move) Assume that, for some $\varepsilon\in\{\pm 1\}$, $\varepsilon \ubi_{[j,k]}$ and $\uzeta$ are two words in $\LI$, such that $\beta_{\varepsilon \ubi_{[j,k]}}=\beta_{\uzeta}$. Change $\ubi$ to $\ubi':=(\ubi_{[1,j-1]},\varepsilon \uzeta, \ubi_{[k+1,l]})$. In this case, there is a mutation sequence $\seq_{\ubi',\ubi}$ on $U:=\{ r\in [j,k]\mid r[1]\leq k\}$ and a permutation $\sigma$ on $[j,k]$ such that $\sd'=\sigma\seq_{\ubi',\ubi}\sd$. 
\end{enumerate}

Now consider a possibly infinite word $\ueta=(\eta_1,\eta_2,\cdots)$ of length $l\in \N\cup\{\infty\}$ and the initial seed $\sd=\rsd(\ueta)$. Let us describe its standard basis and common triangular basis following \cite{qin2023analogs}. 

First assume $l<\infty$. For each vertex $k\in [1,l]$, denote $k=k^{\min}[d]$. Define $\Sigma_k$ to be the mutation sequence $\mu_{k^{\max}[-1-d]}\cdots \mu_{k^{\min}[1]}\mu_{k^{\min}}$, where an empty sequence means the identity action. Define $\Sigma=\Sigma_l\cdots \Sigma_2\Sigma_1$. Then $\sd[1]=\Sigma \sd$ with the permutation $\sigma$ on $\Iufv$ such that $\sigma k^{\min}[d]=k^{\max}[-1-d]$. The cluster variables obtained from $\sd$ to $\sd[1]$ along $\Sigma$ are called the interval variables. The cluster variables $x_{k^{\min}}(\Sigma_{k-1}\cdots \Sigma_2\Sigma_1 \sd)$ are called the fundamental variables, denoted $W_k$. For any multiplicity $\uw=(w_k)_{k\in [1,l]}\in \N^{[1,l]}$, introduce the standard monomial $\stdMod(\uw):=[W_1^{w_1}*W_2^{w_2}*\cdots *W_l^{w_l}]^{\sd}$. 

Next assume $l=\infty$. Following \cite{qin2023analogs} \cite{qin2024infinite}, we define each fundamental variable $W_k$ as the fundamental variable of any subalgebra $\bClAlg(\rsd(\ueta_{[1,L]}))\subseteq \bClAlg(\rsd(\ueta))$ with $L\geq k$. $W_k$ is independent of the choice of $L$. $\stdMod(\uw)$ for $\uw\in \N^{([1,\infty))}$ is defined similarly.

By \cite{qin2023analogs}, we have $\deg^\sd W_k=f_k-f_{k[-1]}$, where we understand $f_{k[-1]}=0$ if $k=k^{\min}$.

Let $<_{\lex}$ and $<_{\rev}$ denote the lexicographical order and the reverse lexicographical order on $\N^{[1,l]}$, respectively: $\uw<_{\lex}\uw'$ if and only if there exists $r$ such that we have $w_i=w'_i$ for $i\in [1,r]$ but $w_{r+1}<w'_{r+1}$; we have $\uw<_{\rev}\uw'$ if and only if
we have $w_i=w'_i$ for all $i>r$ but $w_r<w'_r$.

\begin{Thm}[{\cite{qin2023analogs}\cite{qin2024infinite}}]\label{thm:dbs-bases}
Assume $l\in \N\cup \{\infty\}$.
  
  (1) We have $\bClAlg=\bUpClAlg$.
  
  (2) \( \stdMod:=\{\stdMod(\uw)\mid \uw\in\N^{([1,l])}\} \) is a $\kk$-basis of $\bClAlg(\sd)$, called the standard basis.

  (3) The standard monomials satisfy the Levendorskii--Soibelman straightening law:
  \[
    W_k*W_j-q^{\lambda(\deg^\sd W_k,\deg^\sd W_j)}W_j*W_k\in \sum_{\uw\in\N^{[j+1,k-1]}}\kk\stdMod(\uw),\ \forall j\leq k.
  \]

  (4) In the quantum case, let \(\can:=\{ \can(\uw)\mid \uw\in\N^{([1,l])}\} \) denote the Kazhdan-Lusztig type basis associated with $\stdMod$ sorted by $<_{\rev}$:
  \begin{itemize}
    \item $\overline{\can(\uw)}=\can(\uw)$
    \item $\can(\uw)=\stdMod(\uw)+\sum_{\uw'<_{\rev} \uw}b_{\uw'}\stdMod(\uw')$ for $b_{\uw'}\in\mm$.
  \end{itemize}
  Then $\can$ is the common triangular basis of $\bClAlg(\sd)$. Moreover, we obtain the same Kazhdan-Lusztig type basis if we replace $<_{\rev}$ by $<_{\lex}$.
\end{Thm}

\section{Limit-mutation equivalent seeds}\label{sec:limit-seed}
In this section, we introduce and study new seeds that are limit-mutation equivalent to the seeds of a cluster algebra by certain infinite mutation sequences. They allow us to extend injective-reachability and twist automorphisms of Donaldson-Thomas type to the infinite rank setting.

\subsection{Admissible locally finite mutation sequences}\label{sec:inf-seq}
Let there be given an infinite rank seed $\sd$. 

Take any $H\in \N$. For each height $h\in [1,H]$, choose a possibly infinite sequence $\uk^h=(k_1,k_2,\ldots)$ of vertices in $\Iufv$, called the height $h$ block. Denote its index set $K^h:=[1,l(\uk^h)]$, which is endowed with the natural order $<$. Define the possibly infinite sequence $\uk$ as the concatenation of these blocks 
\[
  \uk:=(\uk^1, \uk^2,\cdots).
\]
The vertices in $\uk$ are parameterized by $K:=\sqcup_h K^h$. Endow $K$ with the total order $<$ which extends the order on $K^i$ and satisfies $i<j$ if $i\in K^a$, $j\in K^b$ for some $a<b$.

In the following, we always assume that $\uk$ is locally finite, i.e., each vertex in $\Iufv$ appears at most finitely many times in $\uk$. We will define the infinite mutation sequence $\seq=\seq_\uk$ in the following.


\subsubsection*{One block case}
For the moment, let us assume that $\uk$ is a block, i.e., $\uk=\uk^1$.

Consider the finite truncation $\seq_l:=\seq_{\uk[1,l]}$, where $\uk[1,l]:=(k_1,\ldots,k_l)$. Denote $\sd_l:=\seq_l\sd$, $\seq_0$ the identity operation, and $\sd_0:=\sd$. If $\uk$ has length $l$, we denote $\uk[1,l']:=\uk$ for $l'\geq l$.

We say $\seq$ stabilizes $\tB$ if for any $(i,j)$, $\tB_{(i,j)}(\seq_l \sd)$ stabilizes when $l$ is large enough. In this case, the limit $\seq\tB:=\lim_{l\rightarrow \infty }\mu_l\tB$ is well defined, whose entries are the stabilized values. We say $\seq$ stabilizes $\Lambda$ if the analogous statement holds true. We do not assume the columns of $\col_{k}\seq\tB$, $k\in\Iufv$, are linearly independent for the moment. 
\begin{Def}[Admissible locally finite mutation sequences]
If $\sd$ is a classical seed, we say $\seq$ is an admissible locally finite mutation sequence if it stabilizes the $\tB$ and $\seq\tB$ is an exchange matrix. If $\sd$ is a quantum seed, we say $\seq$ is an admissible locally finite mutation sequence if it further stabilizes $\Lambda$ and $(\seq\tB,\seq\Lambda)$ is compatible.
\end{Def}

From now on, assume $\seq$ is an admissible locally finite mutation sequence. Define $\sd'=\seq\sd$ to be the limit seed such that $\tB'=\seq\tB$ and $\Lambda'=\seq\Lambda$. The following example shows that $\seq$ and $\tB'$ could behave badly.
\begin{Eg}\label{eg:bad-limit}
Let the matrix $(b_{ij})$ be the adjacency matrix of the type $A_\infty$ quiver given in Figure \ref{fig:inf-A-0}, where circular vertices are unfrozen and box vertices are frozen.

Applying a mutation sequence $\seq_r:=\mu_r\cdots \mu_3\mu_2$, read from right to left, will produce a quiver with $b_{r1}=1$, $b_{r+1,1}=-1$. See Figure \ref{fig:inf-A-3}. 

Let $r$ tend to infinity, we obtain the limit seed $\sd'=\cdots \mu_3\mu_2 \sd$ whose quiver is in Figure \ref{fig:inf-A-limit}.

Notice that $\sd'$ is disconnected. As $r$ increases, $\tB_{i1}(\sd_r)$ stabilizes to $0$ when $i\neq 0$, but $\col_1\tB(\sd_r)$ does not stabilize.

\begin{figure}[htbp]
  \centering
  \begin{tikzpicture}[quiver]
  \node[frozen] (v0) at (0,0) {$0$};
  \foreach \i in {1,...,6}
    \node[unfrozen] (v\i) at (-\i,0) {$\i$};
  \node (tail) at (-7,0) {$\cdots$};
  \foreach \i/\j in {0/1,1/2,2/3,3/4,4/5,5/6}
    \draw[arr] (v\i) -- (v\j);
  \draw[arr] (v6) -- (tail);
\end{tikzpicture}
  \caption{Initial quiver $\tQ(\sd)$}
  \label{fig:inf-A-0}
\end{figure}

\begin{figure}[htbp]
  \centering
\begin{tikzpicture}[quiver]
  \node[frozen] (v0) at (0,0) {$0$};
  \foreach \i in {1,4,5,6}
    \node[unfrozen] (v\i) at (-\i,0) {$\i$};
  \foreach \i in {2,3}
    \node[unfrozen] (v\i) at (-\i,1) {$\i$};
  \node (tail) at (-7,0) {$\cdots$};
  \foreach \i/\j in {0/1,1/4,4/5,5/6,4/3,3/1,2/3}
    \draw[arr] (v\i) -- (v\j);
  \draw[arr] (v6) -- (tail);
\end{tikzpicture}
  \caption{The quiver $\tQ(\mu_3\mu_2\sd)$}
  \label{fig:inf-A-3}
\end{figure}

\begin{figure}[htbp]
  \centering
\begin{tikzpicture}[quiver]
  \node[frozen] (v0) at (0,0) {$0$};
  \node[unfrozen] (v1) at (-1,0) {$1$};
  \foreach \i in {2,...,6}
    \node[unfrozen] (v\i) at (-\i,1) {$\i$};
  \node (tail) at (-7,1) {$\cdots$};

  \draw[arr] (v0) -- (v1);
  \foreach \i/\j in {2/3,3/4,4/5,5/6}
    \draw[arr] (v\i) -- (v\j);
  \draw[arr] (v6) -- (tail);
\end{tikzpicture}
  \caption{The limit quiver $\tQ(\cdots\mu_3\mu_2\sd)$}
  \label{fig:inf-A-limit}
\end{figure}
\end{Eg}


Since $\uk$ is locally finite, for any vertex $i$, we can define $l(i):=l(i;\uk)\in\N$ to be the minimal number such that $\uk[1,l(i)]$ contains all letters of $\uk$ that equal $i$. When $i$ does not appear, we choose $l(i)=0$.
\begin{Lem}\label{lem:inclusion-inf-mutation}
We have an injective $\kk$-algebra homomorphism $\seq^*:\cF'\rightarrow \cF$, called a mutation homomorphism, such that 
\[
  \seq^*(x'_i)=\seq_{l(i)}^*(x_i(\sd_{l(i)})),\ \forall i\in I.
\]
\end{Lem}
\begin{proof}
Choose any inclusion of finite subsets $I_1\subseteq I_2\subseteq\cdots $ of $I$, such that $\cup_{r\geq 1} I_r=I$. Let $\cF'_r$ denote the subring of $\cF'$ generated by fractions in which only $x'_i$ appear, $i\in I_r$. Introduce $l_r:=\max\{l(i)|i\in I_r\}$. Then we have an injective homomorphism $f_r:\cF'_r\rightarrow \cF(\sd)$ such that $f_r(x'_i)=\seq_{l_r}^*(x_i(\sd_{l_r}))$. Moreover, for $r<s$, the restriction of $f_s$ on $\cF'_r$ coincides with $f_r$. The desired injective homomorphism $\seq^*$ is obtained by taking the union $f_r:\cF'_r\hookrightarrow \cF$ for $r\geq 1$.
\end{proof}
By checking any pair of generators $x'_i,x'_j$, we see that $\seq^*$ commutes with the bar-involution.

Notice that $\nu_j$, $j\in \Ifv$, defined on $\cF(\sd')$ and $\cF(\sd)$ respectively, satisfy $\nu_j(z')=\nu_j(\seq^* z')$ for $z'\in \cF(\sd')$. To see this, it suffices to verify that, for each polynomial $f'$ in $\CV(\sd')$, $\nu_j(f')=\nu_j(\seq^* (f'))$. This claim can be deduced from the result in the finite rank, see \cite{qin2023analogs}.

Using $\seq^*$, we identify the cluster variables $x'_i$ of $\sd'=\seq \sd$ as elements in $\cF$.

In the next Lemma, we stabilize the columns of the exchange matrix to prevent the situation in Example \ref{eg:bad-limit}.
\begin{Lem}\label{lem:stabilize-B-matrix}
Assume $\seq^*$ is surjective. Then, for each $k\in \Iufv$, there exists some $r_k\in\N$, such that $
\col_k\tB(\sd_r)=\col_k\tB(\sd')$ for any $r\geq r_k$. Equivalently, the (possibly infinite) mutation sequence $\seq_{\uk[r_k+1,\infty)}$ starting from $\sd_{r_k}$ only mutates at vertices non-adjacent to $k$. 
\end{Lem}
\begin{proof}
Take any $k\in \Iufv$. Recall that, for any $r\in \N$, $\col_k\tB(\sd_r)$ determines the exchange relation of $\sd_r$ at $k$. 

(i) Let us first take $R=l(k;\uk)$ as before. Then the mutation sequence $\seq_{[R+1,\infty)}$ starting from $\sd_R:=\seq_{[1,R]}\sd_0$ does not mutate at $k$, and we have $x'_k=x_k(\sd_R)$. Take $z=x_k(\mu_k \sd_{R})$. By the surjectivity of $\seq^*$, we know $z$ is a rational function of finitely many cluster variables $x'_j$, $j\in J$. Denote $l(J):=\max\{l(j;\uk)\mid j\in J\}$. Denote $r_k:=\max(R,l(J))$

(ii) Let us further choose any $r\geq r_k$. Then the sequence $\seq_{[r+1,\infty)}$ does not mutate at the vertices in $J\cup\{k\}$. So we have $x_j(\sd_{r})=x'_j$ for $j\in J$ and $x_k(\sd_r)=x'_k$. So $z$ is a rational function of the cluster variables of the seed $\sd_r$. Since $z\in \upClAlg(\sd)$ and $\sd_r\in \Delta^+_{\sd}$, we also have $z\in \LP(\sd_r)$. We conclude that $z$ is a Laurent polynomial of the cluster variables $x'_j$ of $\sd_r$, where $j\in J$. We have
\[
  z=\sum_{d\in\Z} \alpha_d*(x'_k)^d,
\]
where $\alpha_d$ is a Laurent polynomial in $x'_j$, $j\in J\setminus\{k\}$. 

Recall that the valuation $\nu_k$ defines the same value for the two isomorphic rings $\cF(\sd_R)$ and $\cF(\sd_r)$, since $\seq_{\uk[R+1,r]}$ does not mutate at $k$, see \cite[Lemma 2.12]{qin2023analogs}. Then $\nu_k(z)=\nu_k(x_k(\mu_k(\sd_R)))=-1$. Since $\nu_k(x'_k)=1$ and $\nu_k(\alpha_d)=0$, we have $\alpha_{-1}\neq 0$ and $\alpha_{d}=0$ for $d<-1$.

(iii) Now consider the $k$-th exchange relation at $\sd_r$. We have $x'_k*x''_k=P_k$, where we denote $x''_k:=x_k(\mu_k \sd_r)$ and $P_k$ is a binomial in the cluster variables of $\sd_r$. 

We claim $P_k$ only contains cluster variables $x'_j$. Otherwise, assume there exists some $i\notin J$ such that $x_i(\sd_r)$ appears in $P_k$. Using $(x'_k)^d=(P_k*(x''_k)^{-1})^d$, we obtain
\[
  z=\sum_{d\geq 0} \alpha_d * (P_k*(x''_k)^{-1})^d + \alpha_{-1}*x''_k*(P_k)^{-1}.
\]
Since $\alpha_{-1}*x''_k*(P_k)^{-1}$ is not a Laurent polynomial in $\mu_k\sd_r$, we obtain that $z$ cannot be a Laurent polynomial in $\mu_k \sd_r$. This contradiction verifies our claim. 

Consequently, $b_{ik}(\sd_r)=0$ for all $i\notin J$. 

(iv) Finally, when $r\geq r_k$, since $b_{ik}(\sd_r)=0$ for all $i\notin J$ and $\seq_{\uk[r+1,\infty)}$ only mutates at vertices $i\notin J$, we deduce that $\col_k\tB$ is unchanged by $\seq_{\uk[r+1,\infty)}$.
\end{proof}

\begin{Cor}\label{cor:isom-imply-injective}
Under the assumption of Lemma \ref{lem:stabilize-B-matrix}, the column vectors of $\tB(\sd')$ are linearly independent, i.e., $p^*$ is injective.
\end{Cor}

The converse of Lemma \ref{lem:stabilize-B-matrix} is not true. See Example \ref{eg:A-inf-neg}. 
\begin{Eg}\label{eg:A-inf-neg}
We consider the canonical initial seed $\sd$ for the cluster algebra arising from the category $\cC_-$ of finite dimensional representations of the quantum loop algebras of type $\qLAlg{\frg}$, where $\frg=\mathfrak{sl}_2$, see \cite{hernandez2013cluster}. It has no frozen vertices and the initial quiver is given by Figure \ref{fig:inf-A-neg}. The locally finite mutation sequence $\seq=\seq_{\uk}$ for $\uk=(1,2,3,\ldots)$ stabilizes each column vector of the exchange matrix. But $\seq^*:\cF(\sd')\rightarrow \cF(\sd)$ is not surjective, where we denote $\sd'=\seq\sd$. To see this, observe that both $\sd$ and $\sd'$ are seeds associated with the infinite word $(1,1,\ldots)$, where $\alpha_1$ denotes the simple root of the $\mathfrak{sl}_2$. Then $\clAlg(\sd)$ has the standard basis, which consists of the (normalized) ordered products of the fundamental variables $W_k$ for $k\geq 1$; $\clAlg(\sd')$ has the standard basis, which consists of the (normalized) ordered products of the fundamental variables $W_k$ of $\clAlg(\sd)$ for $k\geq 2$. By comparing their fundamental variables, we further deduce that the initial cluster variable $x_1=W_1$ of $\sd$ is not contained in the fraction field $\cF(\sd')$.

\begin{figure}[htbp]
  \centering
  \begin{tikzpicture}[quiver]
  \foreach \i in {1,...,6}
    \node[unfrozen] (v\i) at (-\i,0) {$\i$};
  \node (tail) at (-7,0) {$\cdots$};
  \foreach \i/\j in {1/2,2/3,3/4,4/5,5/6}
    \draw[arr] (v\i) -- (v\j);
  \draw[arr] (v6) -- (tail);
\end{tikzpicture}
  \caption{Initial quiver $\tQ(\sd)$ for $\cC_-$}
  \label{fig:inf-A-neg}
\end{figure}
\end{Eg}

\subsubsection*{Infinite sequences}
Now assume we have $H$-many blocks $\uk^1,\uk^2,\ldots$ for $H\in \N$ and denote $\uk=(\uk^1,\uk^2,\ldots)$. We say $\seq:=\seq_\uk$ is an admissible locally finite mutation sequence if each $\mu_{\uk^{h}}$ is an admissible locally finite mutation sequence on $\sd^{h-1}:=\mu_{\uk^{h-1}}\cdots\mu_{\uk^2}\mu_{\uk^1}\sd$, $\forall h\in [1,H]$, where we denote $\sd^0:=\sd$. Define the limit seed $\seq\sd:=\sd^H$.

Using Lemma \ref{lem:inclusion-inf-mutation}, we have an injective algebra homomorphism $\seq^*:=\seq_{\uk^1}^*\cdots \seq_{\uk^H}^*: \cF'\hookrightarrow \cF$.

\subsubsection*{Limit-mutation equivalence}
\begin{Def}[Limit-mutation equivalent seeds]\label{def:birational-limit}
Take any $\sd\in \Delta^+$. Assume $\seq$ is an admissible locally finite mutation sequence starting from $\sd$ such that $\sd'=\seq \sd$. Further assume that there is an admissible locally finite mutation sequence $\seq'$ starting from $\sd'$, such that $\sd=\seq'\sd'$, and $(\seq')^*$ and $\seq^*$ are inverse to each other. In this case, we say $\sd$ and $\sd'$ are equivalent under limit-mutation.
\end{Def} 
Let $\tDelta^+_{\sd}$ denote the set of seeds equivalent under limit-mutation to $\sd$. Notice that we have $\Delta^+_\sd\subseteq \tDelta^+_\sd$ and $\tDelta^+_{\tsd}=\tDelta^+_{\sd}$ for any $\tsd\in \Delta^+_{\sd}$. Identify $\cF(\sd')$ with $\cF(\sd)$ for $\sd'=\seq\sd\in \tDelta^+_\sd$ via the isomorphism $\seq^*$.

For any vertex $j$, define its support at a seed $\tsd$ to be 
\begin{align}
    \supp(j;\tsd)&:=\{i\mid b_{ij}(\tsd)\neq 0\}\sqcup\{j\}.  \label{eq:vertex-support}
\end{align}
If $J$ is a union of vertices and $G$ is a collection of seeds, define the following 
\[
  \supp(J;G):=\cup_{j\in J,\tsd\in G} \supp(j;\tsd).
\]

Denote $\sd'=\seq_{\uk}\sd$. Assume $\uk$ is the concatenation of $H$-many blocks $\uk^1,\ldots,\uk^H$. Denote the seeds $\sd^0=\sd,\sd^1,\ldots, \sd^H=\sd'$ as before.
\begin{Lem}\label{lem:finite-step-strong-stable}
For any given $r^1,r^2,\ldots,r^H\in \N$, denote the associated sequence $\uk':=(\uk^1[1,r^1],\ldots, \uk^H[1,r^H])$, $\uk'':=(\uk^1[r^1+1,\infty),\ldots,\uk^H[r^H+1,\infty))$, $\tsd:=\seq_{\uk'}\sd$. Let $J$ denote any given finite subset of $\Iufv$. Then there exist $R^1,\ldots,R^H\in \N$ such that the following claims are true for any $r^1\geq R^1,\ldots,r^H\geq R^H$:

(1) For $\tsd:=\seq_{\uk^H[1,r^H]}\cdots \seq_{\uk^1[1,r^1]}\sd$, we have $x_j(\tsd)=x'_j$, $\forall j\in J$.

(2) $\uk''$ does not contain vertices in $\supp(J;\tsd)$.

(3) $\col_j\tB(\tsd)=\col_j\tB(\sd')$ for $j\in J$.  

\end{Lem} 
\begin{proof}
Since $\uk^H$ is locally finite, we can take $r^H\in \N$ large enough such that $\tsd^H:=\seq_{\uk^H[1,r^H]}\sd^{H-1}$ contains all $x'_j$, $j\in J$. Moreover, by Lemma \ref{lem:stabilize-B-matrix}, we can further choose $r^H$ large enough such that $\uk^H[r^H+1,\infty)$ does not contain vertices in $\supp(J;\tsd^H)$ and $\col_j\tB(\tsd^H)=\col_j\tB(\sd')$ for $j\in J$. Let $R^H$ be the minimal choice of such $r^H$.

We prove the statements by induction on $H$. If $H=1$, the statement is verified when we take $\tsd=\tsd^1$.

Assume the statement has been shown for $(H-1)$-many blocks. Let $J'$ denote the set of the vertices appearing in $\uk^H[1,R^H]$. Let $G'$ denote the collection of seeds appearing along the mutation sequence $\seq_{\uk^H[1,R^H]}$ starting from $\sd^{H-1}$ to $\tsd^{H}$. Define $J''$ to be the $\supp(J'\cup J;G')$.

By applying induction hypothesis to the mutation sequence $\seq_{(\uk^1,\uk^2,\ldots,\uk^{H-1})}$ from $\sd$ to $\sd^{H-1}$ for $J''$, there exist $R^1,\ldots, R^{H-1}\in\N$, such that when we choose any $r^1\geq R^1,\ldots,r^{H-1}\geq R^{H-1}\in\N$, $\tsd^{H-1}:=\seq_{\uk'}\sd$ and $\uk''$ satisfy the corresponding conditions, where $\uk'=(\uk^1[1,r^1],\ldots,\uk^{H-1}[1,r^{H-1}])$ and $\uk'':=(\uk^1[r^1+1,\infty),\ldots,\uk^{H-1}[r^{H-1}+1,\infty)$. More precisely, we have $x_j(\tsd^{H-1})=x_j(\sd^{H-1})$ for $j\in J''$, $\uk''$ does not contain vertices in $\supp(J'';\tsd^{H-1})$, $\col_j\tB(\tsd^{H-1})=\col_j\tB(\sd^{H-1})$ for $j\in J''$. Therefore, for any $r^1\geq R^1,\ldots, r^H\geq R^H$, all three conditions are satisfied. Therefore, this collection of $R^1,R^2,\ldots, R^H$ is the desired one. 
\end{proof}

Lemma \ref{lem:finite-step-strong-stable} has the following important consequence.
\begin{Thm}\label{thm:finite-cv-containment}
For any finite subset $J\subseteq \Iufv$, there exists some $\tsd\in\Delta^+_\sd$ such that $x_j(\tsd)=x'_j$ for $j\in J$ and $\col_k \tB(\tsd)=\col_k\tB(\sd')$ for all $k\in J$.
\end{Thm}

\begin{Cor}\label{cor:inf-clAlg}
We have $\bClAlg(\sd)=\kk[x_i(\sd')]_{i\in I, \sd'\in\tDelta^+_\sd}$.
\end{Cor}

\begin{Cor}\label{cor:include-y-var}
For any finite subsets $K\subseteq \Iufv$ and $J\subseteq \Iufv$, there is a seed $\tsd\in \Delta^+_\sd$, such that $x_j(\tsd)=x'_j$ for $j\in J$ and $y_k(\tsd)=y'_k$ for $k\in K$.
\end{Cor}
\begin{proof}
Denote $\tJ:=(\supp(K;\sd')\cup J)\cap \Iufv$. Then $y'_k$ are Laurent monomials in $x'_j$, $j\in \tJ$. We obtain the desired claim by applying Theorem \ref{thm:finite-cv-containment} to $\tJ$.
\end{proof}

\begin{Thm}\label{thm:inf-upClAlg}
We have $\bUpClAlg(\sd)=\cap_{\sd'\in\tDelta^+_\sd}\bLP(\sd')$.
\end{Thm}
\begin{proof}
  It suffices to show $\upClAlg=\cap_{\sd'\in\tDelta^+_\sd}\LP(\sd')$. If this is proved, the statement is obtained by taking the restriction to $\nu_j\geq 0$ for all $j\in \Ifv$. The right hand side can be written as $\upClAlg\cap (\cap_{\sd'\in\tDelta^+_\sd}\LP(\sd'))$. 

  Take any $z\in \upClAlg$, let us show $z\in \LP(\sd')$ for any $\sd'\in\tDelta^+_\sd$. Notice that $z$ is a Laurent polynomial of finitely many cluster variables $x_j$, $j\in J$. These cluster variables $x_j$ are rational functions of finitely many cluster variables $x'_j$, $j\in J'$. By using Theorem \ref{thm:finite-cv-containment}, we can find a seed $\tsd\in \Delta^+_\sd$, such that it contains all cluster variables $x'_j$, $j\in J'$. Then $z\in \upClAlg\subseteq \LP(\tsd)$ is a rational function in the cluster variables $x'_j$ of $\tsd$, where $j\in J'$. We deduce that $z$ is a Laurent polynomial in $x'_j$, $j\in J'$. 
\end{proof}

\begin{Thm}\label{thm:merge-block}
If $\sd'\in\tDelta^+_\sd$, there is $\seq_{\uk'}$ where $\uk'=(k'_1,k'_2,\ldots)$ is an admissible locally finite block, such that $\sd'=\seq_{\uk'}\sd$.
\end{Thm}
\begin{proof}
Notice that $\sd'=\seq_{\uk^H}\cdots \seq_{\uk^1}\sd$. It suffices to prove the statement for the case $H=2$, i.e., we can replace two block sequences by a one block sequence. Assume $H=2$ from now on. Denote $\uk^1=\ui=(i_1,i_2,\ldots)$, $\uk^2=\uj=(j_1,j_2,\ldots)$ for convenience. Denote $\sd_r=\seq_{\ui[1,r]}\sd$ for $r\in \N$, $\tsd=\seq_{\ui}\sd$, and $\tsd_n=\seq_{\uj[1,n]}\tsd$ for $n\in \N$.

We choose $A_n=\{a_1,\ldots,a_n\}$ for $n\in \N$ such that $A_{n+1}=A_n\cup\{a_{n+1}\}$ and $\cup_n A_n=\Iufv$. Denote $J_n=\{j_1,\ldots,j_n\}$. Let $G_n$ denote the set of seeds appearing along the mutation sequence $\seq_{\uj[1,n]}$ from $\tsd$ to $\tsd_n$. Denote $K_n:=J_n\cup A_n$. By Lemma \ref{lem:finite-step-strong-stable}, we can find $r^n$ large enough such that $\sd_{r^n}$ contains $x_i(\tsd)$ for $i\in \supp(K_n;G_n)$, the $\col_j(\sd_{r'})=\col_j(\sd_{r^n})$ for $j\in K_n$ and any $r'>r^n$, i.e., $\seq_{\ui[r^n+1,\infty)}$ starting from $\sd_{r^n}$ does not mutate at vertices adjacent to $j\in K_n$. 

Denote $\uh^{(n)}:=(\ui[1,r^n],\uj[1,n])$ and $\sd'_n:=\seq_{\uh^{(n)}}\sd$. Then $\sd'_n$ and $\tsd_n$ share the $j$-th cluster variables and the $j$-th columns of the exchange matrix for $j\in K_n$.

Now assume we always choose $r^1\leq r^2\leq \cdots\leq r^n$. Let us introduce $(\uk')^{(n)}:=(\ui[1,r^1],j_1,\ui[r^1+1,r^2],j_2,\ldots,\ui[r^{n-1}+1,r^n],j_n)$. Then the mutation sequences $\seq_{\uh^{(n)}}$ and $\seq_{(\uk')^{(n)}}$ on $\sd$ produce the same seed: $\sd'_n=\seq_{(\uk')^{(n)}}\sd$. Let $n$ tend to $\infty$, $(\uk')^{(n)}$ becomes an admissible locally finite block $\uk'$ such that we have $\sd'=\seq_{\uk'}\sd$ as desired.
\end{proof}

We have the following result about the connectedness of subgraphs of $\tDelta^+_\sd$. In the finite principal rank case, the result was given in \cite{cao2020enough} and also in \cite{Qin2017hereditary} \cite{qin2023freezing}, both of which are based on Muller's observation on scattering diagrams \cite{muller2015existence}. 
\begin{Thm}\label{thm:connect-subgraph}
Take any $\sd'\in \tDelta^+_\sd$. Assume that there is a finite subset $J\subseteq \Iufv$ and a permutation $\sigma$ on $I$ such that $x'_{\sigma j}=x_{j}$ for $j\in J$. Then there is an admissible locally finite sequence $\uh$ such that $\uh$ does not contain letters from $J$ and $\sd'=\tau \seq_{\uh}\sd$ for some permutation $\tau$ on $\Iufv$, where $\tau j=\sigma j$ for $j\in J$ and $\tau$ acts non-trivially on finitely many vertices.
\end{Thm}
\begin{proof}
By Theorem \ref{thm:merge-block}, we can assume $\sd'=\seq_{\uk}\sd$ for some admissible locally finite block $\uk$. By Lemma \ref{lem:stabilize-B-matrix}, for $\sigma J$, we can find $r$ large enough such that $\sd_r:=\seq_{\uk[1,r]}\sd$ shares the $\sigma j$-th cluster variables with $\sd'$ for $j\in J$, and $\uk[r+1,\infty)$ does not contain letters from $\sigma J$. Let $K$ denote the set of vertices appearing in $\uk[1,r]$. 

By freezing all vertices in $F:=\Iufv\setminus K$, we obtain the seeds $\frz_{F}\sd$, $\frz_{F}\sd_r$ with finite principal rank $|K|$, such that $\frz_F \sd_r=\seq_{\uk[1,r]}\frz_F \sd$. By the result in the finite principal rank case, we know there exists a finite sequence $\ui$ with letters in $K\setminus J$ and permutation $\tau$ on $K$ with $\tau j=\sigma j$ for $j\in J$, such that for $\tsd:=\seq_{\ui}\frz_F\sd$, we have $\tau \tsd=\frz_F\sd_r$, $x_{\tau j}(\tsd)=x_{\sigma j}(\frz_F \sd_r)$. 

Extend the action of $\tau$ trivially to $\Iufv\setminus K$. We conclude that $\uh:=(\ui,\tau^{-1}\uk[r+1,\infty))$ and $\tau$ satisfy the desired statement. 
\end{proof}

\begin{Cor}\label{cor:cluster-determine-B}
Assume a seed $\sd'\in\tDelta^+_\sd$ satisfies $x'_{\sigma i}=x_i$ for all $i\in I$. Then $\sd'=\sigma \sd$.
\end{Cor}
\begin{proof}
Let us show $b'_{\sigma j,\sigma k}=b_{j,k}$ for all $j,k\in I$. For any $k\in I$, denote $J:=\supp(k;\sd)\cap \Iufv$. By Theorem \ref{thm:connect-subgraph}, there is an admissible locally finite sequence $\uk$ and a permutation $\tau$ such that $\sd'=\tau\seq_{\uk}\sd$ and $\uk$ does not contain letters in $J$, $\tau j=\sigma j$ for $j\in J$. Therefore, $b'_{\sigma j,\sigma k}=\tB(\tsd)_{\tau j,\tau k}=b_{j,k}$.

In the quantum case, the $\Lambda$-matrices are determined by the $q$-commutativity relations $x_i*x_j=q^{\Lambda_{ij}} x_j*x_i$, $x'_{\sigma i}*x'_{\sigma j}=q^{\Lambda'_{\sigma i,\sigma j}} x'_{\sigma j}*x'_{\sigma i}$. We deduce $\Lambda_{ij}=\Lambda'_{\sigma i,\sigma j}$.  
\end{proof}

As in \cite{qin2019bases}, we generalize the definition of the previous map $\psi_{\sd,\sd'}$ between adjacent seeds to the following.
\begin{Def}\label{def:monomial-degree-map}
For any $\sd'=\seq\sd\in\tDelta^+_\sd$, we introduce the linear map $\psi_{\sd,\sd'}:(\MCone)'\rightarrow \MCone$, such that $\psi_{\sd,\sd'}(f'_i):=\deg^{\sd}(\seq^*x'_i)$.
\end{Def}
By definition, for any Laurent monomial $(x')^m$ in $\LP(\sd')$, it is $\psi_{\sd,\sd'}(m)$-pointed in $\hLP(\sd)$.

For $\sd'\in\tDelta^+_\sd$, still define its $i$-th extended $g$-vector as $\deg^{\sd}x_i(\sd')$ and its $k$-th $c$-vector $c_k(\sd')$ as $\deg^{\sd}y_k(\sd')=\deg^{\sd}y(\sd)^{c_k(\sd')}$. Define its $G$-matrix $G(\sd')$ to be the $I\times I$-matrix $G(\sd')$ such that $\col_i G(\sd')=\deg^{\sd}x_i(\sd')$. Define its $C$-matrix to be the $\Iufv\times \Iufv$-matrix $C(\sd')$ such that $\col_k C(\sd')=c_k(\sd')$.

\begin{Prop}\label{prop:GC}
We have $G(\sd')\tB(\sd')=\tB(\sd)C(\sd')$ and $G(\sd')_{\Iufv,\Iufv}^T D C(\sd')=D$, where $D$ denotes the $I\times I$ diagonal matrix such that $D_{ii}=\frac{1}{\symm_i}$.
\end{Prop}
\begin{proof}
For any $k\in\Iufv$, we have $\col_k G(\sd')\tB(\sd')=G(\sd')\cdot \col_k\tB(\sd')=\sum b_{ik}(\sd')\deg^{\sd}x_i(\sd')=\deg^{\sd}y_k(\sd')$, and $\col_k\tB(\sd)C(\sd')=\tB(\sd)\cdot c_k(\sd')=\deg^{\sd}y(\sd)^{c_k(\sd')}=\deg^{\sd}y_k(\sd')$. This proves the first equality.

The second matrix equality can be checked locally, which is then a known result in the finite rank case, see \cite[Theorem 2.2.2(2),Proposition 2.2.4(4)]{qin2019bases}.
\end{proof}

\subsection{Injective-reachable}\label{sec:injective-reachable}
Choose a seed $\sd$. Assume that there exists a limit-mutation equivalent seed $\sd'\in\tDelta^+_\sd$ and a permutation $\sigma$ on $\Iufv$, such that the following holds
\begin{enumerate}
  \item For any $k\in \Iufv$, $\deg^\sd x'_{\sigma k}=-f_k+p_k$ for some $p_k\in \MCone_{\fv}$.
  \item For any $k\in \Iufv$, $\deg^\sd y'_{\sigma k}=-\deg^\sd y_k$, where $y'_{\sigma k}$ is viewed as an element in $\hLP$.
  \item $b'_{\sigma i,\sigma j}=b_{i,j}$ for all $i,j\in \Iufv$.
  \item $\symm_{\sigma k}(\sd')=\symm_k(\sd)$ for $k\in\Iufv$.
\end{enumerate}
In this case, we denote $\sd'$ by $\sd[1]$. We say $\sd$ is injective-reachable in the limit. Indeed, Condition (1) suffices. See the following Lemma \ref{lem:condition-inj-reachable}

\begin{Lem}\label{lem:condition-inj-reachable}
Condition (1) implies Conditions (2)(3)(4).
\end{Lem}
\begin{proof}
Let $P$ denote the permutation matrix on $\Iufv$ such that $P e_{\sigma k}=e_{k}$ for $k\in \Iufv$, where $e_k$ denote the unit vector in $\Z^{(I)}$. Then $G(\sd')_{\Iufv,\Iufv}=-P$. By $G(\sd')_{\Iufv,\Iufv}^T D C(\sd')=D$ in Proposition \ref{prop:GC}, we obtain the $\col_{\sigma k}C(\sd')=-\frac{\symm_{k}}{\symm_ {\sigma  k}}e_k$ for each $k\in\Iufv$. By Corollary \ref{cor:include-y-var}, it is a $c$-vector of a $y$-variable, which must be primitive in $\Z^{(I)}$ (see \cite[Corollary 2.2.3]{qin2019bases}). Thus $\symm_k=\symm_{\sigma k}$ and Conditions (2)(4) are verified. Condition (3) is deduced from $G(\sd')\tB(\sd')=\tB(\sd)C(\sd')$ in Proposition \ref{prop:GC}.
\end{proof}

If moreover we have $\sd[1]\in\Delta^+_\sd$, we say $\sd$ is injective-reachable. This can only happen when $|\Iufv|<\infty$. 

When $|\Iufv|<\infty$, Condition (1) implies Conditions (2)(3), see \cite[Section 2.3]{qin2019bases}. Moreover, condition (3) implies Condition (4) for connected finite principal quivers.

As in \cite{qin2017triangular}, we denote 
\[
  \Inj_k:=\Inj_k(\sd):=x'_{\sigma k},\ \hInj_k:=\Inj_k\cdot x^{-p_k}.
\] 
The symbol $\Inj$ is chosen because, for skew-symmetric $B$, these cluster variables are categorified by injective modules of the corresponding Jacobian algebra under the convention of \cite{qin2017triangular}, see \cite[Remark 5.3.1]{qin2017triangular}.

An admissible locally finite mutation sequence $\seq_{\uk}$ from $\sd$ to $\sd[1]$ is called an injective-reachable sequence, or a green to red sequence, following \cite{qin2017triangular} \cite{Keller11}.

\begin{Lem}\label{lem:extend-inj-seed}
For any $k\in \Iufv$, we have $(\mu_k\sd)[1]=\mu_{\sigma k}(\sd[1])$ associated with the same $\sigma$. 
\end{Lem}
\begin{proof}

Relabeling the seed $\sd[1]$ by $\sigma^{-1}$, we can assume $\sigma=\id$. Conditions (3)(4) hold by the definition of seed mutations. Since conditions (1)(2) only concern the degrees of Laurent monomials of the seed $\mu_k(\sd[1])$, it suffices to take the classical limit $q^\Hf=1$.

Denote $\Inj_i':=x_i(\mu_k(\sd[1]))$ for $i\in \Iufv$. In the classical case, the $k$-th exchange relation in $\sd[1]$ gives the following equation in $\hLP(\sd)$:
\[
  \Inj_k'=\Inj_k^{-1} \prod_{i\in\Iufv}\Inj_i^{[b_{ik}]_+} \prod_{i\in \Ifv} x_i^{[b_{ik}(\sd[1])]_+}+ \Inj_k^{-1}\prod_{j\in\Iufv}\Inj_j^{[-b_{jk}]_+} \prod_{j\in\Ifv}x_j^{[-b_{jk}(\sd[1])]_+}=:u_1+u_2.
\]
Indeed, $u_1,u_2$ are Laurent monomials in $\LP(\sd[1])$. By Conditions (2)(3), the $\deg^\sd \Inj_k'=\deg^\sd u_1$ and $\deg^\sd u_2= \deg^\sd u_1 +p^*(e_k(\sd))$. Notice that $\Inj_i'=\Inj_i$ for $i\neq k\in \Iufv$. Apply the tropical mutations $\phi_{\mu_k \sd,\sd}$ to $\deg^\sd \Inj_i'$, $i\in \Iufv$, we obtain Condition (1). We could obtain the desired statement from Lemma \ref{lem:condition-inj-reachable}.
\end{proof}

\begin{Lem}\label{lem:similar-limit-seeds}
Assume that $\sd$ and $\tsd$ are similar up to a permutation $\sigma$. Take any $\sd'=\seq \sd\in\tDelta^+_\sd$ with an admissible locally finite sequence $\seq$. Then the following statements are true.

(1) $\sigma\seq$ is an admissible locally finite mutation sequence on $\tsd$. $\sd'$ and $\tsd':=(\sigma\seq)\tsd$ are similar up to $\sigma$, such that $x_{\sigma i}(\tsd')\in\LP(\tsd)$ and $x_{i}(\sd')\in\LP(\sd)$ are similar pointed elements. 

(2) Let us choose a sequence $\seq'=\seq_{\uk'}$ for one block $\uk'$ such that $\sd=\seq'\sd'$ and the associated isomorphisms $(\seq')^*$ and $\seq^*$ are mutually inverse as in Theorem \ref{thm:merge-block}. Then we have $\tsd=(\sigma\seq')\tsd'$ and the associated homomorphisms $(\sigma\seq')^*$ and $(\sigma\seq)^*$ are mutually inverse. In particular, $\tsd'\in\tDelta^+_\tsd$.
\end{Lem}
\begin{proof}
Relabel $\tsd$ by $\sigma^{-1}$ so that we can assume $\sigma=\id$ for simplicity.

(1) It suffices to work with the case where $\seq=\seq_{\uk}$ for one block $\uk=(k_1,k_2,\ldots)$ of length $l$, since a general sequence is a composition of several single block sequences. The finite rank case is well-known, see \cite{qin2017triangular}, since the principal $g$-vectors and $F$-polynomials of all involved cluster variables and unfrozen exchange matrices depend only on $B(\sd)=B(\tsd)$. Admissibility of $\seq$ on $\tsd$ can be deduced from the equivalent form of the conclusion in Lemma \ref{lem:stabilize-B-matrix}. By Theorem \ref{thm:finite-cv-containment}, the comparison between the cluster variables and matrix entries of $\sd'$ and those of $\tsd'$ can be done locally at seeds $\sd_r:=\seq_{\uk[1,r]}\sd$ and $\tsd_r:=\seq_{\uk[1,r]}\tsd$ for $r$ large enough. This proves (1). 

(2) Now we have $\sd=\seq'\seq\sd$. By (1), $\tsd'':=\seq'\seq \tsd$ is similar to $\sd$, and $x_k(\tsd'')\in\LP(\tsd)$ are similar to $x_k\in\LP(\sd)$. Therefore, we have $x_k(\tsd'')=x_k(\tsd)\cdot p_k$ for some frozen factor $p_k$, $\forall k\in \Iufv$.

Lemma \ref{lem:finite-step-strong-stable} allows us to use finite mutation sequences to approximate the action of $\seq'\seq$ on the cluster variables and exchange matrices of $\sd$. By similarity and mutation rules, the corresponding cluster variables and exchange matrices of $\tsd''$ are also obtained by the same finite sequences. We deduce that $x_k(\tsd'')$ are cluster variables of $\clAlg(\tsd)$. Then we deduce $x_k(\tsd'')=x_k(\tsd)$, i.e, $p_k=1$, from the well-known fact in the finite rank case, or from the valuation result $\nu_j(x_k(\tsd''))=0$ for all $j\in \Ifv$. This implies $\seq^*:\cF(\tsd')\hookrightarrow \cF(\tsd)$ and $(\seq')^*:\cF(\tsd)\hookrightarrow \cF(\tsd')$ are inverse to each other. By Corollary \ref{cor:isom-imply-injective}, we further deduce that $p^*_{\tsd'}$ is injective.

Finally, by considering the mutation of $y$-variables following $\seq$ and $\seq'$ in the classical case, we deduce that, after identifying the inital $y$-variables $y_k(\sd)$ with $y_k(\tsd)$ for $k\in \Iufv$, the mutation rule of $y$-variables in \eqref{eq:mutation-y} implies $y_k(\seq\sd)=y_k(\seq\tsd)$ and $y_k(\seq'\seq\sd)=y_k(\seq'\seq\tsd)$ as rational functions of the initial $y$-variables, for $k\in\Iufv$. Consequently, $y_k(\tsd'')=y_k(\tsd)$. So $\tB(\tsd'')=\tB(\tsd)$. In the quantum case, we obtain $\Lambda(\tsd'')=\Lambda(\tsd)$ by comparing the $q$-commutativity between the corresponding quantum cluster variables. We conclude $\tsd''=\tsd$.
\end{proof}

By Theorem \ref{thm:merge-block}, we can choose a block $\uk$ such that $\sd[1]=\seq_{\uk}\sd$. Conversely, we can choose a block $\uk'=(k'_1,k'_2,\ldots)$ such that $\sd=\seq_{\uk'}\sd[1]$. 
\begin{Prop}\label{prop:inj-reachable-limit-extend}
All seeds in $\tDelta^+_\sd$ are injective-reachable in the limit.
\end{Prop}
\begin{proof}
Take any $\tsd\in\tDelta_\sd$. We can assume $\tsd=\seq_{\uj}\sd$ for some block $\uj=(j_1,j_2,\ldots)$ of length $l$ by Theorem \ref{thm:merge-block}. We need to show $(\seq_{\uj}\sd)[1]=(\sigma\seq_{\uj})(\sd[1])$. The case $l<\infty$ is implied by Lemma \ref{lem:extend-inj-seed}. For the case $l=\infty$, denote $\tsd=\seq_{\uj}\sd$ and $\tsd'=(\sigma\seq_{\uj})(\sd[1])$. Notice that $\tsd'\in\tDelta_\tsd$ by Lemma \ref{lem:similar-limit-seeds}. By the finite length case, we already know $\sd[1]_r=\sd_r[1]$, where we denote $\sd_r=\seq_{\uj[1,r]}\sd$ and $\sd[1]_r:=\sigma\seq_{\uj[1,r]}(\sd[1])$. 

In order to prove $\tsd'=\tsd[1]$, it suffices to verify Condition (1) for each $k\in \Iufv$ by Lemma \ref{lem:condition-inj-reachable}. Relabel $\sd[1],\sd_r[1],\tsd'$ by $\sigma^{-1}$ so that we work with $\sigma=\id$. 

Consider the Laurent expansion of $x_k(\tsd')$ in $\LP(\tsd)$. Let $J_1$ denote the set of $x_i(\sd')$ that appears in this Laurent expansion, and $J_2$ denote the set of $Y_i$ that appears in the $F$-polynomial of $x_k(\tsd')$ in $\LP(\tsd)$. Denote $J:=\supp(J_1\cup J_2;\tsd,\tsd')$. By Lemma \ref{lem:finite-step-strong-stable}, we can find $r$ large enough such that $x_j(\sd_r)=x_j(\tsd)$, $y_j(\sd_r)=y_j(\tsd)$, $x_j(\sd[1]_r)=x_j(\tsd')$, and $y_j(\sd[1]_r)=y_j(\tsd')$, for $j\in J$. Then the Laurent expansion and $F$-polynomial of $x_k(\sd[1]_r)$ in $\LP(\sd_r)$ is the same as those of $x_k(\tsd')$ in $\LP(\tsd)$. We deduce that $\tsd'$ satisfy Condition (1) with respect to $\tsd$.
\end{proof}

Recall that $\pr_{\Iufv}\deg^\sd x_{\sigma k}(\sd[1])=-f_k$ for a permutation $\sigma$. Now assume $\sd$ and $\tsd$ are two seeds similar up to a permutation $\tau$ on $\Iufv$. Denote $\tsd'=(\tau\seq_{\uk})(\tsd)$. We have $\pr_{\Iufv}\deg^{\tsd}x_{\tau \sigma \tau^{-1}k}(\tsd')=-f_k$, see Lemma \ref{lem:similar-limit-seeds}. Therefore, Condition (1) is true. We have $\tsd'=\tsd[1]$ by Lemma \ref{lem:condition-inj-reachable}.

Denote $\sd[0]=\sd$. For any $d\geq 0$, we define $\sd[d+1]=\seq_{\sigma^d \uk}\sd[d]$. For any $d\geq 1$, we recursively define $\sd[-d]=\seq_{\sigma^{-d}\uk'}\sd[-d+1]$. Using Proposition \ref{prop:inj-reachable-limit-extend} and Lemma \ref{lem:similar-limit-seeds}, we deduce $\sd[d+1]=\sd[d][1]$, $\sd[d+1]=\seq_{\sigma^d \uk}\sd[d]$, and $\sd[-d]=\seq_{\sigma^{-d}\uk'}\sd[-d+1]$ for all $d\in\Z$. This fact is known in finite principal rank case in \cite{qin2017triangular}.

\begin{Prop}[{\cite[Proposition 3.3.11]{qin2019bases}}]\label{prop:order-reverse}
Relabel the seed $\sd[-1]$ if necessary, we can assume $\sigma=1$. For any $h,h'\in \MCone(\sd)\simeq \Z^{(I)}$, define the elements $m=\psi_{\sd[-1],\sd}h$ and $m'=\psi_{\sd[-1],\sd}h'$ in $\MCone(\sd[-1])\simeq \Z^{(I)}$. Then we have $h=h'+\tB(\sd)n$ for some $n\in \N^{(\Iufv)}$ if and only if $m=m'-\tB(\sd[-1])n$.
\end{Prop}

\begin{Prop}[{\cite[Proposition 3.3.12]{qin2019bases}}]\label{prop:swap-deg-codeg}
For any $z\in\LP(\sd)\cap\LP(\sd[-1])$, $z$ is $h$-copointed in $\LP(\sd)$ if and only if it is $m$-pointed in $\LP(\sd[-1])$ for $m=\psi_{\sd[-1],\sd}h$.
\end{Prop}
\begin{proof}
Let us briefly recall the proof. Denote the Laurent expansion of $z$ in $\LP(\sd)$ by $\sum c_h x^h$, $c_h\in \kk$. Denote $\sd=\seq \sd[-1]$. Then we have $\seq^*(z)=\sum c_h \seq^*(x^h)$ in $\cF(\sd[-1])$. Moreover, we can calculate $\sum c_h \seq^*(x^h)$ in $\hLP(\sd[-1])$ by treating $\seq^*(x^h)$ as formal Laurent series. Notice that $\seq^*(x^h)$ is $m$-pointed for $m=\psi_{\sd[-1],\sd}h$. By Proposition \ref{prop:order-reverse}, $x^h$ contributes the minimal $\prec_{\sd}$ term in $\sum c_h x^h$ if and only if the $m$-pointed series $\seq^*(x^h)$ contributes the maximal $\prec_{\sd[-1]}$ term in $\sum c_h \seq^*(x^h)$. The desired claim follows.
\end{proof}

\begin{Lem}\label{lem:local-approx-deg}
   Take any $\sd'\in\tDelta^+_\sd$ such that $\sd'=\seq_{\uk}\sd$ for a block $\uk=(k_1,k_2,\ldots)$. We identify all $\MCone$-lattices with $\Z^{(I)}$ and $\NCone_{\ufv}$ lattices with $\Z^{(\Iufv)}$ via the natural isomorphisms. Denote $\sd_r:=\seq_{\uk[1,r]}\sd$. Take any finite subsets $J,J'\subset I$. Then, for $r$ large enough, the following conditions are true.
   \begin{itemize}
   \item $\psi_{\sd_r,\sd}m=\psi_{\sd',\sd}m$ for $m\in \Z^{(J)}$.
   \item $\prec_{\sd_r}$ and $\prec_{\sd'}$ coincide on $\Z^{(J')}$.
   \end{itemize}
\end{Lem}
\begin{proof}
Denote $\seq=\seq_{\uk}$ and choose any $\seqnu$ such that $\sd'=\seqnu\sd$. 

(1) Let $J_1$ denote the set of $i$ such that $(\deg^{\sd'}x_j)_i\neq 0$ for some $j\in J$. Let $K$ denote the set $k$ such that $Y_k$ appears in the $F$-polynomial of the Laurent expansion of $x_j$ in $\LP(\sd')$ for some $j\in J$. By Lemma \ref{lem:finite-step-strong-stable}, when $r$ is large enough, for each $m\in\Z^{(J)}$, the formal Laurent expansion and the $F$-function of $x^m$ in $\hLP(\sd')$ and those of $x^m$ in $\hLP(\sd_r)$ are the same. We obtain (1) by comparing the leading degrees.

(2) Choose $r$ large enough so that $\uk_{[r+1,\infty)}$ does not include letters in $J'$. Then $\psi_{\sd',\sd_r}:\Z^{(I)}\rightarrow \Z^{(I)}$ restricts to the identity map $\Z^{(J')}$. Since $y_k(\sd_r)$ are $y$-variables of the cluster algebra $\clAlg(\sd')$, for any $n\in \Z^{(\Iufv)}$, we have $\psi_{\sd',\sd_r}\deg^{\sd_r}y(\sd_r)^n=\deg^{\sd'}y(\sd')^{n'}$ for some $n'\in \Z^{(\Iufv)}$, which can be computed from the $c$-vectors. In particular, we have $ \psi_{\sd',\sd_r}\tB(\sd_r)\Z^{(\Iufv)}\subseteq \tB(\sd')\Z^{(\Iufv)}$. Thus we deduce
\[
  \Z^{(J')}\cap \tB(\sd_r)\Z^{(\Iufv)} \subset \Z^{(J')}\cap \tB(\sd')\Z^{(\Iufv)}.
\]
Denote $H:=\Z^{(J')}\cap \tB(\sd')\Z^{(\Iufv)}$. It is a finite rank abelian subgroup of $\Z^{(J')}$. Let $v_1,v_2,\ldots, v_p$ denote a basis of $H$, where we denote $v_a=\tB(\sd')n_a$ for some $n_a\in \Z^{(\Iufv)}$. Let $K$ denote the set of $k$ such that $(n_a)_k\neq 0$ for some $a$. Choose $r$ large enough such that $\col_k\tB(\sd_r)=\col_k\tB(\sd')$ for $k\in K$. Then $\Z^{(J')}\cap\tB(\sd_r) \Z^{(\Iufv)}=\Z^{(J')}\cap\tB(\sd') \Z^{(\Iufv)}$ and $\Z^{(J')}\cap\tB(\sd_r) \N^{(\Iufv)}=\Z^{(J')}\cap\tB(\sd') \N^{(\Iufv)}$. The second equality implies (2).
\end{proof}

In particular, in Lemma \ref{lem:local-approx-deg}, for any $\Theta\subset\Z^{(J)}$, the first statement holds on $\Theta$, and the second statement holds on $\Theta':= \psi_{\sd',\sd}\Theta$. Lemma \ref{lem:local-approx-deg} implies the following analog of \cite[Proposition 3.3.12]{qin2019bases}.
\begin{Cor}\label{cor:local-swap-deg}
Identify the $\MCone$-lattices with $\Z^{(I)}$.

(1) Take any $z\in\LP(\sd)$. Then there is a seed $\tsd\in \Delta^+_\sd$, such that $z$ is $h$-copointed in $\LP(\sd)$ if and only if $z$ is $m$-pointed in $\hLP(\tsd)$, where $m=\psi_{\sd[-1],\sd}h$. 

(2) Take any $z\in \LP(\sd[-1])\cap\LP(\sd)$. Then there exists some seed $\tsd'\in\Delta^+_{\sd[-1]}$, such that $z$ is $m$-pointed in $\LP(\sd[-1])$ if and only if $z$ is an $h$-copointed element in $\LP(\tsd')$, where $m=\psi_{\sd[-1],\sd}h$.
\end{Cor}
\begin{proof}
(1) Let $\Theta$ denote the set of Laurent degrees appearing in $z\in \LP(\sd)$. Choose $\uk=(k_1,k_2,\ldots)$ such that $\sd[-1]=\seq_{\uk}\sd$. By Lemma \ref{lem:local-approx-deg}, we can find $\tsd:=\seq_{\uk[1,r]}\sd$ such that each Laurent monomial of $z\in\LP(\sd)$ has the same Laurent expansion in $\sd[-1]$ and $\tsd$, and the dominance orders $\prec_{\sd[-1]}$ and $\prec_{\tsd}$ coincide on their degrees. The claim follows from Proposition \ref{prop:order-reverse}.

(2) Choose $\uk=(k_1,k_2,\ldots)$ such that $\sd=\seq_{\uk}\sd[-1]$. For any $r\in\N$, denote $\sd[-1]_r:=\seq_{\uk[1,r]}\sd[-1]$. Let $J$ denote the set of vertices $i$ such that $x_i(\sd)$ appears in the Laurent expansion of $z\in\LP(\sd)$. By Theorem \ref{thm:finite-cv-containment} and Lemma \ref{lem:local-approx-deg}, we can choose $r$ large enough, such that $x_j(\sd[-1]_r)=x_j(\sd)$ for $j\in J$, and $\prec_{\sd}$ and $\prec_{\sd[-1]_r}$ coincides on $\Z^{(J)}$. Denote $\tsd':=\sd[-1]_r$. Then $z$ has the same Laurent expansion in $\LP(\sd)$ and $\LP(\tsd')$, and the dominance orders $\prec_{\sd}$ and $\prec_{\tsd'}$ coincide on the degrees of the Laurent monomials appearing. The claim follows from Proposition \ref{prop:swap-deg-codeg} applied to $\sd[-1],\sd$.
\end{proof}

The following generalizes \cite[Lemma 3.4.12]{qin2019bases} to the infinite rank case.
\begin{Lem}\label{lem:cpt-pointed-cm}
Assume ${\sd_0}$ is injective-reachable in the limit. Let $z,w$ be two elements in $\upClAlg$ such that $w$ is a localized cluster monomial, $\deg^{\sd_0} z=\deg^{{\sd_0}} w$, and $z$ is compatibly pointed at all seeds $\sd\in\Delta^+_{\sd_0}$. Then $z=w$. 
\end{Lem}
\begin{proof}
Take any seed $\sd\in \Delta^+_{\sd_0}$. Then $z,w$ are pointed at $\sd$ at the same degree. Let $\Theta$ denote the set of Laurent degrees of $z,w$ and $\sd'=\sd[-1]$. Apply Lemma \ref{lem:local-approx-deg} to $\Theta$, $\sd'$, we obtain a seed $\tsd\in\Delta^+_\sd$, such that $z,w$ are $m$-pointed at $\tsd$ if and only if they are $h$-copointed at $\sd$ for $m=\psi_{\sd[-1],\sd}h$. Since $z,w$ are compatibly pointed at seeds in $\Delta^+_{\sd_0}$, they are pointed at the same degree at $\tsd$, which implies that they are copointed at $\sd$ at the same codegree. Finally, choose $\sd$ to be the seed in which $w$ is a localized cluster monomial, we deduce $z=w$. 
\end{proof}

The following result generalizes its counterpart in finite principal rank case by \cite{muller2015existence}.
\begin{Thm}\label{thm:subseed-inj-reachable}
Assume $\sd$ is injective-reachable in the limit. Let $K$ denote any finite subset of $\Iufv$ and $F:=\Iufv\setminus K$. Then $\frz_F \sd$ obtained from $\sd$ by freezing $F$ is injective-reachable.
\end{Thm}
\begin{proof}
By assumption, for $k\in K$, we have $\deg^\sd I_k=-f_k+p_k$ for some $p_k\in\MCone_{\fv}$, where $I_k:=x_{\sigma k}(\sd[1])$. By Theorem \ref{thm:finite-cv-containment}, we can choose a finite sequence $\seq_{\uj}$ and obtain $\tsd=\seq_{\uj}\sd\in\Delta^+_\sd$, such that $x_{\sigma k}(\tsd)=x_{\sigma k}(\sd[1])=I_k$ for $k\in K$. Let $J$ denote the set of vertices appearing in $\uj$. Denote $F':=\Iufv\setminus (J\cup K)$. After freezing $F'$, we still have $\frz_{F'}\tsd=\seq_{\uj}\frz_{F'}\sd$. Now $\frz_{F'}\tsd$ and $\frz_{F'}\sd$ are finite principal rank seeds. Notice that $\sigma K\subseteq J$ and $F'\subseteq F$. 

Following \cite{qin2023freezing}, applying the freezing operator $\frz_{F}$ to $I_k$ for each $k\in K$, i.e., sending $Y_i$ to $0$ in its $F$-polynomial for $i\in F$, we obtain a localized cluster monomial $\frz_{F}(I_k)$ of the cluster algebra $\clAlg(\frz_{F}\sd)$, which satisfies $\deg^{\frz_{F}\sd}\frz_{F}(I_k)=\deg^{\sd}I_k=-f_k+p_k$. By \cite[Lemma 5.3, Lemma 5.6]{qin2023freezing}, these localized cluster monomials belong to a common seed in $\tsd'=\seq_{\uk}\frz_F\sd\in \Delta^+_{\frz_F \sd}$, where $\uk$ is a finite sequence in $K$. By the sign-coherence of the $g$-vectors of $\tsd'$, see \cite{FominZelevinsky07} \cite{gross2018canonical}, all $k$-th coordinates of the cluster variables of $\tsd'$ with respect to $\frz_F\sd$ are non-positive in this case. We deduce that $\tsd'$ has cluster variables of $\clAlg(\frz_F\sd)$ whose principal $g$-vector is $-f_k$. Thus Condition (1) is verified. 

Using Lemma \ref{lem:condition-inj-reachable}, we obtain that $\frz_{F}\sd$ is injective-reachable with $(\frz_{F}\sd)[1]=\seq_{\uk}\frz_{F}\sd$.
\end{proof}

When $\sd[1]\in\Delta^+$, we can choose $\seq$ to be a finite mutation sequence $\Sigma$. Let $G_\Sigma[0,1]$ denote the set of seeds appearing along $\Sigma$. For $a\leq b\in\Z$, denote $G_\Sigma[a,b+1]:=\{\sd'[d]\mid \sd'\in G_\Sigma[0,1],d\in[a,b]\}$, which is a connected graph in $\Delta^+$. Denote $G_\Sigma(\Z):=\cup_{a\leq b} G_\Sigma[a,b+1]$.

\subsection{Twist automorphism of Donaldson-Thomas type}\label{sec:DT}
Assume $\sd$ is injective-reachable in the limit. Choose an admissible locally finite $\seq$ such that $\sd[1]=\seq\sd$. Notice that the seeds $\sd[1]$ and $\sd$ are similar in the sense of \cite[Definition 4.1]{qin2023analogs}. Identify $\MCone_{\fv}$ and $\MCone_{\fv}(\sd[1])$ such that $f_j$ is identified with $f_{j}(\sd[1])$ for $j\in \Ifv$. 

Following \cite[Proposition 5.1]{kimura2022twist}, we have a bijective linear map $\var:\MCone\rightarrow \MCone(\sd[1])$ such that
\[
\begin{aligned}
  \var(f_k)&=f_{\sigma k}(\sd[1])-p_k,\ k\in \Iufv\\
  \var(f_j)&=-f_j,\ j\in\Ifv.
\end{aligned}
\] 
Then the map satisfies $\psi_{\sd,\sd[1]}\var (m)=-m$, $\forall m\in \MCone$ and $\var(p^*e_k)=p^*(e_{\sigma k}(\sd[1]))$. $\var$ induces a monomial map from $\LP$ to $\LP(\sd[1])$, sending $x^m$ to $x(\sd[1])^{\var(m)}$. Notice that $\var$ is a $\kk$-algebra homomorphism.

Following \cite{kimura2022twist}, introduce the automorphism $\DT_\sd$ on $\upClAlg(\sd)$ such that $\DT_\sd=\seq^*\circ \var$. $\DT_\sd$ is called the canonical twist automorphism of Donaldson-Thomas type (DT twist automorphism for short) on $\upClAlg(\sd)$. For $\sd'=\seq'\sd\in \Delta^+_\sd$, where $\seq'$ is a finite mutation sequence, introduce the corresponding $\DT_{\sd'}$.
\begin{Lem}\label{lem:canonical-DT-change}
We have $(\seq')^*\circ \DT_{\sd'}=\DT_\sd\circ (\seq')^*$.
\end{Lem}
\begin{proof}
The verification is standard following the approach of \cite[Section 3.3]{kimura2022twist}, but it was not presented in \cite{kimura2022twist}. So we give a proof here. Relabeling the seeds $\sd[1]$ by the permutation $\sigma^{-1}$ if necessary, we can assume $\sigma=\id$. Identify the fraction fields and omit the symbol $\mu_k^*$ for simplicity in the following.

It suffices to consider the case $\sd'=\mu_k\sd$ and verify that both sides have the same action on $x'_i$, $i\in I$. This is obvious for $i\neq k$. We still need to verify  $\DT_{\sd'}(x'_k)=\DT_\sd(x'_k)$. Since the canonical DT twist automorphism sends an element to a localized element in a similar seed, it sends a localized cluster monomial to a localized cluster monomial (Theorem \ref{thm:cluster-expansion}). So it suffices to verify that the two localized cluster monomials on both sides have the same degree in the classical case.

Denote $b:=\col_k \tB\in\Z^{(I)}$ and $b_+=[b]_+$, $b_-=[-b]_+$. In the classical case, take the $k$-th exchange relation in $\sd$: $x_k*x'_k=x^{b_+}+x^{b_-}=x^{b_+}(1+(y_k)^{-1})$. Applying $\DT_\sd$ to it, and using $\DT_\sd(y_k)=y_k(\sd[1])$, we obtain 
\[
\DT(x_k)*\DT_\sd(x'_k)=\DT(x^{b_+})+\DT(x^{b_-})=\DT(x^{b_+})(1+y_k(\sd[1])^{-1}).  
\]
Since $\deg^\sd y_k(\sd[1])=-\deg^\sd y_k$, we have $\deg^\sd\DT_\sd(x'_k)=-\deg^\sd \DT_\sd(x_k)+\deg^\sd \DT_\sd(x^{b_+})=f_k-\sum_{i}[b_{ik}]_+ f_i$. Therefore, $\deg^{\sd'}\DT_\sd(x'_k)=\phi_{\sd',\sd}\deg^\sd\DT_\sd(x'_k)=-f'_k=\deg ^{\sd'}\DT_{\sd'}(x'_k)$. So $\DT_\sd(x'_k)$ and $\DT_{\sd'}(x'_k)$ have the same degree as desired.
\end{proof}
By Lemma \ref{lem:canonical-DT-change}, after identifying $\upClAlg(\sd)$ with $\upClAlg(\sd')$ via $(\seq')^*$, we can denote $\DT_\sd$ by $\DT$ without specifying the choice of the seed in $\Delta^+$.

\subsection{Triangular basis}\label{sec:tri-basis}
In the following, we work with the quantum case $\kk=\Z[q^{\pm\Hf}]$, where $q^\Hf$ is a formal parameter. Assume that $\sd$ is injective-reachable in the limit. Choose $\sd[1]\in\tDelta^+_\sd$.

As before, let $\alg$ denote $\clAlg$ or $\upClAlg$. Identify $\MCone$ with $\Z^{(I)}$. For any $d_x\in \N^{(\Iufv)}\oplus \Z^{(\Ifv)}$ and $d_I\in \N^{(\Iufv)}$, we introduce the normalized ordered product
\[
  \func_{d_x;d_I}:=[x^{d_x}*\hInj^{d_I}]^\sd,
\]
where $\hInj^{d_I}:=[\prod_{k}\hInj_k^{(d_I)_k}]^\sd$. It is $(d_x-d_I)$-pointed. It is called reduced if $(d_x)_k(d_I)_k=0$ for all $k\in \Iufv$. We denote reduced $\func_{d_x;d_I}$ by $\func_{d_x-d_I}$, called the distinguished $(d_x-d_I)$-pointed function. 

Let $\func$ denote the set $\{\func_m \mid m\in\MCone\}$. By construction, it is linearly independent. Denote its classical limit by $\func=\{\func_m\}$ when we work with the classical case.

\begin{Lem}[{\cite[Lemma 5.4.2]{qin2017triangular}}]\label{lem:func-adjacent-comaptible-deg}
The set $\func$ is compatibly pointed in $\sd$ and $\mu_k\sd$ for any $k\in I_{\ufv}$. 
\end{Lem}

Applying \cite[Proposition 4.2.1]{qin2019bases} to $\func$, we obtain the following.
\begin{Prop}\label{prop:decomp-coeff-unchange}
Take any $k\in\Iufv$ and $z\in\LP\cap\LP(\mu_k \sd)$. Take the $\prec_\sd$-decomposition of $z$ into $\func$ in $\hLP$ and the $\prec_{\mu_k\sd}$-decomposition of $z$ into $\func$ in $\hLP(\mu_k \sd)$. Then, for any $\func_m\in\func$, its coefficients in the two decompositions are the same.
\end{Prop}

For each $m\in\MCone$, there exists a unique $m$-pointed element $\can_m\in\hLP$, such that it is bar-invariant, and it has a $(\prec_\sd,\mm)$-unitriangular decomposition into $\func$:
\begin{align}
    \can_m&=\func_m+\sum_{m'\prec_\sd m} b_{m'}\func_{m'},\ b_{m'}\in\mm,   \label{eq:weak-tri-L-to-I}
\end{align}
see \cite[Section 6.1]{qin2020dual}.

\begin{Def}[(Weakly) triangular topological basis]
  We call $\can:=\can(\sd):=\{\can_m\mid m\in\MCone \}$ the weakly triangular topological basis of $\hLP$. We call $\can$ the triangular topological basis of $\hLP$ if, for any $i\in I$ and $\can_m\in\can$, the normalized product $[x_i*\can_m]^\sd$ has a \( \prec_\sd,\mm \)-unitriangular decomposition into \( \can \):
  \begin{align}
    [x_i*\can_m]^\sd &= \can_{m+f_i} + \sum_{m'\prec_\sd m+f_i} c_{m'}\can_{m'},\ c_{m'}\in\mm. \label{eq:tri-basis-triangular}
  \end{align}
\end{Def}
By definition, the weak triangular topological basis $\can(\sd)$ contains all cluster monomials in $\sd$, $\sd[1]$, and factors through the frozen factors $\frGroup$. By reversing \eqref{eq:weak-tri-L-to-I}, any distinguished $m$-pointed function $\func_m$ has a \( (\prec_\sd,\mm) \)-unitriangular decomposition into \( \can \):
  \begin{align}
    [x^{[m_{\ufv}]_++m_{\fv}}*\hInj^{[-m_{\ufv}]_+}]^\sd &= \can_{m} + \sum_{m'\prec_\sd m} c_{m'}\can_{m'},\ c_{m'}\in\mm, \label{eq:weak-tri-basis-triangular}
  \end{align}
where $m_{\ufv}=\pr_{\Iufv}m$ and $m_{\fv}=\pr_{\Ifv}m$.

\begin{Def}[(Weakly) triangular basis]
The weakly triangular topological basis $\can$ of $\hLP$ is called the weakly triangular basis of $\alg$ at $\sd$ if it is a basis of $\alg$.

If $\can$ is the triangular topological basis $\can$ of $\hLP$ and is also a basis of $\alg$, it is called the triangular basis of $\alg$ at $\sd$.
\end{Def}

\begin{Lem}\label{lem:cpt-pointed-limit}
Choose any $\sd'\in\tDelta^+_\sd$. Take a finite collection of $m_i$-pointed elements $z_i\in\alg(\sd)\subset \LP(\sd)$ for distinct $m_i\in\MCone(\sd)$. If $z_i$ are compatibly pointed at all seeds in $\Delta^+_\sd$, then they are $m'_i$-pointed in $\LP(\sd')$ for distinct $m'_i$, and there exists a seed $\tsd\in\Delta^+_\sd$, such that the Laurent expansions of $z_i$ in $\LP(\sd')$ and $\LP(\tsd)$ are the same, $z_i$ are $m'_i$-pointed in $\LP(\tsd)$, and $m'_i\prec_{\sd'}m'_j$ if and only if $m'_i\prec_{\tsd}m'_j$.
\end{Lem}
\begin{proof}
By Theorem \ref{thm:merge-block}, we can choose a single block sequence $\seq=\seq_{\uk}$ such that $\sd'=\seq\sd$. Denote $\sd_r=\seq_{\uk[1,r]}\sd$. By Theorem \ref{thm:inf-upClAlg}, all $z_i$ belong to $\LP(\sd')$. Let $\Theta'$ be the Laurent degrees appearing in the Laurent expansions of $z_i$ in $\LP(\sd')$. By Lemma \ref{lem:local-approx-deg} and Lemma \ref{lem:stabilize-B-matrix}, we can find $r$ large enough such that the Laurent expansions of $z_i$ in $\LP(\sd')$ and $\LP(\sd_r)$ are the same, and $\prec_{\sd'}$ and $\prec_{\sd_r}$ coincide on $\Theta'$. Since $z_i$ are $m'_i$-pointed at $\sd_r$ at distinct $m'_i=\phi_{\sd_r,\sd}m_i$, they are $m'_i$-pointed at $\sd'$ too.
\end{proof}

\begin{Thm}\label{thm:common-triangular-limit-seed}
If $\can$ is the common triangular basis for $\alg(\sd)$, it is the triangular basis of $\alg$ at every limit-mutation equivalent seed $\sd'\in\tDelta^+_\sd$.
\end{Thm}
\begin{proof}
Take any cluster variable $z$ of $\sd'$ and any basis element $b\in\can$, consider $z':=[z*b]^{\sd'}=q^{\alpha}z*b$. It is a finite sum of basis elements $\can_i\in \can$, which we denote by $q^{\alpha}z*b=\sum c_i\can_i$, $c_i\in \kk$. Notice that $z,b,\can_i$ also belong to $\LP(\sd')$. By Lemma \ref{lem:cpt-pointed-limit}, we can find a seed $\tsd\in\Delta^+_\sd$ such that each of these elements takes the same Laurent expansion in $\LP(\sd')$ and in $\LP(\tsd)$, and the dominance orders $\prec_{\sd'}$ and $\prec_{\tsd}$ among the Laurent degrees of their terms coincide. This mean $z$ is a cluster variable of $\tsd$. Since $\can$ is triangular at $\tsd$, for some $\beta$, $q^{\beta}z*b$ has a $(\prec_{\tsd},\mm)$-unitriangular decomposition into these $\can_i$. Since $q^{\alpha}z*b$ and $q^{\beta}z*b$ are both pointed, we deduce $\alpha=\beta$. 

Finally, by Proposition \ref{prop:inj-reachable-limit-extend}, there exists $\sd'[1]\in\tDelta^+_{\sd}$. The cluster monomials of $\sd'[1]$ are cluster monomials of $\clAlg(\sd)$, and thus belong to $\can$. We deduce that $\can$ is a triangular basis at $\sd'$.
\end{proof}

\section{Criteria for pointed bases}\label{sec:pointed_bases}
We choose and fix an initial seed $\sd_0$ that is injective-reachable in the limit. As before, let $\alg$ denote the ordinary cluster algebra $\clAlg$ or the upper cluster algebra $\upClAlg$ defined over $\kk=\Z$ or $\Z[q^{\pm\Hf}]$.

\subsection{Useful lemmas}

For any $0\neq z=\sum c_m x^m\in \LP$, $c_m\in \kk$, its Newton polytope $\Newt_\sd(z)$ is the convex hull of $\{m\mid c_m\neq 0\}$ in $\MCone(\sd)_\R$. Denote $\Newt_\sd(0):=\varnothing$. 

\begin{Lem}\label{lem:Newt-tropical}
Take any $z,w\in\LP(\sd)$. $\Newt_\sd(z)\subseteq\Newt_\sd(w)$ if and only if $z^\trop(n)\leq w^\trop(n)$, $\forall n\in\NCone(\sd)$.
\end{Lem}
\begin{proof}
It is straightforward to check the statement using definitions.
\end{proof}

\begin{Lem}\label{lem:transport-newton-polytope-inclusion}
Take any $z,w\in\upClAlg$. If $\Newt_\sd(z)\subseteq\Newt_\sd(w)$, then $\Newt_{\sd'}(z)\subseteq\Newt_{\sd'}(w)$ in any seed $\sd'\in\Delta^+_\sd$.
\end{Lem}
\begin{proof}
The statement follows from Lemma \ref{lem:Newt-tropical} and Lemma \ref{lem:trop-func-global}, which states the inequality in Lemma \ref{lem:Newt-tropical} holds in other seeds too. 
\end{proof}

The following statement and its proof is a Newton polytope analog of \cite[Lemma 3.4.12]{qin2019bases}.
\begin{Lem}\label{lem:newton-inclusion-cm}
  Take $0\neq z,w\in\upClAlg$ such that $\Newt_\sd(z)\subseteq\Newt_\sd(w)$. If $w$ is a localized cluster monomial in some seed $\sd'$, then we have $z=c w$ for some $0\neq c\in\kk$.
\end{Lem}
\begin{proof}
By Lemma \ref{lem:transport-newton-polytope-inclusion}, we have $\Newt_{\sd'}(z)\subset\Newt_{\sd'}(w)=\{\deg^{\sd'}w\}$. Therefore, $\Newt_{\sd'}(z)=\{\deg^{\sd'} w\}$ and the claim follows.
\end{proof}

\begin{Lem}[\cite{HernandezLeclerc09}]\label{lem:pos-basis-LP}
Assume $\alg$ has a positive basis $\base$ such that it contains all cluster monomials of a seed $\sd$. Then any $z\in \base$ has non-negative Laurent coefficients in $\LP(\sd)$.
\end{Lem}

\begin{Lem}\label{lem:bipointed-initial-cm}
Assume $\alg$ has a basis $\base$ which is $\MCone(\sd)$-pointed and $\MCone(\sd)$-copointed in some seed $\sd$. Then all localized cluster monomials of $\sd$ belong to $\base$.
\end{Lem}
\begin{proof}
For any localized cluster monomial $x^m$, take the finite decomposition $x^m=\sum c_g \base_g$, $c_g\neq 0$, where $\base_g$ is $g$-pointed and $h$-copointed for some $h$. This is a $\prec_\sd$-triangular decomposition, thus we have $g\preceq_{\sd}m$, see \cite[Lemma 3.1.10]{qin2017triangular}. Similarly, by considering the codegrees, we deduce $m\preceq_{\sd} h$ for all $\base_g$ appearing. Combined with $h\preceq g$, we obtain that $h=g$ and thus each $\base_g$ appearing takes the form $x^m$.   
\end{proof}

\begin{Lem}\label{lem:pointed-admissible}
Assume that $\can$ is a basis of $\alg$ such that it is $\MCone(\sd)$-pointed and $\MCone(\sd)$-copointed in $\LP(\sd)$. Then, for any $k\in I_{\ufv}$ and $d\in \N$, we have $x_k(\mu_k \sd)^d\in \can$.
\end{Lem}
\begin{proof}
  Denote $\sd'=\mu_k \sd$, $x'_k=x_k(\mu_k \sd)$ and $z=(x'_k)^d$. Denote $g=\deg z$ and $h=\codeg z$. We have a $\prec_\sd$-unitriangular decomposition of $z$ into $\can$:
  \[
    z=\sum_{g'\preceq_\sd g}c_{g'}\can_{g'},\ c_{g'}\in\kk,\ c_g=1.
  \]  
  For each $\can_{g'}$, denote its codegree by $h(g')$, and denote it by $\can^{h(g')}$. Then, with respect to the codegrees, we obtain $h\preceq_{\sd} h(g')$ for all $g'$ appearing. So we obtain $h\preceq_{\sd} h(g')\preceq_{\sd}g'\preceq_\sd g$. Since $h=g+d\cdot p^*(e_k)$, we must have $g'=g+r(g')\cdot p^*(e_k)$ and $h(g')=g+s(g')\cdot p^*(e_k)$ for some $0\leq r(g')\leq s(g')\leq d$. In particular, we have $\Newt_{\sd}(\can_{g'})\subseteq \Newt_\sd(z)$. Then Lemma \ref{lem:newton-inclusion-cm} implies $\can_{g'}=cz$ for some $c\in\kk$. Since $\can_{g'}$ is pointed, we obtain $\can_{g'}=z$.
\end{proof}

\begin{Lem}[{\cite[Proposition 3.2.5]{qin2017triangular}}]\label{lem:extend-Lambda}
Take any $k\in I_{\ufv}$ and denote $\sd'=\mu_k \sd$. If $g,h\in\MCone$ satisfy $g_k,h_k\geq 0$ or $g_k,h_k\leq 0$, then we have
\[
  \Lambda(g,h)=\Lambda'(g',h'),
\]
where $g'=\phi_{\sd',\sd}g$, $h'=\phi_{\sd',\sd}h$.
\end{Lem}
\begin{proof}
The case $g_k,h_k\leq 0$ was proved in \cite[Proposition 3.2.5]{qin2017triangular}. Notice that $g_k,h_k\geq 0$ if and only if $g'_k,h'_k\leq 0$. By swapping the roles of $\sd,\sd'$, we obtain the remaining case.
\end{proof}

Take any $k\in I_{\ufv}$. Denote $H_+=\{m\in \MCone\mid m_k\geq 0\} $ and $H_-=-H_+$. Let $T_\pm$ denote the action of $\phi_{\mu_k\sd,\sd}$ on $H_\pm$. 
\begin{Lem}
Denote $\mu_k \sd=\sd'$. The following holds for any $\varepsilon\in\{+,-\}$.
\begin{align}\label{eq:trop-negative}
   \phi_{\sd',\sd}m=T_{-\varepsilon}(m)-[\varepsilon m_k]_+ p^*_{\sd'}(e'_k).
\end{align}
\end{Lem}
\begin{proof}
The case $\varepsilon=-$ is verified in \cite[Lemma 3.3.2]{qin2019bases}. Let us deduce from it the remaining case. In terms of $\Z$-coordinates, we have $(T_\pm m)_i=m_i+m_k[\pm b_{ik}]_+$ when $i\neq k$ and $(T_\pm m)_k=-m_k$. It follows that $T_+(m)-T_-(m)=m_k\sum_{i}b_{ik}f'_i=-m_k p^*_{\sd'}(e'_k)$. The case $\varepsilon=-$ then implies the case $\varepsilon=+$.
\end{proof}

\subsection{Criteria for positive basis}

In the following, we give several criteria that show a positive pointed basis is compatibly pointed.

\begin{Lem}\label{lem:positive-adjacent-compatible}
Assume $\alg$ has an $\MCone(\sd)$-pointed basis $\base$ which contains the localized cluster monomials in $\sd$ and the cluster variables in $\sd[1]$. If it is positive, it is compatibly pointed at $\sd,\mu_k\sd$ for any $k\in I_{\ufv}$. 
\end{Lem}
\begin{proof}
  Denote $\sd'=\mu_k \sd$. For any $g\in\MCone(\sd)$, decompose the $g$-pointed element $\func(\sd)_g$ into the basis $\base$. We obtain a finite decomposition $\func(\sd)_g= \sum_{i=0}^{r}c_i \base_{g_i}$ for some $r\in\N$, $c_i\in \kk$. This is a $\prec_{\sd}$-unitriangular decomposition (see \cite[Lemma 3.1.10]{qin2017triangular}) and we can assume $g_0=g$, $c_0=1$, without loss of generality. Since $\base$ is positive and $\func(\sd)_g$ is a normalized ordered product of elements of $\base$ by our assumption, we have $c_i\in\kk_+$. Notice that the Laurent expansions of $\base_{g_i}$ in $\LP(\sd)$ are non-negative, see Lemma \ref{lem:pos-basis-LP}. So we have 
\[
  \Newt_{\sd}(\base_{g_i})\subset\Newt_{\sd}(\func(\sd)_g)
\]
Using Lemma \ref{lem:transport-newton-polytope-inclusion}, we obtain 
\[
  \Newt_{\sd'}(\base_{g_i})\subset\Newt_{\sd'}(\func(\sd)_g)
\]
By Lemma \ref{lem:func-adjacent-comaptible-deg}, $\func(\sd)_g$ is $g'$-pointed where $g'=\phi_{\sd',\sd}g$. 

We claim that any Laurent degree $m'$ of $\base_{g_i}$ in $\LP(\sd')$ is dominated by $g'$. In particular, this holds for $\base_g$. To prove this claim, observe that the Laurent expansions of all $\base_{g_j}$ in $\LP$ have Laurent degrees in $g+p^*_\sd\NCone_{\ufv}$. Applying the mutation rule, we deduce that the Laurent expansions of all $\base_{g_j}$ in $\LP'$ have degrees in $\psi_{\sd',\sd}g+p^*_{\sd'}\NCone_{\ufv}(\sd')$. Since $g'$ is such a Laurent degree, we obtain $m'\in g'+p^*_{\sd'}\NCone_{\ufv}(\sd')$. Since $\func(\sd)_{g}$ is $g'$-pointed, all points in $\Newt_{\sd'}(\func(\sd)_g)$ are contained in $g'+p^*_{\sd'}(\NCone^\oplus)_\R$. We deduce that $m'\in g'+p^*_{\sd'}\NCone(\sd')^\oplus$.

The $g$-pointed element $\base_g$ has a unique (possibly infinite) $\prec_\sd$-decomposition into the $\MCone(\sd)$-pointed set $\func$ in $\hLP(\sd)$, such that the decomposition coefficient $\alpha(\func_g)$ of $\func_g$ is $1$. Since $\func$ is compatibly pointed at $\sd,\sd'$ (Lemma \ref{lem:func-adjacent-comaptible-deg}), $\base_g$ has a unique $\prec_{\sd'}$-decomposition into the $\MCone(\sd')$-pointed set $\func$ in $\hLP(\sd')$, where the decomposition coefficient $\alpha'(\func_g)$ of $\func_g$ is unchanged by Proposition \ref{prop:decomp-coeff-unchange}. 

Now we have seen that, in $\hLP(\sd')$, each $\prec_{\sd'}$-maximal Laurent degree of $\base_g$ is dominated by $g'$, and the $g'$-pointed element $\func_{g}$ appears in the $\prec_{\sd'}$-decomposition of $\base_g$ with decomposition coefficient $1$. Then $g'$ must be the unique maximal Laurent degree of $\base_g$ and $\base_g$ is $g'$-pointed. 
\end{proof}

\begin{Thm}\label{thm:chain-positive-pointed}
Assume that $\base$ is a positive basis of $\alg$, and it is $\MCone(\sd[d])$-pointed for any $d\in\Z$. Then it is compatibly pointed. 
\end{Thm}
\begin{proof}
Since $\base$ is pointed in $\sd[d-1]$ for all $d\in\Z$, it is also copointed in $\sd[d]$ for all $d\in\Z$. Thus $\base$ contains all localized cluster monomials in $\sd[d]$ by Lemma \ref{lem:bipointed-initial-cm}, $\forall d$. Now Lemma \ref{lem:positive-adjacent-compatible} implies that it is compatibly pointed at $\sd[d]$, $\mu_{\sigma^d k}(\sd[d])$ for any $k\in I_{\ufv}$. Note that $\mu_{\sigma^d k}(\sd[d])=(\mu_k\sd)[d]$. Iterate mutations and repeat this process from $\sd[d]$ for $d\in\Z$, we obtain that $\base$ is compatibly pointed on all seeds.
\end{proof}

Theorem \ref{thm:chain-positive-pointed} also implies the following statement.
\begin{Thm}\label{thm:DT-positive-pointed}
Let $\DT$ denote the canonical DT twist automorphism. Assume that $\base$ is a positive $\MCone(\sd)$-pointed basis of $\alg$ such that $\DT(\base)=\base$. Then it is compatibly pointed. 
\end{Thm}
\begin{proof}
For all $d\in\Z$, applying $\DT^d$ to $\base$, we deduce that $\base=\DT^d(\base)$ is a pointed basis in $\LP(\sd[d])$. Then it is compatibly pointed by Theorem \ref{thm:chain-positive-pointed}.
\end{proof}

Now assume $\sd$ is injective-reachable, which implies $|\Iufv|<\infty$. Choose any mutation sequence $\Sigma$ from $\sd$ to $\sd[1]$ in $\Delta^+$. Recall that we have constructed the subset of $G_\Sigma(\Z)$ of $\Delta^+$ that contains $\sd[d]$ for $d\in\Z$. 

\begin{Thm}\label{thm:chain-admissible}
Assume that $\base$ is a positive $\MCone(\sd)$-pointed basis of $\alg$ such that the localized cluster monomials in all $\sd'\in G_\Sigma(\Z)$ are contained in $\base$. Then it is compatibly pointed.
\end{Thm}
\begin{proof}
Starting from $\sd$, we claim that $\base$ is compatibly pointed for all seeds $\sd'$ along any path starting from $\sd$ inside $G_\Sigma(\Z)$.

To see this, take any seed $\sd'\in G_\Sigma(\Z)$ in the path. Assume we already know that $\base$ is $\MCone(\sd')$-pointed in $\LP(\sd')$. Since $\sd',\sd'[1]\in G_\Sigma(\Z)$ by our choice, $\base$ contains the localized cluster monomials in $\sd'$ and $\sd'[1]$. Therefore, by Lemma \ref{lem:positive-adjacent-compatible}, $\base$ is compatibly pointed at $\sd',\mu_k\sd'$ for any $k\in I_{\ufv}$. Repeating this process along the chosen path starting from $\sd$, we verify the above claim.  

In particular, $\base$ is compatibly pointed on $\sd[d]$ for all $d\in\Z$. It is compatibly pointed in every seed by Theorem \ref{thm:chain-positive-pointed}.
\end{proof}

If $\base$ is a compatibly pointed positive basis, it must satisfy the conditions in Theorem \ref{thm:chain-positive-pointed} and Theorem \ref{thm:chain-admissible}.

\subsection{Criteria for triangular basis}

In this subsection, we work with the quantum case $\kk=\Z[q^{\pm\Hf}]$ where $q^\Hf$ is a formal parameter.

\begin{Lem}\label{lem:weak-triangular-upgrade}
Let $\can$ be the weakly triangular topological basis of $\hLP(\sd)$. Then $\can$ is triangular at $\sd$ if the decomposition of $x_k*\hInj_k$ is $(\prec_\sd,\mm)$-unitriangular in $\can$ for all $k\in I_{\ufv}$.
\end{Lem}
\begin{proof}
We need to show that $z=\func_{d_x;d_I}:=[x^{d_x}*\hInj^{d_I}]$ is $(\prec_\sd,\mm)$-unitriangular to $\can$, for any $d_x\in \N^{I_{\ufv}}\oplus \Z^{(I_{\fv})},d_I \in \N^{I_{\ufv}}$.

If $z$ is reduced, i.e., $(d_x)_k(d_I)_k=0$ for all $k\in I_{\ufv}$, $z$ coincides with $\func_{d_x-d_I}$ and thus is $(\prec_\sd,\mm)$-unitriangular to $\can$ by definition. Now assume $(d_x)_k,(d_I)_k>0$ for some $k\in I_{\ufv}$. Rewrite $z=[x^{d_x-f_k}*(x_k*\hInj_k)*\hInj^{d_I-f_k}]=q^\alpha x^{d_x-f_k}*(x_k*\hInj_k)*\hInj^{d_I-f_k}$. By assumption, $x_k*\hInj_k$ is $(\prec_\sd,\mm)$-unitriangular to $\can$, thus it is $(\prec_\sd,\mm)$-unitriangular to $\func$. Expand the non-reduced pair $x_k*\hInj_k=1+\sum_{h\prec_{\sd}0}c'_h\func_h$ with $c'_h\in\mm$. So we have the following expansion of $z$: 
\begin{equation}
  \label{eq:expand-process}
  \begin{aligned}
    \func_{d_x,d_I}&=\func_{d_x-d_I} &&\text{if $\func_{d_x,d_I}$ is reduced}\\
   \func_{d_x,d_I}&=q^{\alpha}x^{d_x-f_k}*\hInj^{d_I-f_k}+\sum_{h}q^\alpha c'_h x^{d_x-f_k}*\func_h*\hInj^{d_I-f_k}&&\text{if $\func_{d_x,d_I}$ is not reduced}\\
   &=[x^{d_x-f_k}*\hInj^{d_I-f_k}]+\sum_{h}c_h [x^{d_x-f_k+[h]_+}*\hInj^{d_I-f_k+[-h]_+}]\\
   &=\func_{d_x-f_k;d_I-f_k}+\sum_{h}c_h \func_{d_x-f_k+[h]_+;d_I-f_k+[-h]_+},
  \end{aligned}
\end{equation}
where we further have $c_h\in\mm$ by calculating the normalization factor, see \cite[Lemma 6.2.3]{qin2017triangular}. Notice that non-leading term in the expansion has degree $d_x-d_I+p^*(n)$ for $|n|\geq 1$, where we denote $|n|:=\sum_{k\in\Iufv}n_k$.

Repeat expanding non-reduced pairs $x_i*\hInj_i$ for $i\in I_{\ufv}$ in each ordered product appearing as in \eqref{eq:expand-process}. A priori, this process does not necessarily stop because we could always create non-reduced pairs by introducing lower terms $\func_h$ in each expansion. Nevertheless, the leading terms of the expansions will be reduced after finitely many steps. For any bound $N\in\N$, when $r$ is large enough, after repeating the expansion \eqref{eq:expand-process} for $r$-times on each normalized ordered product appearing, we will arrive at an expansion
\[
   z=\func_{d_x-d_I}+\sum_{n>0,\ 1\leq |n|\leq N} c_n \func_{d_x-d_I+p^*(n)}+\sum_{d'_x-d'_I= d_x-d_I+p^*(n), n> 0, |n|>N} c_{d'_x,d'_I} [x^{d'_x}*\hInj^{d'_I}],\ c_n,c_{d'_x,d'_I}\in\mm.
\]
Denote the last sum by $z'$. Substitute each term on the right by their $\prec_\sd$-decomposition in $\can$. Since the decomposition of $\func_m$ for $m\in\MCone$ is $(\prec_\sd,\mm)$-unitriangular, we obtain a $\prec_\sd$-unitriangular decomposition:
\begin{align}
    z=\can_{d_x-d_I}+\sum_{n>0,|n|\leq N} b_n \can_{d_x-d_I+p^*(n)} +\sum_{n>0,|n|> N} b'_n \can_{d_x-d_I+p^*(n)},\ b_n\in\mm,\ b'_n\in\kk   \label{eq:decompose-z-long}
\end{align}
Recall that the $\prec_\sd$-unitriangular decomposition of $z$ into $\can$ is unique. As $N$ tends to infinity, we see that all non-leading decomposition coefficients belong to $\mm$.
\end{proof}

\begin{Lem}\label{lem:cv-cm-updagrade}
Assume that $\can$ is a triangular topological basis of $\hLP(\sd)$ at $\sd$. Choose any $k\in I_{\ufv}$ and denote $\sd'=\mu_k \sd$. Take $z$ to be $x_k(\sd')$ or $\Inj_k(\sd')$. If $z\in \can$, then $z^d\in \can$ for any $d\in \N$. 
\end{Lem}
\begin{proof}
We prove the claim by induction on $d\in\N$. The case $d=1$ is known. Assume we already have $z^d\in \can$. Denote $g=\deg^\sd z$. It suffices to prove that $z^{d+1}$ is $(\prec_\sd,\mm)$-unitriangular to $\func$. If this is shown, $z^{d+1}$ is $(\prec_\sd,\mm)$-unitriangular to $\can$. Then $z^{d+1}=\can_{(d+1)g}$ since it is bar-invariant.

Start with the $(\prec_\sd,\mm)$-unitriangular decomposition of $z^d=\can_{dg}$ in $\func:=\func(\sd)$:
\begin{align}
    z^d&=\sum_{h\preceq_{\sd}dg} c_{h} \func_h, \label{eq:cm-decompose}
\end{align}
where $c_{dg}=1$, $c_h\in\mm$ for $h\prec_{\sd} dg$. Denote $g':=\phi_{\sd',\sd}(g)$ and $h':=\phi_{\sd',\sd}(h)$. Since $\func$ is compatibly pointed at $\sd,\sd'$, this is also a $\prec_{\sd'}$-decomposition of $z^d$ in $\hLP(\sd')$ by Proposition \ref{prop:decomp-coeff-unchange}. Since $z^d$ is pointed at degree $dg'$ in $\hLP(\sd')$ and $c_h\in \mm$ when $h\neq dg$, we deduce that $\deg^{\sd'}(\func_{dg})=dg'$. Therefore, $h'\preceq_{\sd'}dg'$. So we have $h'=dg'+p^*_{\sd'}(n'(h))$ for $n'(h)\in \N^{(\Iufv)}$. 

(i) Consider the case $z=x'_k$. Denote $x_k*x_k'=q^\beta b + q^\alpha a$, where $a,b$ are cluster monomials in $\sd$ with $\deg^\sd(b)=\deg (x_k*x_k')$. Then we know $g=-f_k+\deg b$, $\beta=\Hf\Lambda(f_k,\deg b)=\Hf\Lambda(f_k,g)$, $\alpha=\Hf\Lambda(f_k,\deg a)$, $\alpha=\beta-\Hf\diag_k$. 

Since $g_k\leq 0$, $T_-g=g'=f'_k$. Using \eqref{eq:trop-negative} and Lemma \ref{lem:extend-Lambda}, we obtain $\Lambda'(g',h')=\Lambda'(T_{-} g, T_{-} h)+\Lambda'(f'_k,-[h_k]_+ p^*(e'_k)) = \Lambda(g,h)+[h_k]_+\diag_k$. Therefore, we obtain
\begin{align}
   \Lambda(g,h)+[h_k]_+ \diag_k=\Lambda'(g',h')=-n'(h)_k\diag_k\leq 0.  \label{eq:neg-power}
\end{align}

Left multiplying $z$ to \eqref{eq:cm-decompose}, we obtain
\[
  z^{d+1}=\sum_{h\preceq_{\sd}dg} c_h z*\func_h.
\]
Notice that $z*\func_h=q^{\Hf\Lambda(g,h)}[z*\func_h]$.

For each term $\func_{h}$ appearing, we compute the multiplication $z*\func_h$, similar to \cite[Proof of claim (ii) in Proposition 6.6.3]{qin2017triangular}.
\begin{itemize}
  \item If $h_k\leq 0$, then $x_k:=x_k(\sd)$ is not a factor of $\func_h$. So $[z*\func_h]=[x^{[h]_+}*z*\hInj^{[-h]_+}]$ is $(\prec_\sd,\mm)$-unitriangular to $\can$ by the substitution lemma (\cite[Lemma 6.2.4]{qin2017triangular}).
  \item If $h_k>0$, we have the following  
  \[
    \begin{aligned}
      z*\func_h&=q^{\Hf\Lambda(g,h)}[z*x^{[h]_+}*\hInj^{[-h]_+}]\\
      &=q^{\Hf\Lambda(g,h)}[x^{[h]_+-h_k\cdot f_k}*(z*x_k)*x_k^{h_k-1}*\hInj^{[-h]_+}].
    \end{aligned}
  \] 
  Taking the expansion $z*x_k=q^{-\beta}b+q^{-\alpha}a$, where $\deg b=\deg (z*x_k)$, $\deg a=\deg b+p^*(e_k)$, $\Lambda(p^*(e_k),(h_k-1)f_k)=(h_k-1)\diag_k$, $\alpha=\beta-\Hf\diag_k$, we obtain
  \[
  \begin{aligned}
     z*\func_h=&q^{\Hf\Lambda(g,h)}[x^{[h]_+-h_k\cdot f_k}*b*x_k^{h_k-1}*\hInj^{[-h]_+}]\\
    &+q^{\Hf\Lambda(g,h)}q^{\Hf\diag_k}q^{\Hf(h_k-1)\diag_k }[x^{[h]_+-h_k\cdot f_k}*a*x_k^{h_k-1}*\hInj^{[-h]_+}]. 
  \end{aligned}
  \]
\end{itemize} 
The two normalized products are $(\prec_\sd,\mm)$-unitriangular to $\can$ by the triangularity of $\can$. Using \eqref{eq:neg-power}, we have $\Lambda(g,h),\Lambda(g,h)+h_k\diag_k\leq 0$.  We conclude that $z^{d+1}$ is $(\prec_\sd,\mm)$-unitriangular to $\can$ as desired.

(ii) Consider the case $z=\Inj_k'$, then we have $g'=-f'_k+p'$ for some $p'\in \MCone(\sd')_{\fv}$. Correspondingly, $g=\phi_{\sd,\sd'}g'=\deg^\sd z=f_k-\sum_{i}[b_{ik}]_+f_i+p$ for some $p\in\MCone(\sd)_{\fv}$. Take the $k$-th exchange relation $\Inj_k*\Inj_k'=q^\beta b+q^\alpha a$, where $a,b$ are cluster monomials in $\sd[1]$, $b=a\cdot (y_{\sigma k}(\sd[1]))^{-1}$, $\alpha=\beta-\Hf\diag_k$. Since $\deg^{\sd}(y_{\sigma k}(\sd[1]))=-\deg^\sd(y_k(\sd))$, at the seed $\sd$, we have $\deg b=\deg a+\deg y_k $. Consequently, $\deg a=\deg (\Inj_k*\Inj_k')$.

Since $g_k\geq 0$, we have $T_+g=g'=-f'_k+p'$. Using \eqref{eq:trop-negative} and Lemma \ref{lem:extend-Lambda}, we obtain $\Lambda'(h',g')=\Lambda'(T_+h,T_+ g)+\Lambda'(-[-h_k]_+ p^*(e'_k),g')=\Lambda(h,g)+[-h_k]_+\diag_k$. Therefore, we obtain
\begin{align}
   \Lambda(h,g)+[-h_k]_+ \diag_k=\Lambda'(h',g')=-n'(h)_k\diag_k\leq 0.  \label{eq:neg-power-inj}
\end{align}

Right multiplying $z$ to \eqref{eq:cm-decompose}, we obtain
\[
  z^{d+1}=\sum_{h\preceq_{\sd}dg} c_h \func_h *z.
\]
Notice that $\func_h*z=q^{\Hf\Lambda(h,g)}[\func_h*z]$. Again, we compute the factors $\func_h*z$ as before:
\begin{itemize}
  \item If $h_k\geq 0$, $\func_h$ does not include $\Inj_k$. So $\func_h*z$ has a decomposition into $\func$ with leading coefficient $q^{\Hf\Lambda(h,g)}$ and other coefficients in $q^{\Hf\Lambda(h,g)}\mm$.
  \item If $h_k<0$, we expand $\Inj_k*\Inj_k'$ in $\func_h*z$ analogously to the computation in (i). Then we obtain a decomposition of $\func_h*z$ into two normalized products $U,V$, which are $(\prec_\sd,\mm)$-unitriangular to $\can$, with decomposition coefficients $q^{\Hf\Lambda(h,g)}$, $q^{\Hf\Lambda(h,g)+\Hf[-h_k]_+\diag_k}$, respectively.
\end{itemize} 
By \eqref{eq:neg-power-inj}, we have $\Lambda(h,g)+[-h_k]_+\diag_k\leq 0$. We conclude that $z^{d+1}$ is $(\prec_\sd,\mm)$-unitriangular to $\can$ as desired.
\end{proof}

\begin{Thm}\label{thm:two-seeds-triangular}
Assume that $\can$ is the triangular basis of $\alg$ at $\sd$, such that it is also weakly triangular at $\sd[1]$ or at $\sd[-1]$, then $\can$ is the common triangular basis.
\end{Thm}
\begin{proof}
Recall that weak triangular basis at any seed $\tsd$ is unique if it exists, denoted $\can(\tsd)$. Since $\can(\sd)$ is triangular, by similarity, $\can(\sd[d])$ exists and is the triangular basis at $\sd[d]$, $\forall d\in\Z$. 

Now assume $\can(\sd)$ is also weakly triangular at $\sd[\varepsilon]$, $\varepsilon\in\{\pm 1\}$, i.e., for a mutation sequence $\seq$ from $\sd$ to $\sd[\varepsilon]$, we have $\seq^*\can(\sd[\varepsilon])=\can(\sd)$. By similarity of seeds, we deduce that, for the corresponding sequence $\seq[d]$ from $\sd[d]$ to $\sd[\varepsilon+d]$, we still have $\seq[d]^*\can(\sd[d+\varepsilon])=\can(\sd[d])$. Omitting the mutation isomorphism symbols, we obtain $\can(\sd)=\can(\sd[d])$ for all $d\in\Z$.

Notice that $\can(\sd[d])$ is copointed at $\sd[d]$, since it is pointed at $\sd[d-1]$, see Proposition \ref{prop:swap-deg-codeg}. Lemma \ref{lem:pointed-admissible} then implies that it contains the cluster monomials $x_k(\mu_k \sd)^d$, $\Inj_k(\mu_k \sd)^d$, for any $k\in I_{\ufv}$. Then it is compatibly pointed triangular basis at $\sd[d],(\mu_k\sd)[d]$, see \cite[Proposition 6.4.3]{qin2020dual}. Recursively applying this argument for seeds on $\Delta^+$, we obtain the desired statement. 
\end{proof}

\begin{Cor}\label{cor:bipointed-triangular}
Assume that $\can$ is the triangular basis of $\alg$ such that it contains all cluster monomials of $\sd[-1]$, and it is also the codegree triangular basis at $\sd$. Then $\can$ is the common triangular basis.
\end{Cor}
\begin{proof}
By \cite[Proposition 4.8]{qin2020analog}, $\can$ is the triangular basis at $\sd[-1]$. Then the claim follows from Theorem \ref{thm:two-seeds-triangular}.
\end{proof}

Let $\DT$ denote the canonical DT twist automorphism.
\begin{Thm}\label{thm:DT-triangular}
Assume that $\can$ is the triangular basis of $\alg$ and it satisfies $\DT(\can)=\can$. Then $\can$ is the common triangular basis.
\end{Thm}
\begin{proof}
Recall that $\DT$ takes the form $ \seq^*\circ \var$, where $\seq$ is a mutation sequence from $\sd$ to $\sd[1]$, and $\var$ a variation map from $\LP(\sd)$ to $\LP(\sd[1])$. By the similarity of seeds, we know $\var(\can)$ is the triangular basis of $\alg(\sd[1])$ at $\sd[1]$, see \cite{qin2017triangular}. It is identified with $\can$ under the isomorphism $\seq^*:\alg(\sd[1])\simeq \alg(\sd)$. So $\can$ is triangular in both $\sd$ and $\sd[1]$. The desired statement then follows from Theorem \ref{thm:two-seeds-triangular}. 
\end{proof}

Now assume $\sd$ is injective-reachable, which implies $|\Iufv|<\infty$. Choose any mutation sequence $\Sigma$ from $\sd$ to $\sd[1]$ in $\Delta^+$. Recall that we have constructed a subset $G_\Sigma[-1,1]$ of $\Delta^+$ that contains $\sd,\sd[-1],\sd[1]$. Using Lemma \ref{lem:cv-cm-updagrade}, we obtain the following mild improvement of the criteria in \cite[Theorem 6.9]{qin2025introduction} (a variant of \cite[Theorem 6.5.4]{qin2020dual}), replacing cluster monomials by cluster variables.
\begin{Thm}\label{thm:admissible-extend}
Assume $\can$ is the triangular basis of $\alg$ at $\sd$. If it contains all cluster variables of seeds in $G_{\Sigma}[-1,1]$, then it is the common triangular basis. 
\end{Thm}
\begin{proof}
Follow the path from $\sd$ to $\sd[-1]$ in $G_{\Sigma}[-1,0]$. Repeatedly applying Lemma \ref{lem:cv-cm-updagrade} for the seeds appearing along the path, we see that $\can$ contains the cluster monomials of $\tsd$ and $\tsd[1]$ for $\tsd$ appearing along the path and is thus the compatibly pointed triangular basis along the path, see \cite[Proposition 6.4.3]{qin2020dual}. The desired statement then follows, for example, by using \cite[Theorem 6.9]{qin2025introduction}.
\end{proof}

\section{Monoidal categorifications}\label{sec:monoidal}
\subsection{Monoidal categories and nonsplitness}

We follow the convention in \cite{qin2023analogs}. Let $\F$ be a field and $\cT$ be a $\F$-linear finite length monoidal abelian category as in \cite[Section A.1]{kang2018symmetric}. It is endowed with a biexact bifunctor $(\ )\otimes(\ )$ called the tensor functor, such that its Grothendieck ring $K_0(\cT)$ is unital and associative. For $V\in\cT$, let $[V]$ denote its isoclass in $\cT$. The multiplication $*$ in $K_0(\cT)$ is induced from $\otimes$ such that $[V]*[W]:=[V\otimes W]=\sum c_{VW}^S[S]$ for simple objects $S$, where $c_{VW}^S\in\N$. 

Let there be given an exact autoequivalence functor $\bq$ on $\cT$ such that $\bq (V\otimes W)\simeq (\bq V)\otimes W\simeq V\otimes (\bq W)$. When we work with the classical case, take $\bq$ to be the identity functor. If $V\simeq \bq^d W$ for some $d\in\Z$, we say that they are in the same $\bq$-orbit and denote $V\sim W$. Otherwise, we denote $V\nsim W$.

Simple objects will be called simples and their isomorphism classes will be called simple classes for simplicity.

We will suppress the canonical associator isomorphism and use $A\otimes B\otimes C$ to denote $(A\otimes B)\otimes C$, $A\otimes (B\otimes C)$. For convenience, we might omit the symbol $\otimes$ and write it as $ABC$.   

\begin{Lem}\label{lem:nonsplit-seq}
 Let $S,S',E,F$ be simples in $\cT$. We assume $SS'$ and $S'S$ have length $2$, such that each of them has a composition factor in the $\bq$-orbit of $E$ and one in $\bq$-orbit of $F$. For $Z\in\{S,S'\}$, assume $ZE,EZ,ZF,FZ$ are simple, $ZE\sim EZ$, $ZF\sim FZ$, $ZE\nsim ZF$, and $EF\neq 0$ or $FE\neq 0$.
 
 Then $SS'$ and $S'S$ do not have nonzero subobjects in the same $\bq$-orbit. In particular, swapping $E,F$ if necessary, we have two nonsplit short-exact sequences
\begin{equation}
  \label{eq:exchange-ses}
  \begin{aligned}
     0\rightarrow E_1\xrightarrow{f} &S  S'\xrightarrow{g}F_1\rightarrow 0,   \\
     0\rightarrow F_2\xrightarrow{} &S'  S\xrightarrow{}E_2\rightarrow 0,   \\
  \end{aligned}
\end{equation}
where $E_1, E_2\sim E$ and $F_1, F_2\sim F$.
\end{Lem}

\begin{proof}
Since $ZE\nsim ZF$, we have $E\nsim F$. Assume $SS'$ and $S'S$ have nonzero subobjects in the same $\bq$-orbit. Then they have nonzero simple subobjects in the same $\bq$-orbit. Swapping $E,F$ if necessary, we can assume these simple subobjects are in the $\bq$-orbit of $E$. Then we have 
\[
  \begin{aligned}
     0\rightarrow E_1\xrightarrow{f} &S  S'\xrightarrow{g}F_1\rightarrow 0,   \\
       0\rightarrow E_2\xrightarrow{f'}& S'  S\xrightarrow{g'}F_2\rightarrow 0,
  \end{aligned}
\]
where $E_1, E_2\sim E$ and $F_1, F_2\sim F$. In the following, we deduce a contradiction by using the biexactness of $\otimes$. 

  Since $(\ )\otimes S,S\otimes(\ )$ are exact, we obtain short exact sequences
\[
  \begin{aligned}
  0\rightarrow  E_1S \xrightarrow{f\otimes \id_S} &S S' S\xrightarrow{g\otimes \id_S}F_1 S\rightarrow 0,\\
     0\rightarrow S E_2\xrightarrow{\id_S\otimes f'} &S S' S\xrightarrow{\id_S\otimes g'}S F_2\rightarrow 0.
  \end{aligned}
\]
$S S' S$ has two composition factors, which are isomorphic to $ E_1 S,F_1 S$ by the first sequence and isomorphic to $S E_2$ and $S F_2$ by the second sequence. Comparing the $\bq$-orbits of these factors, we deduce isomorphisms $F_1 S\simeq S  F_2$ and $ E_1 S\simeq S E_2$. We claim 
\begin{align}
   (f\otimes \id_S)( E_1 S)&=(\id_S\otimes f')(S E_2).   \label{eq:embed-left}
\end{align}
To see this, consider the restriction of the quotient map $\id_S\otimes g'$ on $(f\otimes \id_S)( E_1 S)$. The restriction gives a homomorphism between non-isomorphic simple modules, and thus must be zero. So $(f\otimes \id_S)( E_1 S)\subseteq \ker (\id_S\otimes g')=(\id_S\otimes f')(S E_2)$, thus $(f\otimes \id_S)( E_1 S)=(\id_S\otimes f')(S E_2)$.

Similarly, consider the short exact sequences:
\[
  \begin{aligned}
  0\rightarrow S' E_1\xrightarrow{\id_{S'}\otimes f} &S' S S'\xrightarrow{\id_{S'}\otimes g}S'  F_1\rightarrow 0,\\
     0\rightarrow  E_2 S'\xrightarrow{f'\otimes \id_{S'}} &S' S S'\xrightarrow{g'\otimes \id_{S'}}F_2 S'\rightarrow 0.
  \end{aligned}
\]
Repeating the above argument by analyzing the $\bq$-orbits and the composition factors of $S' S S'$, we deduce $F_2 S'\simeq S' F_1$, $ E_2 S'\simeq S'  E_1$, and 
\begin{align}
    (\id_{S'}\otimes f)(S'  E_1)&=(f'\otimes \id_{S'})( E_2 S'). \label{eq:embed-right}
\end{align}

Compare various embeddings of $E_i$ in $S S' S S'$. We obtain
$(f\otimes \id_S\otimes \id_{S'})( E_1 S S')=(\id_S\otimes f'\otimes \id_{S'})(S E_2 S')=(\id_S\otimes \id_{S'}\otimes f)(S S' E_1)$ in $S S' S S'$.

(i) If $E F\neq 0$, consider the map $(\id_S\otimes \id_{S'}\otimes g):S S' S S'\rightarrow S S' F_1$. Its kernel is $(\id_S\otimes \id_{S'}\otimes f)(S S' E_1)=(f\otimes \id_S\otimes \id_{S'})( E_1 S S')$. Therefore, the composition $(\id_S\otimes \id_{S'}\otimes g)(f\otimes \id_S\otimes \id_{S'}): E_1 S S' \rightarrow S S' F_1$ vanishes. By the bifunctoriality of $\otimes$, this composition can be rewritten as $(f\otimes \id_{F_1})(\id_{E_1}\otimes g)$. Notice that $(\id_{E_1}\otimes g)$ is surjective, $(f\otimes \id_{F_1})$ is injective, and it factors through $E_1 F_1\neq 0$. So it is nonzero. This is a contradiction.

(ii) If $F_1 E_1\neq 0$, consider the map $(g\otimes \id_S\otimes \id_{S'}):S S' S S'\rightarrow F_1 S S'$. Its kernel is $(f\otimes \id_S\otimes \id_{S'})( E_1 S S')=(\id_S\otimes \id_{S'}\otimes f)(S S' E_1)$. Therefore, the composition $(g\otimes \id_S\otimes \id_{S'})(\id_S\otimes \id_{S'}\otimes  f): S S' E_1\rightarrow F_1 S  S'$ vanishes. By the bifunctoriality of $\otimes$, this composition can be rewritten as $(\id_{F_1}\otimes f)(g\otimes \id_{E_1})$. Notice that $g\otimes \id_{E_1}$ is surjective, $\id_{F_1}\otimes f$ is injective, and it factors through $F_1 E_1\neq 0$. So it is nonzero. This is a contradiction.

Finally, swapping $E,F$ if necessary, we obtain the short exact sequences in \eqref{eq:exchange-ses}. These sequences cannot split, for otherwise that would lead to nonzero subobjects of $SS'$, $S'S$ in the same $\bq$-orbit.
\end{proof}

\subsection{Deformed Grothendieck ring, rigidity, and cluster structures}
\subsubsection*{Deformed Grothendieck ring}
Let us consider cluster algebras associated with $\cT$. When we work in the classical case $\kk=\Z$, we assume $K(\cT):=K_0(\cT)$ is commutative, and its multiplicative identity is $[\unit]$, where $\unit$ denotes the unit object. When we work in the quantum case $\kk=\Z[q^{\pm\Hf}]$, we assume we work with one of the following cases.
\begin{enumerate}
  \item We have $\bq=Q\otimes(\ )$, where $Q$ is an invertible object of $\cT$ as in \cite[(6.2)(ii)(iii)]{Kang2018}, such that $\bq=Q\otimes(\ )$ acts freely on the isoclasses of simples. In this case, $\bq$ is an auto-equivalence, and $K_0(\cT)$ is a $\Z[q^\pm]$-module algebra such that $q^\pm[V]:=[\bq^\pm(V)]$. We define $K(\cT):=K_0(\cT)\otimes_{\Z[q^\pm]} \kk$.
  \item The $\kk$-module $K(\cT):=K_0(\cT)\otimes_\Z \Z[q^{\pm\Hf}]$ has a $q^\Hf$-twisted product such that $[V]*[W]=\sum c_{VW}^S(q^\Hf)[S]$, where $c_{VW}^S(q^\Hf)\in\N[q^{\pm\Hf}]$ has the classical limit $c_{VW}^S(1)=[V\otimes W:S]$. 
\end{enumerate}
We call the $\kk$-algebra $K(\cT)$ the (deformed) Grothendieck ring of $\cT$. We assume there is a anti-automorphic involution $\overline{(\ )}$ on $K(\cT)$ such that $\overline{q^\Hf}=q^{-\Hf}$ and $\overline{[S]}=q^{\alpha_S}[S]$ with $\alpha_S\in\Z$ for any simple $S$, called the bar-involution.

Let $\unit$ denote the unit object. We say $\cT$ is left rigid if, for any $V\in\cT$, there exists an object $V'$ and homomorphisms $\ev_V:V'\otimes V\rightarrow \unit$ and $\coev_V:\unit\rightarrow V\otimes V'$ and, moreover, we always have
\[
  (\id_V\otimes \ev_V )\circ( \coev_V\otimes \id_V)=\id_V,\   (\ev_V\otimes \id_{V'})\circ(\id_{V'}\otimes \coev_{V})=\id_{V'}.
\]
Right rigid is defined similarly. We say $\cT$ is rigid if it is both left rigid and right rigid. Notice that the left dual is unique up to isomorphism. Indeed, we can define the contravariant functor $\Dual$ on $\cT$ that sends $V$ to $V'$, called the left duality functor. 

If $\cT$ is rigid, we assume that there is an anti-automorphism $\dualTw$ on $K(\cT)$,  such that its action is realized by $\Dual$:
\begin{align}\label{eq:right-dual-twist}
   \dualTw(q^\alpha[V])&=q^{-\alpha}[\Dual(V)],\ \forall V\in \cT,\ \alpha\in\Hf\Z.   
\end{align}
where we understand $q^\alpha=1$ in \eqref{eq:right-dual-twist} for the classical case. 

Notice that when we are in Case (1) above, the $q$-action is induced from $Q\otimes(\ )$ by the invertible object. By standard arguments, we have $\Dual(Q)\simeq Q^{-1}$. By defining the $\Z$-linear map $\dualTw([V]):=[\Dual(V)]$, we obtain an anti-automorphism $\dualTw$ satisfying \eqref{eq:right-dual-twist}. When we are in Case (2), the $q^\Hf$-deformation on $K_0(\cT)$ is too arbitrary, so the condition \eqref{eq:right-dual-twist} is needed when $\dualTw$ is constructed.

\subsubsection*{Categorifications}
Let there be a cluster algebra $\alg(\sd)$ with a chosen seed $\sd$. Let $\kk[\CV(\sd)]$ denote the subalgebra of $\alg(\sd)$ generated by the cluster variables in $\CV(\sd)$. We assume that $\cT$ categorifies the cluster monomials of $\sd$ in the following sense:
\begin{enumerate}
\item There is an injective algebra homomorphism $\kappa:\kk[\CV(\sd)]\hookrightarrow K(\cT)$.
\item For any cluster monomial $z$ of $\sd$, we have $\kappa(z)\sim [Z]$ for some simple $Z$. Notice that the $\bq$-orbit of $Z$ is uniquely determined. We say $Z$ categorifies $z$ in this case, denote the cluster monomial in a lowercase letter and the object in the corresponding uppercase letter.
\item Let $X_i$ denote simples that categorify the cluster variables $x_i$ in $\sd$, $i\in I$. We assume that $[X_j]$ for $j\in \Ifv$ have no zero-divisors in $K(\cT)$; moreover, for each simple $S$, $X_j\otimes S,S\otimes X_j$ remain simple, and $X_j\otimes S \sim S\otimes X_j$.
\end{enumerate}
We call $X_j$, $j\in \Ifv$, frozen simples. Under our assumption, we can construct the localization $K(\cT)[[X_j]^{-1}]_{j\in \Ifv}$. We have the following elementary result.

\begin{Lem}\label{lem:frozen-class-inverse}
Assume $\cT$ is rigid such that \eqref{eq:right-dual-twist} is satisfied, and the unit object $\unit$ is simple. For any $j\in \Ifv$, we have $[\Dual(X_j)]=[X_j]^{-1}$ in $K(\cT)$.
\end{Lem}
\begin{proof}
Under our assumption, $X_j\otimes \Dual(X_j)$ and $\Dual(X_j)\otimes X_j$ are simple. Since we have nonzero evaluation map and coevaluation maps, we obtain $\unit\simeq X_j \otimes\Dual(X_j)$ and $\Dual(X_j)\otimes X_j\simeq \unit$. Therefore, in the quantum Grothendieck ring $K(\cT)$ endowed with the twisted product, we have $[X_j]*[\Dual(X_j)]=q^\alpha$ and $[\Dual(X_j)]*[X_j]=q^\beta$ for some $\alpha,\beta\in\Hf\Z$. We further obtain that $X_j$ is the left dual of $\Dual(X_j)$. Consequently, $\Dual^2(X_j)\simeq X_j$. Applying the anti-automorphism $\dualTw$ in \eqref{eq:right-dual-twist} associated with $\Dual$ to  $[X_j]*[\Dual(X_j)]=q^\alpha$, we obtain $q^{-\alpha}=[\Dual^2(X_j)]*[\Dual(X_j)]=[X_j]*[\Dual(X_j)]$. Therefore, $\alpha=0$. $\beta=0$ is proved similarly.
\end{proof}

For $\alg=\clAlg,\bClAlg,\upClAlg,\bUpClAlg$, we say $\cT$ categorifies $\alg$ if the following holds. 
\begin{enumerate}
  \item The inclusion $\kappa$ extends to a $\kk$-algebra isomorphism $\kappa:\alg\simeq K(\cT)$ that commutes with $\overline{(\ )}$.
  \item $\cT$ categorifies all cluster monomials.
\end{enumerate}

For $\alg=\clAlg$ or $\upClAlg$, we say $\cT$ categorifies $\alg$ after localization if the following holds. 
\begin{enumerate}
  \item The inclusion $\kappa$ extends to a $\kk$-algebra isomorphism $\kappa:\alg\simeq K(\cT)[[X_j]^{-1}]_{j\in \Ifv}$ that commutes with $\overline{(\ )}$.
  \item $\cT$ categorifies all cluster monomials.
\end{enumerate}

Let $\simp$ denote the set of simple objects of $\cT$. We construct the following subset of $K(\cT)$:
\begin{align}
   \SBase &:=\{q^{\beta_S} [S] \mid S\in\simp \},    \label{eq:self-dual-simple-basis}
\end{align}
where $\beta_S\in \Hf\Z$ is chosen such that $\overline{q^{\beta_S} [S]}=q^{\beta_S} [S]$. In the classical case, we understand $q^\Hf=1$ and choose $\beta_S=0$. Then $\SBase$ is a positive $\kk$-basis of $K(\cT)$. 

We construct a positive basis $\SBase'$ for $K(\cT)[[X_j]^{-1}]_{j\in \Ifv}$,
\[
  \SBase':=\{ q^{\gamma_{p,b}}*p*b \mid b\in \SBase,\ p\in\frGroup\}.
\] 
where $\gamma_{p,b}\in\Hf\Z$ are chosen so that the basis elements are bar-invariant.

\begin{Rem}[Localization at frozen simples]
When the frozen simples $X_j$ are non-invertible in $\cT$, where $j\in \Ifv$, under appropriate conditions, one can construct a localization $\cT'$ of $\cT$ at these objects, see \cite{kashiwara2019localizations}. Then we have $K(\cT')=K(\cT)[[X_j]^{-1}]_{j\in \Ifv}$, and $\SBase'$ is categorified by simple objects in $\cT'$.
\end{Rem}

\subsection{Criteria for categorifications}

Since we have assumed $p^*$ to be injective, a seed does not have isolated unfrozen vertices.
\begin{Thm}\label{thm:rigid-categorification}
Take $\alg=\clAlg,\upClAlg$ with a chosen initial seed $\sd$. Assume that $\cT$ categorifies the cluster monomials in $\sd$, and $\kappa$ extends to a $\kk$-algebra isomorphism $\kappa:\alg\simeq K(\cT)$ that commutes with $\overline{(\ )}$. Assume that $\cT$ is rigid, the positive basis $\kappa^{-1}(\SBase)$ is $\MCone(\sd)$-pointed at the initial seed $\sd$, and we have
\begin{equation}
  \label{eq:duality-functor-deg}
  \begin{aligned}
      (\kappa^{-1}\circ \dualTw\circ\kappa)(x_k)&= \hInj_k,  &&\forall k\in \Iufv.
  \end{aligned}
\end{equation}
Then $\kappa^{-1}(\SBase)$ is compatibly pointed at all seeds. Consequently, $\cT$ categorifies $\alg$, and all exchange relations correspond to nonsplit short exact sequences.
\end{Thm}
\begin{proof}
Consider the automorphism $\DT(\ ):=\overline{\kappa^{-1} \dualTw \kappa(\ )}$ on $\alg$. In the following, we identify $\alg$ and $K(\cT)$ and the bar-involutions on them via $\kappa$, and omit the symbol $\kappa$ for convenience. By Lemma \ref{lem:frozen-class-inverse}, we have $\DT(x_j)=x_j^{-1}$. Combined with \eqref{eq:duality-functor-deg}, we obtain that $\DT$ is the canonical DT twist automorphism on $\alg$. In particular, $\DT$ commutes with $\overline{(\ )}$.

For any $q^{\beta_S}[S]\in \SBase$, we have $\DT(q^{\beta_S}[S])=\dualTw(q^{\beta_S}[S])=q^{-\beta_S}[\Dual(S)]$, which must belong to $\SBase$ by its bar-invariance. So the positive $\kk$-basis $\SBase$ of $\alg$ is permuted by $\DT$.

Applying Theorem \ref{thm:DT-positive-pointed}, we see that $\SBase$ contains all cluster monomials up to powers of $q$. Since there are no isolated unfrozen vertices, Lemma \ref{lem:nonsplit-seq} implies any exchange relation $x_k*x'_k=e+f$ corresponds to two nonsplit short exact sequences with the head and socle interchanged up to $\bq$-shift.
\end{proof}

\subsection{Leading degrees}

Assume that the initial inclusion $\kappa:\kk[\CV(\sd)]\hookrightarrow K(\cT)$ extends to an inclusion $\kappa:\bClAlg\hookrightarrow K(\cT)$, such that $\cT$ categorifies the cluster monomials of all seeds.

Take any seed $\sd$ and choose $k\neq j\in I_{\ufv}$. For $k\in I_{\ufv}$, denote $x'_k=x_k(\mu_k \sd)$. The $k$-th exchange relation reads as $x_k*x'_k=q^{\alpha}e+q^{\beta}f$, for $\alpha,\beta\in\Hf\Z$ and cluster monomials $e,f$ in $\sd$. Let $X'_k$ be a simple object that categorifies $x'_k$. We use $\head(V)$ and $\socle(V)$ to denote the head and the socle of an object $V$, respectively. Then $\head(X_k\otimes X'_k)$ and $\socle(X_k\otimes X'_k)$ categorify cluster monomials $e,f$.

\begin{Def}
We say the $k$-th exchange relation in $\sd$ satisfies (H) (the head property) if $\deg^\sd(\kappa^{-1}[X_k\otimes X'_k])=\deg^\sd (\kappa^{-1}[\head(X_k\otimes X'_k)])$. Similarly, we say it satisfies (S) (the socle property) if $\deg^\sd (\kappa^{-1}[X_k\otimes X'_k])=\deg^\sd (\kappa^{-1}[\socle(X_k\otimes X'_k)])$.
\end{Def}

\begin{Prop}\label{prop:extend-head-property}
  Choose $k\neq j\in I_{\ufv}$ such that $b_{jk}\neq 0$ and denote $x''_j=x_j(\mu_j\mu_k\sd)$. Assume that the $j$-th exchange relation in $\sd$ satisfies (H) (resp. (S)). Then the $j$-th exchange relation in $\mu_k\sd$ satisfies (H) (resp. (S)).
\end{Prop}
\begin{proof}
  Denote $u=|b_{jk}|$, $w=|b_{kj}|$. We have the following exchange relations in the seed $\sd$, $\sd$, and $\mu_k\sd$, respectively:
\[
  \begin{aligned}
    x_k*x_k'&=x_j^{u}*a+b,\\
    x_j*x_j'&=x_k^{w}*c+d,\\
    x_j*x_j''&=(x_k')^{w}*e+f.
  \end{aligned}
\]
where $a,b,c,d,e,f$ are cluster monomials in the variables $x_i$ for $i\neq k,j$, up to powers of $q$, such that $a,b$ are coprime (i.e., they do not share cluster variables), $c,d$ are coprime, and $e,f$ are coprime. 

Following \cite[(4.7)]{BerensteinZelevinsky2012}, we interpret the $2$-step mutated cluster variables $x''_j$ by the following:
\begin{align}\label{eq:2-step-decomp}
  (x'_k)^{w}*x'_j=q^\beta x''_j*g+\sum_{1\leq t\leq w} q_t h_t,
\end{align}
where $g$ is a cluster monomial in $\sd$ that does not include $x_j,x_k$, and $h_t$ are cluster monomials in $\sd$ that do not include $x_k$, $\beta\in \Hf\Z$, $q_t\in q^{\Hf\Z}\N[q]$ for $t\in[1,w]$. By \cite[Proof of Lemma 4.6]{BerensteinFominZelevinsky05}, we have  $d*f\sim c*e*b^w$ and $g\sim d*e^{-1}$.

Since $b_{jk}(\sd)=-b_{jk}(\mu_k \sd)$, $\deg^\sd(x_j*x_j')=\deg^\sd(d)$ if and only if $\deg^{\mu_k\sd}(x_j*x_j'')=\deg^{\mu_k\sd}((x_k')^{w}*e)$. As before, an uppercase letter denotes a simple object categorifying the corresponding cluster monomial in the lowercase letter up to a power of $q$. By abuse of notation, we extend this convention to semisimple objects.

The desired statement is proved if we can verify the following claims, up to a possible (iterated) action of $\bq^\pm$ on each object. We will always omit the symbol $\bq$ associated with the objects. 

(i) If $D$ is the head of $X_j  X'_j$, then $(X_k')^{w} E$ is the head of $X_j  X''_j$.

(ii) If $D$ is the socle of $X_j  X'_j$, then $(X_k')^{w}  E$ is the socle of $X_j  X''_j$.

Let us prove (i). The proof of (ii) is similar by taking the dual arguments. In this case, the $j$-th exchange relation in $\sd$ is categorified by the following short exact sequence: 
\[
0\rightarrow X_k^{w}  C\rightarrow  X_j  X'_j\rightarrow D\rightarrow 0.
\]
Applying $(X'_k)^{w}\otimes(\ )$ to it, and using the fact that $(X'_k)^{w}  X_j\simeq  \bq^\alpha X_j  (X'_k)^{w}$ for some $\alpha$ since it categorifies a cluster monomial, we obtain a surjection 
\[
  \pi:X_j (X'_k)^{w} X'_j\twoheadrightarrow(X'_k)^{w} D.
\]

Let us classify all composition factors of $  X_j (X'_k)^{w} X'_j$. By \eqref{eq:2-step-decomp}, the composition factors of $(X'_k)^{w} X'_j$ are $X''_jG$ and the simple summands $Z_i$ of $Q_t H_t$, where $Q_t$ is a semisimple object categorifying $q_t$ up to a power of $q$. Notice that $Z_i$ and $H_t$ lie in the same $\bq$-orbit, so we can denote it by $H_t$ up to $\bq$-shift. Since $X_j\otimes(\ )$ is exact, $  X_j (X'_k)^{w} X'_j$ has subquotients $  X_j X''_j G$ and $X_j H_t$ up to $\bq$-shift. Notice that, for each $t$, $X_j H_t$ categorifies cluster monomials in $\sd$. From the $j$-th exchange relation in $\mu_k\sd$, we deduce that $X_j X''_j$ is a length $2$ module with two composition factors $ ( X_k')^{w} E$ and $ F$. We deduce that $  X_j  X''_j  G$ is a length $2$ modules with composition factors $ ( X_k')^{w}  E  G$ and $ F  G$, because these modules categorify cluster monomials and thus are simple.

Therefore, $  X_j  (X'_k)^{w}  X'_j$ has composition factors isomorphic to $ ( X_k')^{w}  E  G$ and $    F  G$ of multiplicity $1$ and $  X_j H_t$ (up to $\bq$-shift). Even up to $\bq$-shift, any homomorphism from $F  G$ or $  X_j H_t$ to $(X'_k)^{w}  D$ must vanish, since they are simple and categorify different cluster monomials. So only the composition factor $ ( X_k')^{w}  EG$ with multiplicity $1$ could contribute to the nonzero map $\pi$. Using standard arguments on modules, we deduce that  $   ( X_k')^{w}  EG$ is in the head of both $  X_j  (X'_k)^{w}  X'_j$ and $  X_j X''_j G$, and $    (X_k')^{w} D\simeq    ( X_k')^{w}  EG$. 

By Lemma \ref{lem:nonsplit-seq}, the length-$2$ module $  X_j X''_j G$ is not semisimple. So its head is $   ( X_k')^{w}  EG$. If $    F$ were the head of  $X_j X''_j$, by the exactness of $(\ )\otimes G$, there will be a nonzero map from $  X_j X''_jG$ to $   F G$. This induces a nonzero map from the head $   ( X_k')^{w}  EG$ to $   F G$, which is impossible.
\end{proof}


\section{Application: cluster structures on the quantum unipotent subgroups}\label{sec:applications}
Let $C$ be a generalized symmetrizable Cartan matrix as before. Choose any element $w$ from the Weyl group $W$ and choose any reduced word $\ueta=(\eta_1,\ldots,\eta_l)$ for $w$. 

Work in the quantum case where $q^\Hf$ is a formal parameter. Let $\Oq[N_-(w)]$ be the associated quantum unipotent subgroup, which is a $\Q(q)$-algebra. It has the weight lattice $P$. $P$ has a linearly independent subset $\{\alpha_b\mid b\in \LI\}$ called simple roots. Let $(\ ,\ )$ denote a $\Q$-valued symmetric bilinear form on $P$ such that $\Symm_a=\Hf(\alpha_a,\alpha_a)$ and $C_{ab}=\frac{(\alpha_a,\alpha_b)}{\Symm_a}$. Denote $q_a:=q^{\Symm_a}$.

The algebra $\Oq[N_-(w)]$ possesses the distinguished elements called quantum unipotent minors $D[j,k]$ for all $j\leq k\in [1,l]$, $\eta_j=\eta_k$. It has the dual PBW basis, which consists of the following elements:
\[
 \prod_{k}q_{\eta_k}^{\binom{w_k}{2}} D[l,l]^{w_l}*\cdots *D[2,2]^{w_2}*D[1,1]^{w_1},\forall \uw=(w_k)_{k\in [1,l]}\in\N^{[1,l]}.
\]
We refer the reader to \cite{Kimura10}\cite{kimura2018quantum} for details. We define the quantum unipotent cell $\Oq[N_-^w]$ to be the localization of $\Oq[N_-(w)]$ at the $D[^{\min}a,^{\max}a]$, $a\in \supp w$.

Choose $\sd=\rsd(\ueta)$. By \cite{GeissLeclercSchroeer11} \cite{GY13} \cite{goodearl2020integral} (see also \cite{qin2020dual}), we have an isomorphism:
\begin{equation}
  \label{eq:unip-subgp-cluster}
  \begin{aligned}
  \kappa_1:\bClAlg(\sd)\otimes \Q(q^\Hf) &= \Oq[N_-(w)]\otimes_{\Q(q)}\Q(q^\Hf)\\
  \kappa_1(\stdMod[j,k])&=\cor(D[j,k]).
  \end{aligned}
\end{equation}
Here, we choose the quantization of $\sd$ as in \cite{BerensteinZelevinsky05} so that $\kappa_1$ is a $\kk$-algebra isomorphism. $\cor(\ )$ is the map $\cor_2$ in \cite[Section 9.4]{qin2020dual} which sends any homogeneous element $x$ of weight $\wt x$ to the following:
\begin{align}
    \cor(x)&=q^{-\frac{1}{4}(\wt x,\wt x)}x.   \label{eq:correction-quantum}
\end{align}
Let $\dCan$ denote the dual canonical basis of $\Oq[N_-(w)]$, see \cite{Kimura10}. It is the Kazhdan-Lusztig type basis with respect to the dual PBW basis, which is sorted by the reverse lexicographical order. We have the integral form defined as the $\kk$-algebra $\kk[N_-(w)]:=\Span_\kk \dCan$, and $\kappa_1$ restricts to the integral form: 
\[
  \kappa_1:\bClAlg(\sd)\simeq \kk[N_-(w)].
\]
Localizing the two algebras at the frozen variables $\stdMod[^{\min}a,^{\max}a]$ and $D[^{\min}a,^{\max}a]$, $a\in\supp w$, respectively, we obtain the isomorphism $\kappa_1:\clAlg(\sd)\simeq \kk[N_-^w]$.

Denote $Q^+:=\oplus_{b\in \LI}\N \alpha_b$. We have the algebras $R(\nu)$ for $\nu\in Q^+$, called the quiver Hecke algebras or KLR algebras \cite{KhovanovLauda08}\cite{khovanov2011diagrammatic} \cite{Rouquier08}. Let $\cC$ denote the category consisting of the finite dimensional graded modules of these $R(\nu)$. It is a finite length abelian monoidal category. Let $\cC_w$ denote the subcategory associated with $w$. Its Grothendieck ring $K_0(\cC_w)$ is a $\Z[q^\pm]$-algebra, where $q$ represents an invertible object $Q$. Denote $K(\cC_w):=K_0(\cC_w)\otimes \kk$ as before. We obtain an isomorphism
\begin{align}
   \kappa_2:\kk[N_-(w)] &\simeq K(\cC_w)  \label{eq:unip-subgroup-KLR}
\end{align}
The unipotent quantum minors $D[j,k]$ are sent to the simples $S[j,k]$ in $\cC_w$, called the determinantal modules. We refer the reader to \cite{Kang2018} \cite{kashiwara2024laurent} for details. 

By \cite{kashiwara2019localizations} \cite{kashiwara2023localizations}, we can construct the localization category $\cC_w'$ by localizing $\cC_w$ at $S[^{\min}a,^{\max}a]$, $a\in\supp w$. The simple modules in $\cC'_w$ take the form $P^{-1}\otimes S$, where $S\in\simp$ and $P$ is a tensor of the modules $S[^{\min}a,^{\max}a]$, $a\in\supp w$. Then we obtain an isomorphism $\kappa_2:\kk[N_-^w]\simeq K(\cC'_w)$.

Any $R(\beta)$-module $V$ in $\cC_w$ corresponds to a homogeneous element of weight $-\beta$ in $\kk[N_-(w)]$. We denote $\wt V:=-\beta$. For each module $V\in\cC_w$, let $V^\star$ denote its graded dual. By \cite{kashiwara2019localizations}, we have
\[
  (V\otimes W)^\star\simeq \bq^{(\wt V,\wt W)} W^\star\otimes V^\star.
\]
Now introduce the (twisted) bar-involution $\overline{(\ )}$ on $K(\cC_w)$, such that for modules $V\in\cC_w$, we have 
\begin{align}
   \overline{[V]} &:= q^{-\Hf{(\wt V,\wt V)}}[V^\star]  \label{eq:twisted-bar}.
\end{align}
Then we have
\[
  \overline{[V]*[W]}=\overline{[W]}*\overline{[V]}.
\]

For each module $V\in\cC'_w$, define the normalized class similar to \eqref{eq:correction-quantum}:
\[
  \cor[V]:=q^{-\frac{1}{4}{(\wt V,\wt V)}}[V].
\]
Let $\SBase$ denote the set of all normalized classes of self-dual simples. Then $\SBase$ is a $\kk$-basis of $K(\cC_w)$, see \cite[Lemma 5.3]{kashiwara2019localizations}. Notice that $\wt$ and $\cor$ naturally extend to $\cC'_w$.

Combining \eqref{eq:unip-subgp-cluster} and \eqref{eq:unip-subgroup-KLR}, we obtain an isomorphism
\[
  \kappa=\kappa_2\kappa_1:\bClAlg(\rsd(\ueta))\simeq K(\cC_w).
\]
Under $\kappa$, we have 
\begin{align}
      \kappa(x[j,k])=q^{-\frac{1}{4}(\wt S[j,k],\wt S[j,k])}[S[j,k]]\in\SBase.   \label{eq:kappa-stdmod}
\end{align}
In particular, $\kappa$ commutes with $\overline{(\ )}$.

\begin{Thm}\label{thm:categorify-KLR}
$\bClAlg(\rsd(\ueta))$ is categorified by $\cC_w$ and all exchange relations satisfy (S) (the degree socle property). 
\end{Thm}
\begin{proof}
We omit the isomorphism symbols $\kappa_1,\kappa_2,\kappa$ for convenience and identify the associated isomorphic algebras $\bClAlg(\rsd(\ueta))=\kk[N_-(w)]=K(\cC_w)$.

Denote the initial seed $\sd=\rsd(\ueta)$. Recall that the initial cluster variables are $x_k=\stdMod[k^{\min},k]$ for $k\in [1,l]$. The frozen variables are $x_{k}$ for $k=k^{\max}$. And we have the seed $\sd[1]\in\Delta^+_\sd$ whose cluster variables are $x_{\sigma k}(\sd[1])=\stdMod[k[1],k^{\max}]$ for $k\in\Iufv$, where $\sigma k^{\min}[d]=k^{\max}[-d-1]$, see \cite{qin2020dual} or \cite{qin2023analogs}.

By \cite[Corollary 4.6(2), Corollary 5.8, Corollary 5.14, Remark 5.15]{kashiwara2024laurent}, every cluster monomial in $\sd$ or $\sd[1]$ is categorified by some simple in $\cC'_w$, and $\SBase'$ is an $\MCone(\sd)$-pointed $\kk$-basis of $K(\cC'_w)$. Moreover, $\cC_w'$ is rigid, and we have $\Dual(X_k)\sim X'_{\sigma k}X_{k^{\max}}^{-1}$, see \cite[Proposition 4.6]{kashiwara2018monoidal}\cite[Proposition 4.11]{kashiwara2019localizations} \cite[Theorem 3.9]{kashiwara2023localizations}. We deduce that $\dualTw(x_k)=\dualTw(\cor X_k)=q^{\alpha_k} \hInj_k$ for some $\alpha_k\in \Hf\Z$.

Let $\sigma_0$ denote the usual dual bar involution on $\kk[N_-(w)]$, which corresponds to the graded dual $(\ )^\star$ on the modules, i.e., $\sigma_0([V])=[V^\star]$. We have seen $\overline{[V]}=q^{-\Hf(\wt V,\wt V)}[V^\star]$. By \cite[Theorem 6.1]{kimura2018quantum}, the quantum twist automorphism $\eta_{w,q}$ reverses the weights and commutes with $\sigma_0$, where $\sigma_0$ extends to $\kk[N_-^w]$. Therefore, $\eta_{w,q}$ commutes with $\overline{(\ )}$.

By straightforward calculation, we have $\eta_{w,q}=\dualTw\circ \overline{(\ )}$ on $K(\cC'_w)$, see \cite[(B.9) Theorem B.22]{ishibashi2023wilsonv2}. Therefore, for $k\in\Iufv$, $\dualTw(x_k)=\eta_{w,q}(\overline{x_k})$ is bar-invariant. We deduce $\alpha_k=0$ and $\dualTw(x_k)=\hInj_k$. In addition, Lemma \ref{lem:frozen-class-inverse} implies $\dualTw(x_j)=x_j^{-1}$ for $j\in\Ifv$. We deduce that $\overline{(\ )}\circ\dualTw$ is the canonical DT automorphism $\DT$.

Let $\SBase'$ denote the bar-invariant basis obtained from $\SBase$ which consists of the normalized products $p\cdot \cor[S]$ for self-dual simples $S$, where $p$ is a frozen factor. Since $\dualTw$ permutes the simples, $\DT$ permutes $\SBase'$ up to powers of $q$. Then $\DT$ permutes the bar-invariant basis $\SBase'$. In particular, we have $\dualTw(x_k)=\overline{\DT(x_k)}=\hInj_k$ as required by \eqref{eq:duality-functor-deg}.

By the above discussion, all assumptions in Theorem \ref{thm:rigid-categorification} are satisfied. So $\SBase'$ is a compatibly pointed basis of $K(\cC'_w)$. So it contains all localized cluster monomials. Recall that $\SBase=\SBase'\cap K(\cC_w)$ is a basis of $K(\cC_w)$. So $\SBase$ is a compatibly pointed basis of $K(\cC_w)$. As the intersection, $\SBase$ contains all cluster monomials.

Finally, recall that we have the mutation sequence $\Sigma$ from $\sd$ to $\sd[1]$, such that all cluster variables appearing are interval variables $\stdMod[j,j[s]]$. By \cite[(8.3)]{qin2023analogs}, each exchange relation appearing along $\Sigma$ that generates a new cluster variable takes the form 
\[
\stdMod[j,j[s]]*\stdMod[j[1],j[s+1]]=q^{\alpha}[\stdMod[j[1],j[s]]*\stdMod[j,j[s+1]]]+q^{\alpha'} [\prod\stdMod[i,i[d]]^{-C_{\eta_i,\eta_j}}],
\] 
where $\stdMod[j[1],j[s+1]]$ is the new cluster variable, $\alpha'<\alpha$, and $[i,i[d]]$ appearing satisfy $\eta_i\neq \eta_j$, $i[-1]<j<i$, and $i[d]<j[s+1]<i[d+1]$. By \cite[Lemma 3.17(i)]{kashiwara2019localizations}, $\alpha>\alpha'$ implies that $S[j[1],j[s]]\otimes S[j,j[s+1]]$ is a socle of $S[j,j[s]]\otimes S[j[1],j[s+1]]$ up to $\bq$-shift.\footnote{The exchange matrix in this paper is the negative of that in \cite{Kang2018}, so the order is reversed.} So this exchange relation satisfies property (S). Since $\Sigma$ mutates all vertices in $\Iufv$, Proposition \ref{prop:extend-head-property} implies that all exchange relations at all seeds satisfy (S).
\end{proof} 

\providecommand{\bysame}{\leavevmode\hbox to3em{\hrulefill}\thinspace}
\providecommand{\MR}{\relax\ifhmode\unskip\space\fi MR }
\providecommand{\MRhref}[2]{%
  \href{http://www.ams.org/mathscinet-getitem?mr=#1}{#2}
}
\providecommand{\href}[2]{#2}

\end{document}